\documentclass[11pt]{article}

\usepackage[margin=1in]{geometry}
\usepackage[numbers]{natbib}
\usepackage{amsmath,amssymb,amsthm}
\usepackage{bm}
\usepackage{graphicx}
\usepackage{subcaption}
\usepackage{booktabs}
\usepackage{xcolor}
\usepackage[ruled,vlined,linesnumbered]{algorithm2e}
\usepackage{tikz}
\usetikzlibrary{arrows.meta,positioning,fit,backgrounds,calc}
\usepackage[colorlinks=true,allcolors=blue]{hyperref}

\theoremstyle{definition}
\newtheorem{definition}{Definition}
\newtheorem{formulation}{Formulation}
\theoremstyle{remark}
\newtheorem{remark}{Remark}

\newcommand{\R}{\mathbb{R}}
\newcommand{\Om}{\Omega}
\newcommand{\dx}{\,\mathrm{d}x}
\newcommand{\eps}{\varepsilon}
\newcommand{\bu}{\bm{u}}
\newcommand{\bU}{\boldsymbol{U}}
\newcommand{\strain}{\bm{e}}
\newcommand{\stress}{\bm{\sigma}}
\newcommand{\half}{\tfrac{1}{2}}
\DeclareMathOperator{\tr}{tr}
\DeclareMathOperator{\dive}{div}

\title{Proximal Galerkin for Poroelastic Phase-Field Fracture}

\author{%
Sanghyun Lee\thanks{Department of Mathematics, Florida State University,
  Tallahassee, FL 32306, USA (\href{mailto:slee17@fsu.edu}{\texttt{slee17@fsu.edu}}).}
\and
Brendan Keith\thanks{Division of Applied Mathematics, Brown University,
  Providence, RI 02912, USA (\href{mailto:brendan_keith@brown.edu}{\texttt{brendan\_keith@brown.edu}}).}
\and
Thomas Wick\thanks{Institute of Applied Mathematics, Leibniz University Hannover,
  30167 Hannover, Germany (\href{mailto:thomas.wick@ifam.uni-hannover.de}{\texttt{thomas.wick@ifam.uni-hannover.de}}).}
}

\date{}

\begin{document}

\maketitle

\begin{abstract}
We develop a proximal Galerkin method for fluid-driven fracture in a
poroelastic medium, in which the phase field is subject to two constraints:
it must remain in $[0,1]$, and it must be non-increasing in time, the latter
expressing the irreversibility of fracture. A latent variable transforms the
bound-constrained phase-field problem into a sequence of smooth saddle-point
problems whose iterates are feasible by construction and whose limit does not
depend on any additional parameter. The method is placed inside a fixed-stress
coupling of flow and mechanics, in which the pressure and the displacement
enter the phase-field problem through a single crack-driving coefficient. As
the fracture is pressurized, this coefficient grows by orders of magnitude and,
through the pressure coupling, may change sign, so that the reduced system
loses definiteness. The proximal iteration is designed for these two
properties: the inner residual is measured in units of the phase-field update,
so that its stopping test does not weaken as the proximity parameter grows; the
proximity parameter is continued across the fixed-stress iterations; and the
latent variable is seeded, and each proximal subproblem started, so that a node
held at a bound can leave it. On adaptively refined meshes, the degrees of
freedom constrained by hanging nodes are excluded from the latent system. Two
examples in two dimensions, a single fracture and joining and branching
fractures, compare the method with a primal--dual active-set reference. The two
solvers compute the same fractures, but the proximal Galerkin iterates remain
in the admissible set at every iteration, also on the adaptively refined
meshes, whereas the active-set iterates become admissible only at convergence.
The number of proximal iterations is independent of the mesh size and
unchanged for a quadratic phase field.
\end{abstract}


\section{Introduction}\label{sec:intro}

The numerical simulation of fracture remains a central challenge in
computational mechanics. The variational approach to brittle fracture,
introduced by Francfort and Marigo~\cite{FrancfortMarigo1998}, recasts
crack evolution as the minimization of an energy functional balancing
stored elastic energy against the energy dissipated in creating new
crack surface. Its regularized, phase-field form, which is built on the
Ambrosio--Tortorelli approximation~\cite{AmbrosioTortorelli1990} of the
Mumford--Shah functional and made computational by Bourdin et
al.~\cite{BourdinFrancfortMarigo2000} and Miehe et
al.~\cite{MieheHofackerWelschinger2010}, replaces the sharp crack by a
continuous field that interpolates between intact and fully broken
material over a length scale $\eps$. Because the crack is represented
implicitly, nucleation, propagation, kinking, branching, and merging
emerge from the model without explicit front tracking or remeshing, an
advantage that has made the phase-field method one of the most widely
used tools for fracture.

Many subsurface applications, among them hydraulic fracturing, geologic
carbon storage and geothermal energy, require coupling fracture to fluid
flow in a deformable porous medium. The phase-field method has
accordingly been extended to pressurized and fluid-driven fractures in
poroelastic media governed by Biot's equations~\cite{Biot1941}, where
the crack is driven by a fluid pressure that is either prescribed
(pressure-driven)~\cite{BourChuYo12,wheeler2014augmented} or obtained by solving a flow problem coupled to the
mechanics (fluid-driven)~\cite{MikelicWheelerWick2015a,
MikelicWheelerWick2015b,MiMaTe2015,MieheMauthe2015,LeeWheelerWick2016,lee2016pressure,BourChuYo19,SaJuaFe17}. Our robust framework for this setting was developed in~\cite{LeeWheWi17} and~\cite{kolditz2026adaptive} (using matrix-free solvers),
in which the pressure, displacement, and phase field are decoupled by a
fixed-stress split: at each time step the flow problem is solved first, as a
pressure diffraction system in which the phase field identifies the fracture
and the reservoir, and the fully coupled displacement--phase-field problem
follows. This iterative coupling scheme
is standard in poromechanics~\cite{MikelicWheeler2012},
and it is both efficient
and robust, and the framework has since been extended to thermal
effects~\cite{lee2025phase, lee2025thermo}.
Summaries and overview monographs include
\cite{BourdinFrancfortMarigo2000,AmGeraLoren15,WuNgNgSuBoSi19,Wi20_book,BouFra19,DiLiWiTy22,HEIDER2021107881}.
Along with mathematical modeling of fluid-filled phase-field fractures in porous media and the corresponding numerical developments, we have designed a C++ computational framework, based on deal.II~\cite{dealii2019design,deal9402022}, named
the Integrated Phase-Field Advanced Crack Simulator
(IPACS)~\cite{WheWiLee20}, which we use again for the computations in this work.

Phase-field fracture results in a coupled variational inequality system (CVIS) in which
the phase-field variable is subject to two
physical constraints: it must remain within its intact and fully broken
values, and it must evolve monotonically in time, so that crack growth
is irreversible. Enforcing these constraints is a persistent source of
numerical difficulty, and several strategies are in common use. Penalty
methods~\cite{GerasimovDeLorenzis2019} convert the inequality into a semismooth
equality through a penalization term, but the penalty parameter
influences the converged solution and, taken large, degrades the
conditioning of the tangent system. The history-functional
approach~\cite{MieheHofackerWelschinger2010} replaces the crack-driving
energy by its maximum in time, which enforces irreversibility only
approximately and leaves the boundedness constraint unaddressed.

A mathematically exact alternative is to treat the problem as a variational
inequality, which is popularly solved with a primal--dual active-set (PDAS)
strategy.\footnote{In some cases, PDAS can be interpreted as a semismooth Newton
method~\cite{HintermullerItoKunisch2002}.} This approach was combined with
predictor--corrector mesh adaptivity for phase-field fracture
in~\cite{HeisterWheelerWick2015}, and it is the constraint solver of the
fixed-stress framework of~\cite{LeeWheelerWick2016}, where it is
embedded in a monolithic displacement--phase-field Newton solve. While
exact, the strategy is combinatorial: it partitions the degrees of
freedom into active and inactive sets that must be identified
iteratively. For obstacle problems, which share the structure of the
constraint considered here, the number of iterations required has been
shown to grow without bound under mesh
refinement~\cite{PapadopoulosHintermueller2026}.

Recently, the proximal Galerkin (PG) method of Keith and
Surowiec~\cite{keith2026proximal} has emerged as an appealing
finite element framework for pointwise bound constraints, due in part to its
wide applicability \cite{dokken2025latent}, rigorous mesh-independence \cite{keith2025priori,fu2026proximal},
and ability to accommodate a wide variety of finite element discretizations \cite{fu2024locally,ErnKeithKimMasriRiviere}.
Hierarchical variants and preconditioners have also been studied \cite{Papadopoulos2024,papadopoulos2026preconditioning}.
Arising from a
synthesis of the Bregman proximal-point algorithm \cite{chen1993convergence,keith2026analysis} with the finite
element method, PG reformulates an inequality-constrained problem as a
sequence of smooth saddle-point problems through a latent-variable
transformation, enforcing the bounds at the continuum level and to
machine precision, without additional parameters that affect the
converged solution. Castill\'on et al.~\cite{castillon2026proximal}
applied PG to phase-field fracture in linear-elastic media,
demonstrating that it enforces both boundedness and irreversibility
within a staggered solution scheme.
To date, however, PG has not been applied to
fracture coupled to flow in a poroelastic medium.

In this work, we develop a proximal Galerkin method for fluid-driven phase-field fracture in a poroelastic medium. Our contributions
are threefold.
First, we formulate the method within a fixed-stress iteration
that couples flow and mechanics: the pressure, the displacement, and the phase
field are solved in sequence, and the proximal Galerkin method is used for the
phase field. The pressure and the displacement enter the phase-field
subproblem through a single zeroth-order coefficient, which we
call the crack-driving coefficient. The latent variable appears in this
subproblem only; the pressure and displacement solves do not involve it. With
a nodal quadrature, the latent variable is eliminated node by node, so that
each Newton step requires one linear solve for the phase field alone.

Second, we combine PG with the predictor--corrector mesh adaptivity
of~\cite{HeisterWheelerWick2015}, which is what makes fluid-driven
propagation computationally affordable. The combination is not
immediate. On an adaptively refined mesh, the degrees of freedom
constrained by hanging nodes carry no independent bound, and we show
that they must be removed from the latent system and from the
Karush--Kuhn--Tucker test, since otherwise they impose a floor on the
residual that no proximal step can reduce. This holds for any
implementation of the method on a mesh with hanging nodes.

Third, and this is the core of the paper, we design the
proximal iteration for the poroelastic regime. As the fracture is pressurized, the
crack-driving coefficient grows by several orders of magnitude and,
through the Biot coupling, may become negative at some of the nodes, so that the reduced system loses definiteness. In addition,
the Newton residual at the nodes lying against the bounds
contains a term proportional to the proximity parameter, so
that a relative Newton tolerance loosens as the proximity parameter
grows, and the inner iteration can terminate before the residual at the remaining nodes has decreased. Here, we propose an inner residual
measured in phase-field update units, which removes this effect; a
proximity parameter that is increased whenever the inner Newton
iteration converges and is carried from one fixed-stress iteration to the
next; a seed of the latent variable taken from the time-extrapolated phase
field; an initial guess for each proximal subproblem that, at the
nodes lying against the bounds, carries the multiplier of the previous one
over, following~\cite{ErnKeithKimMasriRiviere}; a step control
under backtracking that lets a node leave its bound in a single step; and
GMRES for the reduced system where it is indefinite.

We assess the resulting scheme on two examples of fractures driven by fluid
injection in two dimensions, a single fracture and a system of fractures that
join and branch, with the primal--dual active-set
strategy of~\cite{HeisterWheelerWick2015} as
reference. The two solvers compute the same fractures: the crack surface
energy, the peak pressure and the fracture area agree over the whole
computation. They differ in their iterates: the
active-set iterates leave the admissible interval and become admissible only
at convergence, whereas the proximal Galerkin iterates remain inside it at
every iteration, also on the adaptively refined meshes, without a projection onto the admissible set.
In the second example the number of proximal iterations is independent of the
mesh size, and it is unchanged when the phase field and the latent variable
are approximated by quadratic elements.

The remainder of this article is organized as follows.
Section~\ref{sec:model} states the governing system, comprising the
poroelastic phase-field model, the constraints on the phase field, and
the pressure diffraction system. Section~\ref{sec:disc} presents the
discretization in time and space and the solution algorithm, including
the fixed-stress iteration and the predictor--corrector mesh adaptivity.
Section~\ref{sec:pg} derives the proximal Galerkin formulation of the
phase-field subproblem. Section~\ref{sec:design} is devoted to the
solver design in the poroelastic regime,
Section~\ref{sec:results} presents the numerical study against the
active-set reference, including the dependence on the mesh size and on the
polynomial degree, and Section~\ref{sec:conclusions} concludes.

\section{Governing system}
\label{sec:model}

We consider a computational domain $\Om\subset\R^{d}$, $d\in\{2,3\}$, over the
time interval $(0,T]$, where $T>0$. The model of this section is that
of~\cite{LeeWheelerWick2016}, and we restate it only to the extent needed to
fix the notation and to make the constraints on the phase field explicit.

\begin{figure}[!ht]
  \centering
  \begin{tikzpicture}[>=Latex]

    % ---- nested mesh ----------------------------------------------------
    \draw[very thin, black!22, step=0.6] (0,0) grid (7.2,4.8);
    \begin{scope}
      \clip (1.2,1.2) rectangle (6.0,3.6);
      \draw[very thin, black!22, step=0.3] (0,0) grid (7.2,4.8);
    \end{scope}
    \begin{scope}
      \clip (1.8,1.8) rectangle (5.4,3.0);
      \draw[very thin, black!22, step=0.15] (0,0) grid (7.2,4.8);
    \end{scope}

    % ---- diffuse crack band (stadium shape, three levels) ---------------
    \draw[line width=1.10cm, line cap=round, black!12] (2.4,2.4) -- (4.8,2.4);
    \draw[line width=0.75cm, line cap=round, black!26] (2.4,2.4) -- (4.8,2.4);
    \draw[line width=0.44cm, line cap=round, black!55] (2.4,2.4) -- (4.8,2.4);

    % ---- the sharp crack ------------------------------------------------
    \draw[white, line width=1.1pt] (2.4,2.4) -- (4.8,2.4);

    % ---- domain border --------------------------------------------------
    \draw[thick] (0,0) rectangle (7.2,4.8);

    % ---- labels ---------------------------------------------------------
    \node[anchor=north west] at (0.12,4.68) {$\Om$};
    \node[anchor=south east, inner sep=1pt] at (5.9,0.55) {\small $\varphi=1$};
    \node[anchor=north, inner sep=2pt] at (3.6,1.72) {\small $\varphi=0$};
    \draw[->, thin] (3.6,1.76) -- (3.6,2.22);
    \node[anchor=south, inner sep=2pt] at (2.9,3.30) {\small $\mathcal{C}$};
    \draw[->, thin] (2.9,3.26) -- (3.1,2.48);

    % ---- width of the transition zone -----------------------------------
    \draw[thin, black!55, densely dashed] (4.80,1.85) -- (6.30,1.85);
    \draw[thin, black!55, densely dashed] (4.80,2.95) -- (6.30,2.95);
    \draw[<->, thick] (6.18,1.85) -- (6.18,2.95)
      node[midway, right=3pt] {\small $\eps$};

  \end{tikzpicture}
  \caption{Phase-field regularization of a sharp crack on a locally refined
    mesh. The sharp crack $\mathcal{C}$ in the domain $\Om$ is represented by a
    continuous field $\varphi$ that drops from the intact value $\varphi=1$ to
    $\varphi=0$ across a diffuse band whose width is set by the length scale
    $\eps$. The mesh is refined toward the crack, so that $\eps$ is resolved
    where the transition occurs while the mesh remains coarse elsewhere.}
  \label{fig:phasefield}
\end{figure}
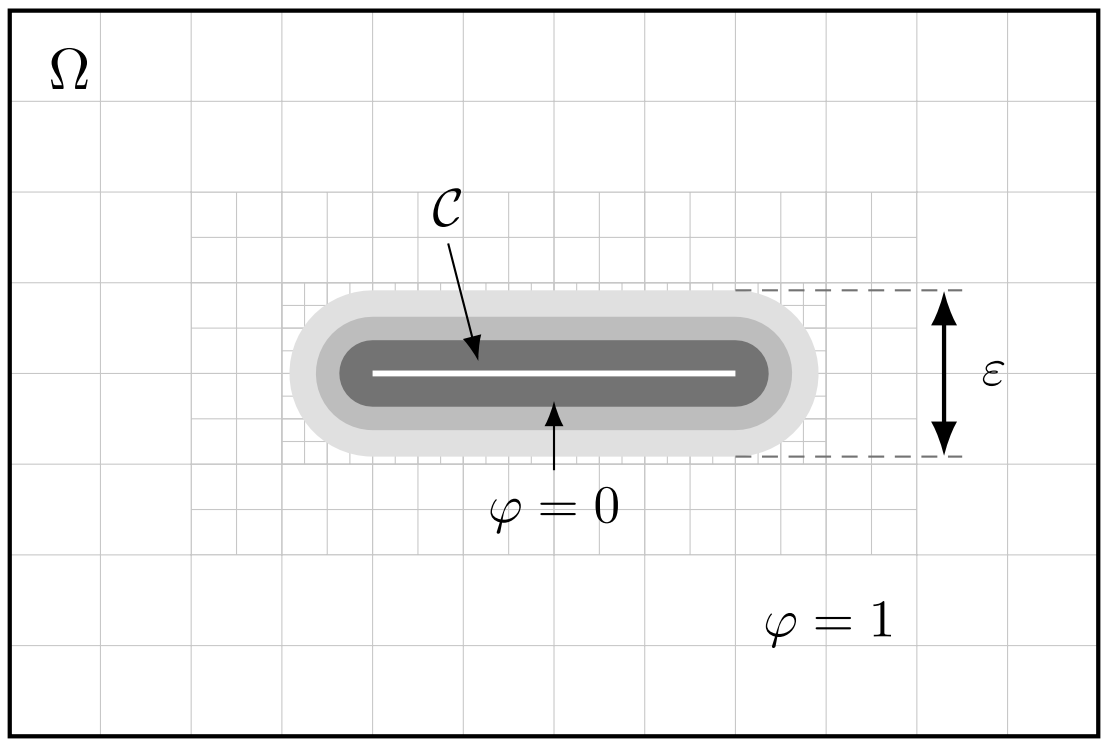

The phase-field method represents cracks through a continuous damage variable.
Here, we define the scalar-valued phase field
$\varphi:\Om\times[0,T]\to[0,1]$, where it is $\varphi=1$ in intact material
and $\varphi=0$ in the fully developed crack; this is the convention of the
poroelastic fracture literature and is the opposite of the one common in the
proximal Galerkin literature~\cite{castillon2026proximal}.
The phase field replaces the sharp crack $\mathcal{C}$ by a continuous
transition of width set by a length scale $\eps>0$, as illustrated in
Figure~\ref{fig:phasefield}. In addition, we define the displacement vector
$\bu:\Om\times[0,T]\to\R^{d}$ and the scalar fluid pressure
$p:\Om\times[0,T]\to\R$.

\subsection{Regularized energy and governing equations}
\label{sec:model-energy}

Crack evolution is governed by the minimization of a regularized potential
energy which is defined as
\begin{equation}
  \label{eq:Epot}
  E(\bu,p,\varphi)
  =
  \int_{\Om}\Bigl[\,g(\varphi)\,\psi^{+}(\strain(\bu))
                   +\psi^{-}(\strain(\bu))\Bigr]\dx
  \;+\; G_c\,\Gamma_{\eps}(\varphi)
  \;+\; E_{\mathrm{p}}(\bu,p,\varphi),
\end{equation}
where $\strain(\bu)=\half(\nabla\bu+\nabla\bu^{\!\top})$ is the infinitesimal
strain, $\psi^{\pm}$ are the tensile and compressive parts of the elastic
strain-energy density, $g$ is the degradation function acting on the tensile
part, $G_c>0$ is the critical energy release rate, $\Gamma_{\eps}$ is the
regularized crack-surface functional, and $E_{\mathrm{p}}$ collects the
poroelastic pressure coupling. The degradation function is the standard
quadratic form, written here in the intact convention with the bulk
regularization $\kappa$,
\begin{equation}
  \label{eq:degr}
  g(\varphi)=(1-\kappa)\,\varphi^{2}+\kappa,
  \qquad 0<\kappa\ll 1,
\end{equation}
so that $g(1)= 1$ in intact material and $g(0)=\kappa$ retains a small
residual stiffness in the crack for numerical well-posedness.

\paragraph{Crack-surface regularization.}
We use the AT2 model~\cite{BourdinFrancfortMarigo2000} throughout, for which
\begin{equation}
  \label{eq:Gamma-AT2}
  G_c\,\Gamma_{\eps}(\varphi)
  =G_c\int_{\Om}
     \Bigl[\frac{(1-\varphi)^{2}}{2\eps}
           +\frac{\eps}{2}\,|\nabla\varphi|^{2}\Bigr]\dx .
\end{equation}
In addition, the AT1 model~\cite{pham2011gradient}, in which the quadratic
geometric function $(1-\varphi)^{2}$ is replaced by the affine one $1-\varphi$,
produces a genuine elastic threshold. The formulation of
Section~\ref{sec:pg} applies to it with the corresponding coefficient and
load, but we do not pursue it here.

\paragraph{Strain-energy split.}
Crack growth is driven by tension only, and the tensile and compressive parts
of the strain energy in \eqref{eq:Epot} are obtained by the
volumetric--deviatoric split of Amor et al.~\cite{amor2009regularized}. With
$\langle\cdot\rangle_{\pm}$ the positive and negative parts and the deviatoric
strain
$\strain_{\mathrm{dev}}=\strain-\tfrac{1}{d}\tr(\strain)\boldsymbol{I}$,
\begin{equation}
  \label{eq:split-energy}
  \psi^{+}(\strain)
  =\tfrac{1}{2}\Bigl(\lambda+\tfrac{2\mu}{d}\Bigr)\langle\tr\strain\rangle_{+}^{2}
    +\mu\,\strain_{\mathrm{dev}}{:}\strain_{\mathrm{dev}},
  \qquad
  \psi^{-}(\strain)
  =\tfrac{1}{2}\Bigl(\lambda+\tfrac{2\mu}{d}\Bigr)\langle\tr\strain\rangle_{-}^{2},
\end{equation}
with stresses $\stress^{\pm}=\partial\psi^{\pm}/\partial\strain$, and with the
Lam\'e parameters $\lambda=E\nu/[(1+\nu)(1-2\nu)]$ and $\mu=E/[2(1+\nu)]$,
where $E$ is the Young modulus and $\nu$ the Poisson ratio. The degradation in
\eqref{eq:Epot} acts on $\psi^{+}$ only, so that volumetric compression neither
drives nor is degraded by damage. The split enters the phase-field subproblem
only through the value of the crack-driving energy density and is therefore
immaterial to the solver developed below.

\paragraph{Poroelastic pressure coupling.}
The fluid pressure couples to the solid through the Biot
mechanism~\cite{Biot1941, LeeWheelerWick2016}.
The pressure contribution to \eqref{eq:Epot} was derived in~\cite{MiWheWi13a} and reads
\begin{equation}
  \label{eq:Ep}
  E_{\mathrm{p}}(\bu,p,\varphi)
  =\int_{\Om}\Bigl[-(\alpha-1)\,\varphi^{2}\,p\,(\dive\bu)
                   +\varphi^{2}\,(\nabla p\cdot\bu)\Bigr]\dx ,
\end{equation}
where $\alpha\in(0,1]$ is the Biot coefficient. The two terms are the pressure
work against the volumetric deformation and the gradient coupling; both are
degraded by $\varphi^{2}$ so that the fluid drives the open crack.
Together they contain the work of the fluid pressure on the crack
faces, which the divergence theorem turns into a domain integral~\cite{MikelicWheelerWick2015a, MikelicWheeler2012}.
The pressure
itself is not a minimization variable in \eqref{eq:Epot}. It is obtained from the pressure diffraction system of
Section~\ref{sec:model-flow}, and is held fixed while $E$ is minimized over
$\bu$ and $\varphi$.

\paragraph{Governing equations.}
Define the trial and test spaces for the displacement,
\begin{equation}
  \label{eq:spaces-u}
  \mathcal{S}_{\bu}
  =\{\bu\in H^{1}(\Om;\R^{d})\;:\;\bu=\bar\bu\ \text{on }\partial\Om_{D}\},
  \qquad
  \mathcal{W}_{\bu}
  =\{\boldsymbol{w}\in H^{1}(\Om;\R^{d})\;:\;\boldsymbol{w}=\boldsymbol{0}\ \text{on }\partial\Om_{D}\},
\end{equation}
with $\partial\Om_{D}$ the Dirichlet portion of the boundary. The weak form
follows from the stationarity of \eqref{eq:Epot} with respect to $\bu$ and from
its minimization with respect to $\varphi$ over the admissible set introduced
in Section~\ref{sec:model-constraints}. For all
$\boldsymbol{w}\in\mathcal{W}_{\bu}$,
\begin{equation}
  \label{eq:weak-u}
  \int_{\Om}\!\bigl[g(\varphi)\,\stress^{+}(\strain(\bu))
                    +\stress^{-}(\strain(\bu))\bigr]
       :\strain(\boldsymbol{w})\dx
  +\int_{\Om}\varphi^{2}\bigl[-(\alpha-1)\,p\,\dive\boldsymbol{w}
                              +\nabla p\cdot\boldsymbol{w}\bigr]\dx
  =0 ,
\end{equation}
and, writing $E'_{\varphi}(\bu,p,\varphi;q)$ for the variation of
\eqref{eq:Epot} with respect to $\varphi$ in the direction $q$,
\begin{equation}
  \label{eq:var-phi}
  \begin{split}
  E'_{\varphi}(\bu,p,\varphi;q)
  &=\int_{\Om}\Bigl[g'(\varphi)\,\psi^{+}(\strain(\bu))
        +2\varphi\bigl(-(\alpha-1)\,p\,\dive\bu+\nabla p\cdot\bu\bigr)\Bigr]q\dx\\
  &\quad+G_c\!\int_{\Om}\!\Bigl[\frac{\varphi-1}{\eps}\,q
        +\eps\,\nabla\varphi\cdot\nabla q\Bigr]\dx ,
  \end{split}
\end{equation}
where $g'(\varphi)=2(1-\kappa)\varphi$. Here, we observe that
\eqref{eq:var-phi} is affine in $\varphi$ once $\bu$ and $p$ are held fixed,
and that the pressure enters it as a zeroth-order coefficient only.

\subsection{Boundedness and irreversibility}
\label{sec:model-constraints}

The phase field is subject to two physical constraints. Boundedness requires
\begin{equation}
  \label{eq:bound}
  0\le\varphi(x,t)\le 1
  \qquad\forall x\in\Om,\ \forall t\in[0,T],
\end{equation}
and irreversibility of fracture requires that $\varphi$ be non-increasing in
time, $\partial_{t}\varphi\le 0$. Let
$0=t^{0}<t^{1}<\dots<t^{N}=T$ be a partition of the time interval, specified in
Section~\ref{sec:disc-time}, and write $\bu^{n}$, $p^{n}$, $\varphi^{\,n}$ for
the displacement, pressure, and phase field at the time level $t^{n}$, with $\varphi^{0}=\varphi_{0}$ a given initial phase field that describes the initial fracture.
In this
time-discrete setting the irreversibility condition at step $t^{n}$ becomes the
monotonicity constraint
\begin{equation}
  \label{eq:irrev}
  \varphi^{\,n}(x)\le\varphi^{\,n-1}(x)
  \qquad\forall x\in\Om .
\end{equation}
Together, \eqref{eq:bound} and \eqref{eq:irrev} restrict the phase field at
step $t^{n}$ to the pointwise box $0\le\varphi\le\varphi^{\,n-1}$, since
$\varphi^{\,n-1}\le 1$. Here, we define the admissible set
\begin{equation}
  \label{eq:Kn}
  K^{n}
  =\bigl\{\varphi\in H^{1}(\Om)\;:\;
      0\le\varphi\le\varphi^{\,n-1}\ \text{a.e. in }\Om\bigr\},
\end{equation}
which is nonempty, closed and convex, so that the incremental problem at step
$t^{n}$, with $p^{n}$ given, reads
\begin{equation}
  \label{eq:incremental}
  (\bu^{n},\varphi^{n})\in
  \arg\min\bigl\{E(\bu,p^{n},\varphi)\;:\;
     \bu\in\mathcal{S}_{\bu},\ \varphi\in K^{n}\bigr\}.
\end{equation}
Its first-order conditions are \eqref{eq:weak-u} together with the variational
inequality
\begin{equation}
  \label{eq:VI-phi}
  \varphi^{n}\in K^{n}:\qquad
  E'_{\varphi}\bigl(\bu^{n},p^{n},\varphi^{n};\,q-\varphi^{n}\bigr)\ge 0
  \qquad\forall q\in K^{n}.
\end{equation}
The relation for the phase field is an inequality because $\varphi$ is
constrained. Where the constraint is inactive it holds with equality: if $q$
has support in the region where
$\varphi^{n}$ is bounded
away from both $0$ and $\varphi^{\,n-1}$,
then
$\varphi^{n}\pm\tau q\in K^{n}$ for all sufficiently small $\tau>0$, and
\eqref{eq:VI-phi} applied to both signs gives
$E'_{\varphi}(\bu^{n},p^{n},\varphi^{n};q)=0$.

In this work the constraint $\varphi\in K^{n}$ is enforced by
the proximal Galerkin method, which represents $K^{n}$ exactly at the continuum
level through a latent variable and introduces no additional parameter that
influences the converged solution.

\subsection{The pressure diffraction system}
\label{sec:model-flow}

The flow problem is posed on the whole domain, with the fracture and the
reservoir distinguished by the phase field rather than by a tracked interface.
Let $\Om_{F}(t)$ and $\Om_{R}(t)$ denote the fracture and the reservoir
subdomains at time $t$, with $\Om=\Om_{F}(t)\cup\Om_{R}(t)$. In the reservoir,
the pressure obeys the flow equation of the quasi-static Biot
system~\cite{Biot1941},
\begin{equation}
  \label{eq:flow-R}
  \partial_{t}\Bigl(\frac{p}{M}+\alpha\,\dive\bu\Bigr)
  -\dive\Bigl(\frac{K_{R}}{\eta_{R}}\,(\nabla p-\rho_{R}\boldsymbol{g})\Bigr)
  =q_{R}
  \qquad\text{in }\Om_{R}(t)\times(0,T],
\end{equation}
where $M$ is the Biot modulus, $K_{R}$ the reservoir permeability, $\eta_{R}$
the pore fluid viscosity, $\rho_{R}$ the pore fluid density and $q_{R}$ a
source term. In the fracture, the flow is described by a slightly compressible
Darcy law obtained from a lubrication
approximation~\cite{MikelicWheelerWick2015a},
\begin{equation}
  \label{eq:flow-F}
  \partial_{t}\bigl(c_{F}\,p\bigr)
  -\dive\Bigl(\frac{K_{F}}{\eta_{F}}\,(\nabla p-\rho_{F}\boldsymbol{g})\Bigr)
  =q_{F}
  \qquad\text{in }\Om_{F}(t)\times(0,T],
\end{equation}
with $c_{F}$ the fracture fluid compressibility, $\eta_{F}$ its viscosity,
$\rho_{F}$ its density and $K_{F}$ the fracture permeability,
which follows the cubic law $K_{F}=K_{R}+w^{2}/12$ with the
aperture $w$ evaluated from the normal displacement jump across the
fracture~\cite{LeeWheelerWick2016}.

Both equations are parabolic, which is the design decision that allows them to
be combined into a single equation with coefficients that vary in space and
time. Following~\cite{MikelicWheelerWick2015a, LeeWheelerWick2016, lee2016pressure}, let
$\chi_{R}(\cdot,t)$ and $\chi_{F}(\cdot,t)=1-\chi_{R}(\cdot,t)$ be the
indicator functions of the reservoir and the fracture, and set
\begin{equation}
  \label{eq:diffraction-coeffs}
   s:=\chi_{R}\,\frac{1}{M}+\chi_{F}\,c_{F},
  \qquad
  K_{\mathrm{eff}}:=\chi_{R}\,\frac{K_{R}}{\eta_{R}}
                    +\chi_{F}\,\frac{K_{F}}{\eta_{F}},
  \qquad
  q:=\chi_{R}\,q_{R}+\chi_{F}\,q_{F},
  \qquad
  \rho:=\chi_{R}\,\rho_{R}+\chi_{F}\,\rho_{F}.
\end{equation}
Then \eqref{eq:flow-R} and \eqref{eq:flow-F} take the common form of a
diffraction problem~\cite{LadyzhenskajaSolonnikovUralceva1968}, in which a
single parabolic equation is posed on $\Om$ with discontinuous coefficients.

\begin{formulation}[Pressure diffraction system]
\label{form:flow}
Find $p:\Om\times(0,T]\to\R$ such that
\begin{equation}
  \label{eq:diffraction}
  \partial_{t}\bigl(s\,p\bigr)
  +\chi_{R}\,\alpha\,\partial_{t}\bigl(\dive\bu\bigr)
  -\dive\bigl(K_{\mathrm{eff}}\,(\nabla p-\rho\,\boldsymbol{g})\bigr)
  =q
  \qquad\text{in }\Om\times(0,T],
\end{equation}
with $p=p_{0}$ at $t=0$ and homogeneous Neumann conditions on
$\partial\Om$ except where injection or production is prescribed.
\end{formulation}

The mechanical term is multiplied by $\chi_{R}$, since the storage of the
poroelastic skeleton is defined in the reservoir only.
In the fracture, the storage is that of the fluid compressibility
$c_F$, and the deformation of the fracture enters the flow problem through the
permeability $K_F$, which depends on the aperture. A storage term with the time
derivative of the aperture, as in width-averaged lubrication models, is not
part of the model of~\cite{MikelicWheelerWick2015a,lee2016pressure}, which we use unchanged.
Equation
\eqref{eq:diffraction} is linear in $p$ once $\bu$ and the indicator functions
are given, and it is this property that makes the flow step of the fixed-stress
iteration a linear solve.

\begin{remark}
\label{rem:indicators}
The indicator functions $\chi_{R}$ and $\chi_{F}$ are introduced formally here.
The flow equations \eqref{eq:flow-R} and \eqref{eq:flow-F} are
posed on two subdomains separated by a sharp interface, whereas the phase-field
approximation produces a diffuse one of width $\eps$, so that the fracture and
the reservoir are not separated by a surface. Their concrete realization from
the phase field, in which $\chi_{R}$ and $\chi_{F}$ vary smoothly across the
transition zone, is given in Section~\ref{sec:disc-indicators}.
\end{remark}

\section{Discretization and the solution algorithm}
\label{sec:disc}

The governing system of Section~\ref{sec:model} couples three fields with
different structures: the pressure satisfies a parabolic diffraction equation,
the displacement an elliptic system, and the phase field an elliptic
variational inequality. Here, we describe the discretization in time and
space, the
realization of the indicator functions of Remark~\ref{rem:indicators} from the
phase field, and the algorithm by which the three fields are advanced within a
time step. The discretization follows~\cite{LeeWheelerWick2016, WheWiLee20};
the solver of the phase-field subproblem is the subject of
Sections~\ref{sec:pg} and~\ref{sec:design}.

\subsection{Temporal discretization}
\label{sec:disc-time}

Let $0=t^{0}<t^{1}<\dots<t^{n}<\dots<t^{N}=T$
be a partition of the time interval, with $\Delta t^{n}:=t^{n}-t^{n-1}$ and
$N\in\mathbb{N}$ the number of time steps. Time derivatives are discretized by
backward differences, so that the flow equation \eqref{eq:diffraction} is
advanced implicitly: with $s^{n}$, $K^{n}_{\mathrm{eff}}$, $q^{n}$ and
$\rho^{n}$ the coefficients \eqref{eq:diffraction-coeffs} evaluated at the
current fracture geometry, the discrete flow problem at $t^{n}$ reads
\begin{equation}
  \label{eq:flow-time}
  \frac{s^{n}p^{\,n}-s^{n}p^{\,n-1}}{\Delta t^{n}}
  +\chi_{R}\,\alpha\,\frac{\dive\bu^{\,n}-\dive\bu^{\,n-1}}{\Delta t^{n}}
  -\dive\bigl(K^{n}_{\mathrm{eff}}(\nabla p^{\,n}-\rho^{n}\boldsymbol{g})\bigr)
  =q^{n} .
\end{equation}
The implicit treatment is chosen for its stability, the alternative being
restricted by the large permeability contrast between the fracture and the
reservoir.

The displacement and the phase field carry no explicit time derivative, the
mechanics being quasi-static. Time enters the mechanics problem in two ways.
First, through the data: the pressure $p^{\,n}$, the boundary conditions and
any prescribed loading are evaluated at $t^{n}$. Second, and specific to
fracture, through the irreversibility constraint of
Section~\ref{sec:model-constraints}, in which the phase field at the previous
time level appears as the upper bound of the admissible set $K^{n}$ defined in
\eqref{eq:Kn}. The constraint is therefore the  mechanism by which the
history of the fracture is carried forward, and the accuracy with which it is
enforced determines the accuracy of the crack path in time.

\subsection{Spatial discretization}
\label{sec:disc-space}

Let $\mathcal{T}$ be a subdivision of $\Om$ into disjoint quadrilateral
elements $\mathcal{K}$, so that $\overline{\Om}=\cup_{\mathcal{K}\in\mathcal{T}}
\overline{\mathcal{K}}$, and let $h_{\mathcal{K}}$ denote the diameter of
$\mathcal{K}$ and $h_{\min}$ the smallest of these. The subdivisions produced
by the mesh adaptivity of Section~\ref{sec:disc-adapt} contain hanging nodes,
whose degrees of freedom are determined by interpolation from the adjacent
coarser element and are not independent unknowns; this is what makes their
treatment in the latent formulation a question in
Section~\ref{sec:design}. For $k\ge1$ we denote by
$\mathbb{Q}^{k}(\mathcal{K})$ the space of scalar-valued polynomials on
$\mathcal{K}$ of partial degree at most $k$, and by
$\mathbb{Q}^{k}(\mathcal{K})^{d}$ its vector-valued counterpart.

The displacement and the phase field are discretized by continuous Galerkin
elements,
\begin{equation}
\label{eq:space-uphi}
\begin{aligned}
  \mathbb{V}(\mathcal{T})
  &=\bigl\{\boldsymbol{w}\in C^{0}(\overline{\Om};\R^{d}):
     \boldsymbol{w}|_{\mathcal{K}}\in\mathbb{Q}^{1}(\mathcal{K})^{d}\
     \forall\mathcal{K}\in\mathcal{T}\bigr\},\\
  \mathbb{Z}(\mathcal{T})
  &=\bigl\{z\in C^{0}(\overline{\Om};\R):
     z|_{\mathcal{K}}\in\mathbb{Q}^{1}(\mathcal{K})\
     \forall\mathcal{K}\in\mathcal{T}\bigr\},
\end{aligned}
\end{equation}
with $\mathbb{V}_{0}(\mathcal{T})$ the subspace of $\mathbb{V}(\mathcal{T})$
vanishing on $\partial\Om_{D}$. The discrete admissible set for the phase field
is the box constraint of \eqref{eq:Kn} imposed at the nodes,
\begin{equation}
  \label{eq:Kn-h}
  K^{n}_{h}
  =\bigl\{z\in\mathbb{Z}(\mathcal{T}):
      0\le z_{i}\le\Phi^{\,n-1}_{i}\ \text{for every node }i\bigr\},
\end{equation}
where $z_{i}$ denotes the nodal value of $z$. Since the $\mathbb{Q}^{1}$ basis
functions are nonnegative and form a partition of unity, the nodal bounds in
\eqref{eq:Kn-h} imply the pointwise bounds of \eqref{eq:Kn}, so that
$K^{n}_{h}\subset K^{n}$.

The pressure is discretized by the enriched Galerkin
method~\cite{SunLiu2009, LeeLeeWheeler2016}, which augments the continuous
space by elementwise constants,
\begin{equation}
  \label{eq:space-p}
  \mathbb{W}(\mathcal{T})
  =\mathbb{Z}(\mathcal{T})+M^{0}(\mathcal{T}),
  \qquad
  M^{0}(\mathcal{T})
  =\bigl\{w\in L^{2}(\Om)\;:\;
     w|_{\mathcal{K}}\in\mathbb{Q}^{0}(\mathcal{K})\
     \forall\mathcal{K}\in\mathcal{T}\bigr\},
\end{equation}
and yields locally conservative fluxes with the interior penalty bilinear form
$a_{\mathrm{EG}}(K;\cdot,\cdot)$ of~\cite{LeeLeeWheeler2016}, which we use
unchanged and do not restate. Local conservation matters here because the
diffraction system \eqref{eq:diffraction} carries a permeability contrast of
several orders of magnitude across the transition zone, and a discretization
that conserves mass only globally distributes the resulting flux error over the
fracture, where the pressure drives the crack.

We write $\bU^{n}\in\mathbb{V}(\mathcal{T})$, $\Phi^{n}\in\mathbb{Z}(\mathcal{T})$
and $P^{n}\in\mathbb{W}(\mathcal{T})$ for the discrete displacement, phase
field and pressure at the time level $t^{n}$.
Throughout, we use the lower-case symbols $\bu$, $p$, $\varphi$ for both the
continuous fields and their discrete counterparts wherever no confusion arises,
and reserve $\bU$, $P$, $\Phi$ for the discrete fields where the distinction
matters.

\subsection{Realization of the indicator functions}
\label{sec:disc-indicators}

The diffraction system of Formulation~\ref{form:flow} is written in terms of
indicator functions $\chi_{F}$ and $\chi_{R}$ that separate the fracture from
the reservoir. The phase-field approximation provides no such separation: the
transition from $\varphi=0$ to $\varphi=1$ occupies a band of width $\eps$, and
a surface has to be chosen within it. Here, we follow
\cite{LeeWheelerWick2016} and construct the indicators from the discrete phase
field itself, as continuous functions that vary linearly across the transition.

\begin{definition}
\label{def:indicators}
Let $0<x_{1}<x_{2}<1$. The indicator functions are defined by
\begin{equation}
  \label{eq:indicators}
  \chi_{F}(\cdot,t,\Phi):=
  \begin{cases}
    1, & \Phi\le x_{1},\\[2pt]
    \dfrac{x_{2}-\Phi}{x_{2}-x_{1}}, & x_{1}<\Phi<x_{2},\\[6pt]
    0, & \Phi\ge x_{2},
  \end{cases}
  \qquad
  \chi_{R}(\cdot,t,\Phi):=
  \begin{cases}
    0, & \Phi\le x_{1},\\[2pt]
    \dfrac{\Phi-x_{1}}{x_{2}-x_{1}}, & x_{1}<\Phi<x_{2},\\[6pt]
    1, & \Phi\ge x_{2}.
  \end{cases}
\end{equation}
\end{definition}

By construction $\chi_{F}+\chi_{R}=1$ everywhere, so that the coefficients
\eqref{eq:diffraction-coeffs} interpolate between their fracture and reservoir
values across the transition and the diffraction system reduces to
\eqref{eq:flow-F} where $\Phi\le x_{1}$ and to \eqref{eq:flow-R} where
$\Phi\ge x_{2}$. The fracture subdomain is
$\Om_{F}(t)=\{x\in\Om:\chi_{F}=1\}$, the reservoir is
$\Om_{R}(t)=\{x\in\Om:\chi_{R}=1\}$, and the transition zone is the set where
both lie strictly between zero and one, which is a band of width comparable to
$\eps$ around the crack.

Two properties of \eqref{eq:indicators} matter for what follows. First, the
indicators are continuous, so that the coefficients of \eqref{eq:diffraction}
do not jump between elements and the permeability contrast is resolved over the
transition zone rather than at a single interface. Second, they depend on the
phase field only through its value, and are therefore assembled from
$\Phi$ pointwise at the quadrature points, with no geometric reconstruction of
the fracture surface. The flow problem sees the phase field only through its values,
so the flow discretization does not depend on how the constraint on the phase
field is enforced.

\subsection{The fixed-stress iteration}
\label{sec:disc-fixedstress}

The flow problem \eqref{eq:diffraction} and the mechanics problem
\eqref{eq:incremental} are coupled in both directions: the pressure enters the
energy through \eqref{eq:Ep}, and the volumetric deformation enters the flow
equation through $\alpha\,\partial_{t}\dive\bu$. Solving them simultaneously is
unconditionally stable but expensive. Here, we follow
\cite{MikelicWheeler2012, LeeWheelerWick2016} and decouple them by the
fixed-stress split, in which the volumetric mean total stress
\begin{equation}
  \label{eq:meanstress}
  \sigma_{v}=\sigma_{v,0}+K_{\mathrm{dr}}\,\dive(\bu-\bu_{0})-\alpha\,(p-p_{0}),
  \qquad
  K_{\mathrm{dr}}=\lambda+\frac{2\mu}{d},
\end{equation}
is held fixed while the flow problem is solved. Lagging $\sigma_{v}$ rather
than $\dive\bu$ replaces the mechanical term of \eqref{eq:diffraction} by a
pressure term of the same size, which is what makes the iteration converge.

Within the time step $t^{n}$ the two problems are solved in alternation, and we
index the fixed-stress iterations by $j=1,2,\dots$. Given the pressure
$P^{\,n,j-1}$, the displacement $\bU^{\,n,j-1}$ and the phase field
$\Phi^{\,n,j-1}$ of the previous iteration, the flow step reads as follows.

\begin{formulation}[Flow step]
\label{form:flow-step}
Find $P^{\,n,j}\in\mathbb{W}(\mathcal{T})$ such that for all
$w\in\mathbb{W}(\mathcal{T})$,
\begin{multline}
  \label{eq:flow-step}
  \int_{\Om}\Bigl(s^{\,n,j-1}+\chi_{R}\,\frac{\alpha^{2}}{K_{\mathrm{dr}}}\Bigr)
     \frac{P^{\,n,j}-P^{\,n-1}}{\Delta t^{n}}\,w\dx
  +a_{\mathrm{EG}}\bigl(K^{\,n,j-1}_{\mathrm{eff}};P^{\,n,j},w\bigr)
  \\
  =\int_{\Om}q^{n}\,w\dx
   -\int_{\Om}\chi_{R}\,\alpha\,
      \frac{\dive\bU^{\,n,j-1}-\dive\bU^{\,n-1}}{\Delta t^{n}}\,w\dx
   +\int_{\Om}\chi_{R}\,\frac{\alpha^{2}}{K_{\mathrm{dr}}}\,
      \frac{P^{\,n,j-1}-P^{\,n-1}}{\Delta t^{n}}\,w\dx ,
\end{multline}
where $a_{\mathrm{EG}}$ is the enriched Galerkin form of
Section~\ref{sec:disc-space} and the coefficients
\eqref{eq:diffraction-coeffs} are evaluated at $\Phi^{\,n,j-1}$ through
Definition~\ref{def:indicators}.
\end{formulation}

The stabilization $\alpha^{2}/K_{\mathrm{dr}}$ appears on both sides of
\eqref{eq:flow-step} and cancels at the fixed point $P^{\,n,j}=P^{\,n,j-1}$, so
that the converged pressure satisfies the discrete form of
\eqref{eq:diffraction} and does not depend on $K_{\mathrm{dr}}$. The problem is
linear in $P^{\,n,j}$.

With the pressure available and held fixed, the mechanics step is the
constrained minimization \eqref{eq:incremental} restricted to the discrete
spaces.

\begin{formulation}[Mechanics step]
\label{form:mech-step}
With $P^{\,n,j}$ held fixed, find $\bU^{\,n,j}\in\mathbb{V}(\mathcal{T})$ and
$\Phi^{\,n,j}\in K^{n}_{h}$ such that
\begin{equation}
  \label{eq:mech-step-u}
  \begin{split}
  &\int_{\Om}\!\bigl[g(\Phi^{\,n,j})\,\stress^{+}(\strain(\bU^{\,n,j}))
                    +\stress^{-}(\strain(\bU^{\,n,j}))\bigr]
       :\strain(\boldsymbol{w})\dx\\
  &\qquad+\int_{\Om}(\Phi^{\,n,j})^{2}\bigl[-(\alpha-1)\,P^{\,n,j}\,\dive\boldsymbol{w}
                              +\nabla P^{\,n,j}\cdot\boldsymbol{w}\bigr]\dx
  =0
  \end{split}
\end{equation}
for all $\boldsymbol{w}\in\mathbb{V}_{0}(\mathcal{T})$, and
\begin{equation}
  \label{eq:mech-step-phi}
  E'_{\varphi}\bigl(\bU^{\,n,j},P^{\,n,j},\Phi^{\,n,j};\,z-\Phi^{\,n,j}\bigr)
  \ge 0
  \qquad\forall\,z\in K^{n}_{h},
\end{equation}
with $E'_{\varphi}$ the variation \eqref{eq:var-phi}.
\end{formulation}

The two steps, the second in the linearized form of
Section~\ref{sec:disc-stagger}, are repeated until
\begin{equation}
  \label{eq:fs-stop}
  \max\bigl\{{\mu^{-1}}\|P^{\,n,j}-P^{\,n,j-1}\|_{L^{2}(\Om)},\;
             \|\bU^{\,n,j}-\bU^{\,n,j-1}\|_{L^{2}(\Om)},\;
             \|\Phi^{\,n,j}-\Phi^{\,n,j-1}\|_{L^{2}(\Om)}\bigr\}
  <\mathrm{TOL}_{\mathrm{FS}},
\end{equation}
in which the pressure increment is scaled by the shear modulus $\mu$, whereupon $(P^{n},\bU^{n},\Phi^{n})$ is set to the converged iterate and the
computation advances to $t^{n+1}$.
The tolerance $\mathrm{TOL}_{\mathrm{FS}}$
controls the coupling error and is reported with the results in
Section~\ref{sec:results}. The procedure is summarized in
Algorithm~\ref{alg:fixedstress}.

\begin{algorithm}[H]
\SetKwInOut{Input}{Input}\SetKwInOut{Output}{Output}
\DontPrintSemicolon
\Input{$P^{\,n-1}$, $\bU^{\,n-1}$, $\Phi^{\,n-1}$, $\Phi^{\,n-2}$;
       tolerance $\mathrm{TOL}_{\mathrm{FS}}$.}
\Output{$P^{n}$, $\bU^{n}$, $\Phi^{n}$ with
        $0\le\Phi^{n}\le\Phi^{\,n-1}$.}
\BlankLine
\For{$j=1,2,\dots$}{
  evaluate $\chi_{F}$, $\chi_{R}$ from $\Phi^{\,n,j-1}$
    (Definition~\ref{def:indicators})\;
  solve the linear flow step \eqref{eq:flow-step} for $P^{\,n,j}$\;
    solve the constrained mechanics step
    \eqref{eq:mech-step-u}--\eqref{eq:mech-step-phi},
    linearized by extrapolation as in Section~\ref{sec:disc-stagger}, for
    $(\bU^{\,n,j},\Phi^{\,n,j})$\;
  \lIf{\eqref{eq:fs-stop} holds}{\textbf{break}}
}
set $(P^{n},\bU^{n},\Phi^{n}):=(P^{\,n,j},\bU^{\,n,j},\Phi^{\,n,j})$\;
\caption{The fixed-stress iteration within one time step.}
\label{alg:fixedstress}
\end{algorithm}

\subsection{Linearization of the mechanics step}
\label{sec:disc-stagger}

The mechanics step of Formulation~\ref{form:mech-step} is nonlinear, and its
nonlinearity is of three kinds: the coupling $g(\Phi)\stress^{+}(\strain(\bU))$
between the two fields, the stress split into $\stress^{+}$ and $\stress^{-}$,
and the constraint $\Phi\in K^{n}_{h}$. The first is removed by
extrapolation. Following~\cite{HeisterWheelerWick2015}, the degradation acting
on the elastic energy and on the pressure terms in the
displacement equation is evaluated not at the unknown $\Phi$ but at a phase
field extrapolated linearly in time from the two previous time levels,
\begin{equation}
  \label{eq:pf-extra}
  \tilde\Phi
  =\Phi^{\,n-2}
     +\frac{t^{n}-t^{n-2}}{t^{n-1}-t^{n-2}}
       \bigl(\Phi^{\,n-1}-\Phi^{\,n-2}\bigr),
\end{equation}
which is computed once at the beginning of the time step and held fixed
throughout, in particular across the fixed-stress iterations; at the first
step, $\tilde\Phi=\Phi^{0}$. With $g(\tilde\Phi)$ in place of
$g(\Phi)$ and $\tilde\Phi^{2}$ in place of $\Phi^{2}$, the
displacement equation \eqref{eq:mech-step-u} no longer involves the unknown
phase field, and the phase-field relation \eqref{eq:mech-step-phi} is affine
in $\Phi$ by the observation following \eqref{eq:var-phi}. What remains is the
stress split, which is treated by Newton's method in the displacement solve,
and the constraint.

The two subproblems are solved one after the other. With $P=P^{\,n,j}$ the pressure of the current fixed-stress iteration, we first solve
\begin{equation}
  \label{eq:stagger-u}
  \int_{\Om}\!\bigl[g(\tilde\Phi)\,\stress^{+}(\strain(\bU^{\,n,j}))
                    +\stress^{-}(\strain(\bU^{\,n,j}))\bigr]
       :\strain(\boldsymbol{w})\dx
  +\int_{\Om}\tilde\Phi^{2}
     \bigl[-(\alpha-1)\,P\,\dive\boldsymbol{w}+\nabla P\cdot\boldsymbol{w}\bigr]\dx
  =0
\end{equation}
for $\bU^{\,n,j}\in\mathbb{V}(\mathcal{T})$ and all
$\boldsymbol{w}\in\mathbb{V}_{0}(\mathcal{T})$, and then
\begin{equation}
  \label{eq:stagger-phi}
  E'_{\varphi}\bigl(\bU^{\,n,j},P,\Phi^{\,n,j};\,z-\Phi^{\,n,j}\bigr)\ge 0
  \qquad\forall\,z\in K^{n}_{h}
\end{equation}
for $\Phi^{\,n,j}\in K^{n}_{h}$. The bound-constrained problem
\eqref{eq:stagger-phi} is the subproblem for which the proximal Galerkin solver
of Section~\ref{sec:pg} is used.

Since $\tilde\Phi$ is fixed for the whole time step, the
displacement equation \eqref{eq:stagger-u} does not contain the phase field
that is being solved for: within a fixed-stress iteration it is determined by
$P$ and $\tilde\Phi$ alone.
The coupled system of
\eqref{eq:stagger-u} and \eqref{eq:stagger-phi} is therefore block triangular:
solving \eqref{eq:stagger-u} and then \eqref{eq:stagger-phi} once solves it exactly, and no iteration between the two subproblems is
needed.
The primal--dual active-set method
of~\cite{HeisterWheelerWick2015}, which treats \eqref{eq:stagger-u} and
\eqref{eq:stagger-phi} as one system within a single Newton iteration, computes
the same solution.

The resulting arrangement has two nested loops within each time step: the
fixed-stress iteration of Section~\ref{sec:disc-fixedstress} and, inside it,
the solve of the constrained phase-field problem \eqref{eq:stagger-phi}, which
is the subject of Section~\ref{sec:pg}. The structure is shown in
Figure~\ref{fig:pg-loops}.

\subsection{Predictor--corrector mesh adaptivity}
\label{sec:disc-adapt}

The phase-field model requires the transition zone to be resolved, so that
$h<\eps$ is needed wherever the crack passes. Since $\eps$ is a model
parameter from the mathematical viewpoint, and is called the length-scale parameter, with a physical meaning, in the engineering context, choosing its value is delicate. For the sake of numerical stability, we do not change it during a computation.
However, $\eps$ must be resolved by the mesh. Thus, for small $\eps$,
a mesh fine enough for
the whole domain would be prohibitive, while a mesh refined only around the
initial crack is invalidated as soon as the fracture propagates into the coarse
region. Here, we use the predictor--corrector strategy
of~\cite{HeisterWheelerWick2015}, in which the mesh at each time step is
determined by the solution the step is about to produce.

\begin{algorithm}[H]
\SetKwInOut{Input}{Input}\SetKwInOut{Output}{Output}
\DontPrintSemicolon
\Input{the solution at $t^{n-1}$ on the mesh $\mathcal{T}$;
       refinement threshold $C_{A}$.}
\Output{the solution at $t^{n}$ on a mesh that resolves the crack.}
\BlankLine
\Repeat{the mesh is unchanged}{
  advance to $t^{n}$ on $\mathcal{T}$ by Algorithm~\ref{alg:fixedstress},
    giving a predicted solution\;
    flag every element that is not yet at the finest level and
    on which the predicted phase field satisfies
    $\Phi<C_{A}$ at one of its nodes, and refine it\;
  \If{elements were refined}{
    interpolate the solution at $t^{n-1}$ onto the new mesh and
      return to $t^{n-1}$\;
  }
}
\caption{Predictor--corrector mesh adaptivity at one time step.}
\label{alg:adapt}
\end{algorithm}

The step is thus computed at least twice whenever the crack
advances into coarse elements: once to predict where it will go, and again on
the refined mesh from the interpolated state at $t^{n-1}$. The loop terminates
when a step leaves the mesh unchanged, at which point the mesh resolves the
crack that the step produced rather than the crack of the previous step.
Refinement is by subdivision of each flagged quadrilateral into
four, up to a prescribed finest level with element size $h_{\min}$, and the resulting meshes are non-conforming, with hanging nodes at
the interfaces between refinement levels as described in
Section~\ref{sec:disc-space}.

Two consequences matter for the remainder of the paper. First, the mesh changes
between time steps, so the discrete spaces $\mathbb{V}(\mathcal{T})$,
$\mathbb{Z}(\mathcal{T})$ and $\mathbb{W}(\mathcal{T})$ and the admissible set
$K^{n}_{h}$ are rebuilt at every step, and the bound field $\Phi^{\,n-1}$ that
defines $K^{n}_{h}$ is the interpolant of the previous solution onto the new
mesh. Since the interpolation of a $\mathbb{Q}^{1}$ function under refinement
is a convex combination of nodal values, this operation preserves the bounds.
Second, the constrained degrees of freedom at hanging nodes carry no
independent bound: their values follow from the adjacent coarse element, and
imposing the constraint on them is neither necessary nor meaningful. The
active-set strategy handles this by excluding them from the set identification.
The corresponding provision for the proximal Galerkin solver is not immediate,
and it is one of the contributions of Section~\ref{sec:design}.

\section{The proximal Galerkin solver for the constrained phase-field update}
\label{sec:pg}

In the phase-field solve of Section~\ref{sec:disc-stagger} the displacement and the pressure are held fixed, and what remains is the
minimization of \eqref{eq:Epot} over the convex set $K^{n}$ in the phase field
alone, that is, the variational inequality \eqref{eq:stagger-phi}. Here, we
describe the proximal Galerkin (PG)
method~\cite{keith2026proximal, castillon2026proximal},
a primal--dual method that reformulates the box constraint through a latent
variable and a Bregman proximal-point iteration, so that each iterate is
feasible by construction and no parameter is introduced that influences the
converged solution.
The method is used for the phase-field
solve only; the displacement and pressure solves do not involve the latent
variable (see also~\cite[Remark~1]{castillon2026proximal}).

In addition, we recall from Section~\ref{sec:disc-stagger} that the phase-field
subproblem is affine in $\varphi$ apart from the constraint, so that the
crack-driving density and the pressure coupling both enter it through a single
zeroth-order coefficient. The formulation below is written with that
coefficient. Its size and its sign under fluid loading, and
their consequences for the iteration, are the subject of Section~\ref{sec:design}.

The remainder of this section states the optimality system of the constrained
subproblem (Section~\ref{sec:pg-kkt}), its Bregman proximal-point
reformulation (Section~\ref{sec:pg-bregman}), the latent variable and the
resulting saddle-point system (Section~\ref{sec:pg-latent}), and the
discretization under which each Newton step reduces to a
single scalar solve (Section~\ref{sec:pg-disc}).

\subsection{The constrained subproblem and its optimality system}
\label{sec:pg-kkt}

Let $\bu$ and $p$ be those of the current fixed-stress iteration. Here, we define the crack-driving coefficient and the load
\begin{equation}
  \label{eq:coef}
  c
  =(1-\kappa)\,\mathcal{H}
   +\frac{G_c}{\eps}
   -2(\alpha-1)\,p\,(\dive\bu)
   +2\,\nabla p\cdot\bu,
  \qquad
  \mathcal{H}=2\,\psi^{+}\bigl(\strain(\bu)\bigr),
  \qquad
  f=\frac{G_c}{\eps},
\end{equation}
all of which depend on $\bu$ and $p$ alone. With these, the variation
\eqref{eq:var-phi} of the energy with respect to the phase field is
\begin{equation}
  \label{eq:aform}
  a(\varphi;q)
  =\int_{\Om}
     \bigl[\,c\,\varphi\,q
     +G_c\,\eps\,\nabla\varphi\cdot\nabla q
     -f\,q\,\bigr]
   \dx ,
\end{equation}
and the phase-field subproblem is the elliptic variational inequality
\begin{equation}
  \label{eq:VI}
  \text{find }\varphi\in K^{n}\text{ such that }\quad
  a(\varphi;\,v-\varphi)\ge0
  \quad\forall\,v\in K^{n}.
\end{equation}
The form \eqref{eq:aform} is affine in $\varphi$: the elastic energy and the
pressure coupling contribute to \eqref{eq:VI} only through the scalar
coefficient $c$, and the crack-surface term contributes the diffusion
$G_c\eps$ and the load $f$. The formulation below relies on
this property, which holds with and without the fluid.

\begin{remark}
\label{rem:coef-sign}
Without the fluid, $c\ge G_c/\eps>0$, since
$\mathcal{H}\ge0$, and \eqref{eq:VI} is then the optimality condition of a
strictly convex quadratic minimization over $K^{n}$. Under fluid loading this
is no longer guaranteed. The pressure terms of
\eqref{eq:coef} have no fixed sign, and where the fracture is
pressurized they can outweigh the remaining contributions, so that $c<0$ on
part of the domain.
For $\alpha=1$, as in the examples of
Section~\ref{sec:results}, the term with $p\,\dive\bu$ vanishes, and $c$ can
become negative only through the gradient term $2\,\nabla p\cdot\bu$, which is
negative where the displacement points against the pressure gradient. This is
the case next to a pressurized fracture, where the pressure decreases away
from the fracture and the displacement points away from it.
We return to this in Section~\ref{sec:design},
together with the magnitude of $c$, which grows by orders of
magnitude as the fracture is pressurized.
\end{remark}

Introducing the operator associated with \eqref{eq:aform},
\begin{equation}
  \label{eq:Aop}
  \mathcal{A}(\varphi)
  =-\,G_c\,\eps\,\Delta\varphi
   +c\,\varphi
   -f
  \quad\text{in }\Om,
  \qquad
  \nabla\varphi\cdot\boldsymbol{n}=0 \ \text{on }\partial\Om,
\end{equation}
the variational inequality \eqref{eq:VI} is equivalent to the
Karush--Kuhn--Tucker (KKT) system: there exist multipliers
$\lambda_{0},\lambda_{1}\ge0$ with
\begin{equation}
  \label{eq:KKT}
  \mathcal{A}(\varphi)=\lambda_{0}-\lambda_{1},
  \qquad
  0\le\varphi\le\varphi^{\,n-1},
  \qquad
  \lambda_{0}\,\varphi=0,
  \qquad
  \lambda_{1}\,(\varphi^{\,n-1}-\varphi)=0,
\end{equation}
where $\lambda_{0}$ and $\lambda_{1}$ are the multipliers of the lower and the
upper bound. Away from the fully developed crack the lower bound is inactive
and \eqref{eq:KKT} reduces to the one-sided form used
in~\cite{HeisterWheelerWick2015}: either $\mathcal{A}(\varphi)=0$ with
$\varphi<\varphi^{\,n-1}$, or $\varphi$ sits on the bound
$\varphi^{\,n-1}$ with $\mathcal{A}(\varphi)\le0$, the energy gradient pushing
toward healing, which irreversibility forbids. System \eqref{eq:KKT} is what
a primal--dual active-set method enforces by set
identification. The proximal Galerkin method enforces the same conditions
through a smooth reformulation, to which we now turn.

\subsection{Bregman proximal-point reformulation}
\label{sec:pg-bregman}

The proximal Galerkin method replaces the constrained problem \eqref{eq:VI} by
a sequence of unconstrained problems indexed by $k=1,2,\dots$. Given the
previous iterate $\varphi_{k-1}$ and a positive proximity parameter
$\beta_{k}$, the $k$-th proximal step reads
\begin{equation}
  \label{eq:bpp}
  \varphi_{k}
  =\arg\min_{\varphi}
   \Bigl\{\beta_{k}\,J(\varphi)
          +\int_{\Om} D_{R}(\varphi,\varphi_{k-1})\dx\Bigr\},
  \qquad
  J(\varphi)
  =\int_{\Om}\Bigl[\frac{c}{2}\varphi^{2}
     +\frac{G_c\eps}{2}|\nabla\varphi|^{2}-f\varphi\Bigr]\dx ,
\end{equation}
where $J$ is the phase-field energy at frozen $\bu$ and $p$, whose first
variation is the form \eqref{eq:aform}, and $D_{R}$ is the Bregman divergence
of a Legendre function $R$,
\begin{equation}
  \label{eq:bregman-div}
  D_{R}(\varphi,\psi)
  =R(\varphi)-R(\psi)-R'(\psi)\,(\varphi-\psi).
\end{equation}
Here, we take $R$ to be the Fermi--Dirac entropy of the feasible interval
$[0,\varphi_{\max}]$,
\begin{equation}
  \label{eq:entropy}
  R(\varphi)
  =\varphi\ln\varphi
   +(\varphi_{\max}-\varphi)\ln(\varphi_{\max}-\varphi),
  \qquad
  \varphi_{\max}:=\max\bigl(\varphi^{\,n-1},\,\varphi_{\mathrm{floor}}\bigr),
\end{equation}
which is the choice associated with a box constraint
in~\cite{keith2026proximal}. The upper end of the interval is the
irreversibility bound of \eqref{eq:Kn}, so that the feasible set is rebuilt at
every time step; a small floor $\varphi_{\mathrm{floor}}>0$
keeps the interval nondegenerate at nodes whose bound has reached zero. Unlike
a classical barrier, $R$ is finite at the bounds, and the singularity lies in
its derivative
\begin{equation}
  \label{eq:Rprime}
  R'(\varphi)=\ln\!\frac{\varphi}{\varphi_{\max}-\varphi},
\end{equation}
which diverges as $\varphi\to0$ and as $\varphi\to\varphi_{\max}$. The
minimizer of \eqref{eq:bpp} is therefore interior and feasibility is automatic,
whatever the value of $\beta_{k}$. In addition, the parameter $\beta_{k}$
weights the two terms of \eqref{eq:bpp} but does not enter the problem being
solved: for convex $J$, the sequence $\{\varphi_{k}\}$ converges to the
solution of \eqref{eq:VI} for any positive sequence with
$\sum_{k}\beta_{k}=\infty$, and no particular value of $\beta_{k}$ is
prescribed~\cite{keith2026proximal}. This is the sense in which the method
introduces no parameter that influences the converged solution, and it is what
distinguishes $\beta_{k}$ from a penalty parameter. By
Remark~\ref{rem:coef-sign} the convexity of $J$ is not guaranteed in the
poroelastic setting, and the convergence of the proximal iteration is then
observed rather than assured.

\subsection{Latent variable and the saddle-point system}
\label{sec:pg-latent}

The singularity of $R'$ makes \eqref{eq:bpp} awkward to discretize in
$\varphi$ directly. Following~\cite{keith2026proximal,castillon2026proximal},
we introduce the latent variable
\begin{equation}
  \label{eq:latent}
  \xi:=R'(\varphi)=\ln\!\frac{\varphi}{\varphi_{\max}-\varphi}
  \qquad\Longleftrightarrow\qquad
  \varphi=\Pi(\xi):=\frac{\varphi_{\max}}{1+e^{-\xi}},
\end{equation}
so that $\Pi$ maps the whole real line onto the open interval
$(0,\varphi_{\max})$ and the bounds hold for any finite $\xi$. Writing the
optimality conditions of \eqref{eq:bpp} in the pair $(\varphi_{k},\xi_{k})$
gives the saddle-point system solved at each proximal step: find
$\varphi_{k}$ and $\xi_{k}$ such that
\begin{subequations}
\label{eq:saddle}
\begin{align}
  \beta_{k}\,a\bigl(\varphi_{k};q\bigr)
  +\bigl(\xi_{k}-\xi_{k-1},\,q\bigr)
  &=0\qquad\forall\,q,
  \label{eq:saddle-phi}\\[2pt]
  \bigl(\varphi_{k}-\Pi(\xi_{k}),\,\eta\bigr)
  &=0\qquad\forall\,\eta,
  \label{eq:saddle-latent}
\end{align}
\end{subequations}
where $a(\cdot;\cdot)$ is the form \eqref{eq:aform} and $(\cdot,\cdot)$ is the
$L^{2}$ pairing, realized under nodal quadrature in
Section~\ref{sec:pg-disc}. The first equation is the stationarity of
\eqref{eq:bpp}, in which the Bregman term contributes the difference
$R'(\varphi_{k})-R'(\varphi_{k-1})=\xi_{k}-\xi_{k-1}$ of latent variables; the
second imposes the bound-preserving relation $\varphi_{k}=\Pi(\xi_{k})$
weakly. Only \eqref{eq:saddle-latent} is nonlinear, since $a$ is affine in
$\varphi$.

Two consequences of this structure are used below. The first
is that the constraint multiplier is available at no cost. Comparing
\eqref{eq:saddle-phi} with the KKT system \eqref{eq:KKT}, the quantity
\begin{equation}
  \label{eq:zeta}
  \zeta_{k}:=\frac{\xi_{k-1}-\xi_{k}}{\beta_{k}}
\end{equation}
approximates $\lambda_{0}-\lambda_{1}$, the multiplier of the box constraint,
in the lumped Riesz sense, and, when the iteration converges, the limit of $(\varphi_{k},\zeta_{k})$ is a KKT point of \eqref{eq:VI}. In
addition, $\zeta_{k}$ varies little between successive proximal steps once the
active set has settled, which is exploited in Section~\ref{sec:design}.

\begin{remark}
\label{rem:dual-multiplier}
The identification \eqref{eq:zeta} gives an estimate of the
multiplier at every proximal step, so that the residual of \eqref{eq:KKT} can
be evaluated at every step. We use it as the stopping criterion of the loop,
and in Section~\ref{sec:design} the same estimate supplies the initial guess of
the next proximal subproblem.
\end{remark}

\begin{figure}[!ht]
  \centering
  \includegraphics[width=0.92\linewidth]{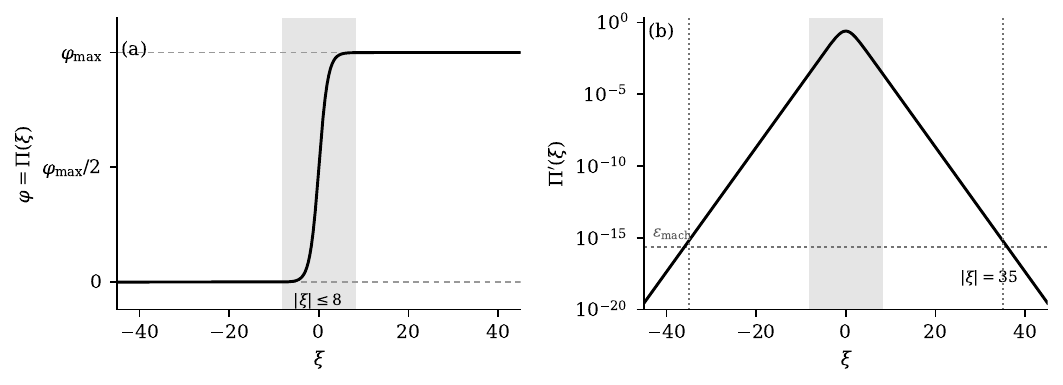}
  \caption{The bound map of the latent variable, drawn for a node whose
    irreversibility bound is $\varphi_{\max}$. (a)~$\varphi=\Pi(\xi)$ maps the
    real line onto $(0,\varphi_{\max})$, so that the box constraint holds for
    any finite latent value; the transition is completed over an interval of
    width of order ten. (b)~Its derivative $\Pi'(\xi)$, on a logarithmic scale.
    Beyond $|\xi|\approx35$ it falls below the double precision unit roundoff
    $\varepsilon_{\mathrm{mach}}$ (dashed), and a node with a latent value in
    that range carries no information about its distance from the bound. The
    shaded band is the interval to which the latent variable is seeded in
    Section~\ref{sec:design-tails}.}
  \label{fig:latent-map}
\end{figure}

The second consequence is that the latent variable accumulates. Rearranging
\eqref{eq:zeta} gives $\xi_{k}=\xi_{k-1}-\beta_{k}\zeta_{k}$, so that $\xi$
integrates the multiplier history, and the exponential tails of
\eqref{eq:latent} let $\varphi$ approach the bounds to machine precision at
finite $\xi$. The counterpart is the degeneracy
\begin{equation}
  \label{eq:Piprime}
  \Pi'(\xi)=\frac{\Pi(\xi)\bigl(\varphi_{\max}-\Pi(\xi)\bigr)}{\varphi_{\max}}
  \;\longrightarrow\;0
  \qquad\text{as }|\xi|\to\infty,
\end{equation}
illustrated in Figure~\ref{fig:latent-map}. Since $\Pi'(\xi)\sim
\varphi_{\max}e^{-|\xi|}$ in the tails, the derivative falls below the double
precision unit roundoff at a finite latent value, marked in
Figure~\ref{fig:latent-map}(b). We call a node saturated when its latent value
lies so far in a tail that $\Pi'(\xi_{i})$ is negligible: its phase field then
sits on the bound, and the node is insensitive to further proximal
steps. Such a node can leave its bound only after its latent
variable has returned to the transition region. The design of
Section~\ref{sec:design} takes this into account. Under fluid loading it
matters more, because the increment $\beta_{k}\zeta_{k}$ scales with the
crack-driving coefficient.

\subsection{Discretization and the reduced Newton step}
\label{sec:pg-disc}

The phase field and the latent variable are discretized in the same space
$\mathbb{Z}(\mathcal{T})$ of Section~\ref{sec:disc-space}.
Following~\cite[\S3.5]{castillon2026proximal}, all integrals in
\eqref{eq:saddle} are evaluated with a nodal Gauss--Lobatto quadrature rule
whose points coincide with the $\mathbb{Q}^{1}$ nodes. This enforces the bound
relation \eqref{eq:saddle-latent} pointwise at the nodes rather than in an
averaged sense, and it renders every mass-type pairing diagonal, with nodal
weights $m_{i}>0$; the reaction term of \eqref{eq:aform} is lumped likewise.
With $L_{ij}=\int_{\Om} G_c\,\eps\,\nabla w_{j}\!\cdot\!\nabla w_{i}\dx$ the
diffusion matrix, evaluated with the same rule, and $c_{i}$,
$f_{i}$ the nodal values of the coefficient and the load \eqref{eq:coef}, the
residuals of \eqref{eq:saddle} at an iterate $(\varphi,\xi)$ read,
for each independent node $i$,
\begin{equation}
  \label{eq:residuals}
  R^{\varphi}_{i}
  =\beta_{k}\bigl[m_{i}c_{i}\varphi_{i}+(L\varphi)_{i}
                  -m_{i}f_{i}\bigr]
   +m_{i}\bigl(\xi_{i}-\xi_{k-1,i}\bigr),
  \qquad
  R^{\xi}_{i}=m_{i}\bigl(\varphi_{i}-\Pi_{i}(\xi_{i})\bigr),
\end{equation}
and the Newton linearization is
\begin{equation}
  \label{eq:newton-block}
  \begin{pmatrix}
    \beta_{k}A & M\\[2pt] M & -C
  \end{pmatrix}
  \begin{pmatrix}
    \delta\varphi\\[2pt]\delta\xi
  \end{pmatrix}
  =-\begin{pmatrix} R^{\varphi}\\[2pt] R^{\xi}\end{pmatrix},
  \qquad
  \begin{aligned}
    A&=\mathrm{diag}(m_{i}c_{i})+L,\\
    M&=\mathrm{diag}(m_{i}),\\
    C&=\mathrm{diag}\bigl(m_{i}C^{d}_{i}\bigr),
  \end{aligned}
\end{equation}
where $C^{d}_{i}$ is $\Pi'_{i}(\xi_{i})$ safeguarded against the saturation of
Figure~\ref{fig:latent-map}, the precise form of which is given in
Section~\ref{sec:design}.

Because $M$ and $C$ are diagonal, by the nodal quadrature, and $C$
has positive entries, by the safeguard of Section~\ref{sec:design-mesh}, the
elimination of $\delta\xi$ is exact and requires no approximation of the Schur
complement.
Each Newton step therefore
reduces to a single scalar solve,
\begin{equation}
  \label{eq:schur}
  \bigl(\beta_{k}A+MC^{-1}M\bigr)\,\delta\varphi
  =-R^{\varphi}-MC^{-1}R^{\xi},
  \qquad
  MC^{-1}M=\mathrm{diag}\bigl(m_{i}/C^{d}_{i}\bigr),
\end{equation}
followed by the nodal back-substitution
\begin{equation}
  \label{eq:backsub}
  \delta\xi_{i}
  =\frac{\delta\varphi_{i}+\bigl(\varphi_{i}-\Pi_{i}(\xi_{i})\bigr)}
        {C^{d}_{i}} ,
\end{equation}
obtained from the second row of \eqref{eq:newton-block} on dividing by $m_{i}$.
This is a point of difference from the coupled saddle-point solve
of~\cite[\S3.6]{castillon2026proximal}: the nodal quadrature introduced there
to enforce the bounds pointwise also makes the reduction available, so that the
constrained phase-field update is carried out on a scalar system of the size of
the phase field alone.

The reduced matrix in \eqref{eq:schur} is symmetric, and the term $MC^{-1}M$ is positive with entries $m_{i}/C^{d}_{i}$ that become large at saturated nodes, where $C^{d}_{i}\approx\Pi'(\xi_{i})$ is small.
Without the fluid, $c_{i}\ge G_c/\eps>0$ and the matrix is positive definite,
so that \eqref{eq:schur} may be solved by the conjugate gradient method with
algebraic multigrid preconditioning. Under fluid loading this is no longer
assured, by Remark~\ref{rem:coef-sign}: where the pressure terms make $c_{i}$ negative, the diagonal of $\beta_{k}A$
receives negative contributions, and for $\beta_{k}$
large enough these are not compensated by $MC^{-1}M$. The solver used for
\eqref{eq:schur} must therefore tolerate an indefinite matrix, and we return to
this in Section~\ref{sec:design}.

After the inner Newton iteration, the phase field is set from the latent
variable by the nodal update
\begin{equation}
  \label{eq:projection}
  \varphi_{i}\leftarrow\Pi_{i}(\xi_{i}),
\end{equation}
which places it in $[0,\varphi_{\max,i}]$ to machine
precision, that is, in $[0,\varphi^{\,n-1}_{i}]$ up to the
floor of \eqref{eq:entropy}, and the hanging-node constraints are then
distributed.
The latter preserves
feasibility: the value at a hanging node $h$ is a convex
combination $\varphi_{h}=\sum_{m}c_{hm}\varphi_{m}$, with $c_{hm}\ge0$ and
$\sum_{m}c_{hm}=1$, of the values at its master nodes, and the bound field
satisfies the same constraint, so that
$0\le\varphi_{h}\le\sum_{m}c_{hm}\varphi^{\,n-1}_{m}=\varphi^{\,n-1}_{h}$.
The proximal Galerkin update therefore needs no projection onto the
admissible set.

The multiplier estimate \eqref{eq:zeta} supplies the stopping criterion of the
proximal loop. Here, we terminate on the discrete projected-gradient residual
of the constrained problem \eqref{eq:VI},
\begin{equation}
  \label{eq:kkt-stop}
  \max_{i}\bigl|\varphi_{i}
   -\mathrm{proj}_{[0,\varphi_{\max,i}]}(\varphi_{i}-\zeta_{i})\bigr|
  <\mathrm{tol}_{\mathrm{PG}},
\end{equation}
which vanishes exactly at a point satisfying \eqref{eq:KKT} and is evaluated
before the latent accumulation $\xi_{k-1}\leftarrow\xi_{k}$. In addition, we
note that the step-size test $\|\varphi_{k}-\varphi_{k-1}\|_{\infty}$ is not a
valid termination criterion under the bound map
\eqref{eq:latent}. While the latent variable of a saturated
node returns to the transition region, the phase field
moves only by $O(\Pi'(\xi))$ per proximal step, so that the step test can report convergence at a point where the multiplier is far
from satisfying \eqref{eq:KKT}.

Finally, we scale the proximity parameter by the energy release rate,
\begin{equation}
  \label{eq:beta-scale}
  \beta_{k}=\frac{\hat\beta_{k}}{G_c},
\end{equation}
so that $\hat\beta_{k}$ multiplies the form \eqref{eq:aform}
divided by $G_c$. Without loading, the two terms of \eqref{eq:saddle-phi} are
comparable when $\hat\beta_{k}$ is of the order of $\eps$. The rule by which
$\hat\beta_{k}$ is chosen is a solver-design question and is deferred to
Section~\ref{sec:design}.

\begin{figure}[t]
  \centering
  \resizebox{\textwidth}{!}{
  \begin{tikzpicture}[
    >=Latex, font=\small,
    box/.style={rounded corners=2pt, draw, thick, align=center,
                minimum height=9mm, minimum width=20mm, inner sep=4pt, fill=white},
    loop/.style={draw, densely dashed, rounded corners=7pt, inner sep=13pt},
    lbl/.style={font=\footnotesize\itshape},
    flow/.style={->, thick},
    ret/.style={->, thick, gray!70},
  ]
    % ---------- outer row: one fixed-stress iteration ---------------------
    \node[box] (extra) {build $\tilde\Phi$\\{\footnotesize \eqref{eq:pf-extra}}};
    \node[box, right=13mm of extra] (flow)
      {flow step\\{\footnotesize \eqref{eq:flow-step} $\to P^{n,j}$}};
    \node[box, right=13mm of flow] (usolve)
      {displacement solve\\{\footnotesize \eqref{eq:stagger-u} $\to\bU^{n,j}$}};
    \node[box, right=13mm of usolve, fill=black!7, very thick] (pg)
      {\textbf{PG phase-field}\\\textbf{solve} {\footnotesize($k$-loop)}};
    \node[box, right=13mm of pg] (fstest)
      {fixed stress\\{\footnotesize \eqref{eq:fs-stop}?}};
    \node[box, right=12mm of fstest] (out) {$(P^{n},\bU^{n},\Phi^{n})$};

    \draw[flow] (extra) -- (flow);
    \draw[flow] (flow) -- (usolve);
    \draw[flow] (usolve) -- (pg);
    \draw[flow] (pg) -- (fstest);
    \draw[flow] (fstest) -- node[above,font=\footnotesize] {yes} (out);

    % fixed-stress return
    \draw[ret] (fstest.south) |- ($(flow.south)+(0,-9mm)$)
       -- (flow.south);
    \node[lbl, black, anchor=north]
      at ($(flow.south)!0.5!(usolve.south)+(0,-9mm)$)
      {fixed-stress iteration $j\!\to\!j\!+\!1$};

    % ---------- inner row: the proximal loop ------------------------------
    \node[box, below=34mm of usolve, xshift=-6mm] (warm)
      {seed and initial guess of $\xi$,\\ set $\beta_k$};
    \node[box, right=11mm of warm] (newton)
      {inner Newton\\{\footnotesize \eqref{eq:schur}, \eqref{eq:backsub}}};
    \node[box, right=11mm of newton] (proj)
      {nodal update\\{\footnotesize $\varphi_i\!\leftarrow\!\Pi(\xi_i)$}};
    \node[box, right=11mm of proj] (kkt)
      {KKT residual\\{\footnotesize \eqref{eq:kkt-stop}?}};
    \draw[flow] (warm) -- (newton);
    \draw[flow] (newton) -- (proj);
    \draw[flow] (proj) -- (kkt);
    \draw[ret] (kkt.south) |- ($(warm.south)+(0,-9mm)$)
       -- (warm.south);
    \node[lbl, black, anchor=north]
      at ($(warm.south)!0.5!(kkt.south)+(0,-9mm)$)
      {proximal step $k\!\to\!k\!+\!1$ (update $\hat\beta$)};

    % ---------- expansion links -------------------------------------------
    \draw[->, thick, densely dotted, black!60]
      (pg.south west) .. controls +(0,-12mm) and +(0,14mm) .. (warm.north);
    \draw[->, thick, densely dotted, black!60]
      (kkt.north) .. controls +(0,16mm) and +(0,-12mm) .. (pg.south east);

    % ---------- dashed loop frames ----------------------------------------
    \begin{scope}[on background layer]
      \node[loop, fit=(extra)(flow)(usolve)(pg)(fstest)] (outerfit) {};
      \node[loop, fill=black!4, fit=(warm)(newton)(proj)(kkt)] (innerfit) {};
    \end{scope}
    \node[lbl, anchor=west] at ([yshift=2.2mm]outerfit.north west)
      {one time step: fixed-stress iteration $j$};
    \node[lbl, anchor=south] at ([yshift=0.4mm]innerfit.north)
      {proximal Galerkin loop $k$ \ (each step an inner Newton, $N\le N_{\max}$)};
  \end{tikzpicture}
  }
\caption{Solver architecture within one time step. The extrapolated phase field
  $\tilde\Phi$ is built once and held fixed. Each fixed-stress iteration
  solves the linear flow step, then the displacement subproblem, and then the
  constrained phase-field subproblem.   The highlighted block is the constrained
  phase-field solve, shown below as the proximal Galerkin loop. Only this block involves the latent variable.}
  \label{fig:pg-loops}
\end{figure}
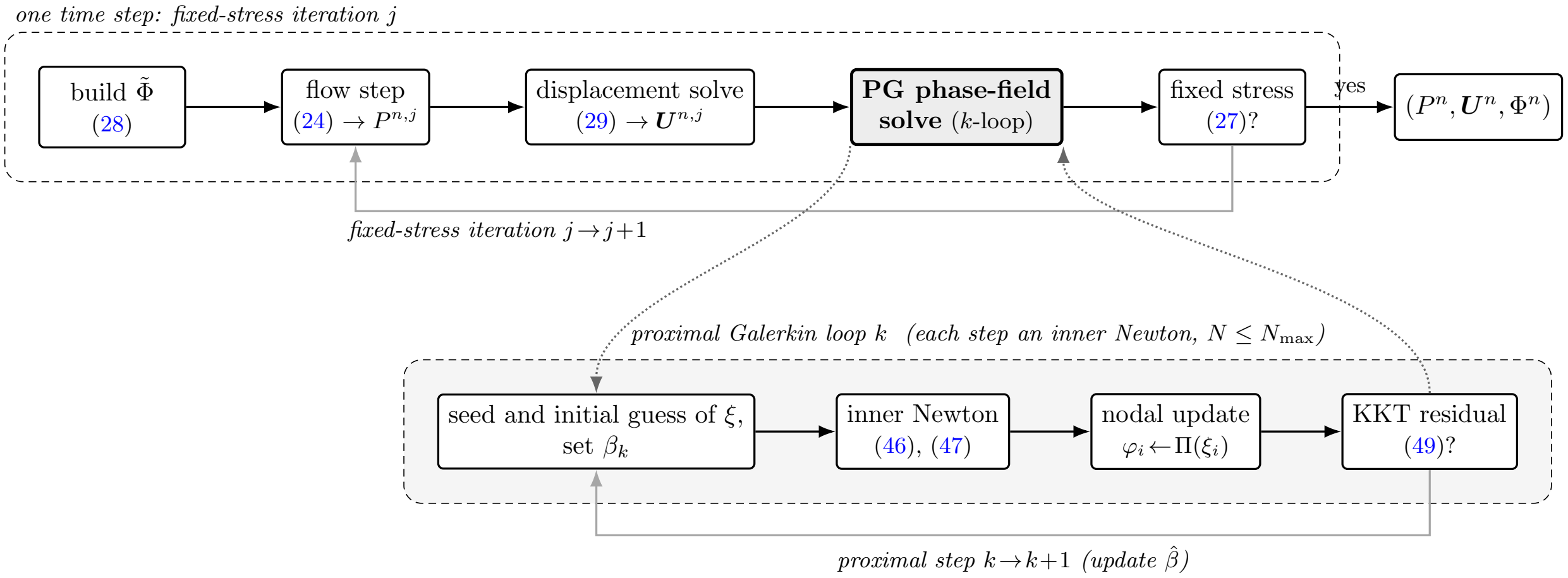

Figure~\ref{fig:pg-loops} collects the resulting iteration. Each proximal step
sets $\beta_{k}$, solves \eqref{eq:schur} and \eqref{eq:backsub} by the inner
Newton iteration, applies the nodal update \eqref{eq:projection}, and tests
\eqref{eq:kkt-stop}; the loop sits inside the
fixed-stress iteration of Section~\ref{sec:disc}. The seeding of the latent
variable at the start of each phase-field solve, the initial
guess of each proximal subproblem, the safeguard $C^{d}$ in
\eqref{eq:newton-block}, the stopping test of the inner Newton iteration and
the rule for $\hat\beta_{k}$ are the subject of Section~\ref{sec:design}.

\section{The proximal Galerkin iteration in the poroelastic regime}
\label{sec:design}

In the formulation of Section~\ref{sec:pg} the displacement and
the pressure enter the phase-field subproblem only through the scalar
coefficient $c$ of \eqref{eq:coef}, and the behavior of the proximal iteration
depends on the values that $c$ takes. Without the fluid,
$c=(1-\kappa)\mathcal{H}+G_c/\eps$ with
$\mathcal{H}\ge0$, so that $c$ is positive and bounded below
by $G_c/\eps$. Under fluid loading $c$ grows by orders of
magnitude and may become negative. The iteration is designed for these two
properties.

The coefficient grows by orders of magnitude, because the fluid pressure raises the elastic energy density $\mathcal{H}$
at the fracture and enters $c$ through the pressure terms of
\eqref{eq:coef}, and the
pressure rises until the fracture propagates. This affects the
latent variable: the increment applied to it at each proximal step is
$\beta_{k}\zeta_{k}$ by \eqref{eq:zeta}, and the multiplier $\zeta_{k}$ is of
the size of the driving force wherever the constraint is active, so that a
growing coefficient moves the latent variable at those nodes far into the
saturated tails of Figure~\ref{fig:latent-map}. Three things follow. The
residual at such nodes contains a term proportional to the
proximity parameter, so
that the stopping test of the inner Newton iteration is
measured in
units that do not scale with it (Section~\ref{sec:design-residual}).
A saturated node can leave its bound only after its latent
variable has returned to the transition region, so that the latent variable is
seeded inside the transition region, each
proximal subproblem is started from a point that already contains the
multiplier, and the step control lets a node
leave its bound in one step
(Section~\ref{sec:design-tails}).
The increment
$\beta_{k}\zeta_{k}$ also grows with the proximity parameter, so that the
parameter is increased only while the inner Newton iteration converges and is
bounded above (Section~\ref{sec:design-beta}).

The coefficient may become negative, since the pressure terms have no fixed sign,
as noted in Remark~\ref{rem:coef-sign}, and where the fracture is pressurized
they can outweigh $(1-\kappa)\mathcal{H}+G_c/\eps$. The consequence is that the
reduced system \eqref{eq:schur} loses definiteness, so that the linear solver
has to tolerate an indefinite matrix
(Section~\ref{sec:design-mesh}), which also treats the
constrained degrees of freedom that the adaptive mesh of
Section~\ref{sec:disc-adapt} introduces.

These considerations follow from the latent formulation and are
not specific to the benchmark. Section~\ref{sec:res-solver} reports the growth
and the sign of the coefficient on the benchmark and the behavior of the
resulting iteration.

\subsection{The residual scale at nodes against the bounds}
\label{sec:design-residual}
Consider the residual \eqref{eq:residuals} at the iterate with which a Newton
iteration begins. At a node in the interior of the feasible interval the latent
term is small and $R^{\varphi}_{i}$ is the discrete phase-field equation scaled
by $\beta_{k}$. At a node against a bound the latent term is not
small.
The increment applied to the latent variable at the preceding proximal step was
$\beta_{k-1}\zeta_{k-1,i}$ by \eqref{eq:zeta}, and since the multiplier changes
little between steps once the active set has settled, the latent term of that
row is of size
\begin{equation}
  \label{eq:res-inflation}
  m_{i}\bigl|\xi_{i}-\xi_{k-1,i}\bigr|
  \;\sim\;\beta_{k}\,m_{i}\,|\zeta_{i}| ,
\end{equation}
proportional to the proximity parameter and to the driving force.
If the Newton iteration starts from the previous iterate, this
term is missing from the starting point, and the first residual of the row has
this size. For large $\beta_{k}$ it is then the largest entry of the
residual. The row is affine in the increment, so it is resolved in one step;
it is nevertheless the value against which a relative stopping test is
measured. With the initial guess of
Section~\ref{sec:design-tails} the starting point already contains this term,
and the first residual of the row is small.
That initial guess requires the multiplier of the previous
proximal step. The first proximal step of each phase-field solve has none and
starts from the seed, at a proximity parameter that may already be large
because it is carried over from the previous solve
(Section~\ref{sec:design-beta}).

A test of the form
$\|r\|_{\infty}<\theta\,\|r_{0}\|_{\infty}$ is therefore unreliable when the
iteration starts from the previous iterate.
Its reference value is set by rows
that are affine and converge in one step, and it grows in proportion to
$\beta_{k}$. The rows where the iteration is nonlinear are those
of the nodes in the transition region. There the latent variable changes by an
amount of order one in a proximal step, so the residual does not grow with
$\beta_{k}$. The ratio of the two residuals thus grows in proportion to
$\beta_{k}$, and a relative test accepts the nonlinear rows at a residual that
is larger by this ratio. Since $\beta_{k}$ grows by several orders of magnitude
within one phase-field solve, the Newton iteration
can then be stopped before
these rows have converged, and the proximal step is inexact.

We therefore measure the residual in the units of the
phase-field update. Let $D$ be the diagonal of the reduced matrix of
\eqref{eq:schur},
\begin{equation}
  \label{eq:diag}
  D_{ii}=\beta_{k}\bigl(m_{i}c_{i}+L_{ii}\bigr)+\frac{m_{i}}{C^{d}_{i}},
\end{equation}
and take
\begin{equation}
  \label{eq:res-scaled}
  \varrho:=\max_{i}\Bigl|\frac{r_{i}}{\max(|D_{ii}|,\,\delta\,m_{i})}\Bigr|,
\end{equation}
where $r$ is the right-hand side of \eqref{eq:schur}, $C^{d}_{i}$ is the
safeguarded derivative \eqref{eq:Cd}, and $\delta>0$ guards the division. The
quantity $\varrho$ is the largest phase-field update that a Jacobi step on
\eqref{eq:schur} would produce, so it carries the units of $\varphi$ and
requires no reference value. This is the relevant quantity,
because the fixed-stress iteration uses the phase field and not the residual:
$\varrho$ estimates how far the phase field still has to move. At a saturated
row $C^{d}_{i}$ is small, so $D_{ii}$ is large, and the residual
\eqref{eq:res-inflation} is scaled down by the same factor. At an unsaturated
row the residual is divided by the diagonal of that row, and the result is the
update that remains to be made.
The inner iteration terminates on
$\varrho<\mathrm{tol}_{N}$, and the same quantity is used for the backtracking
of Section~\ref{sec:design-tails}. The tolerance
$\mathrm{tol}_{N}$ does not have to be adjusted as $\beta_{k}$ grows.

\subsection{The latent tails}
\label{sec:design-tails}

A saturated node can leave its bound only after its latent variable has returned to the transition region
(Section~\ref{sec:pg-latent}).
Three places in
the iteration decide whether that happens: the value at which $\xi$ starts in a phase-field solve, the point from which each proximal
subproblem is started, and what the step control does to a node that is leaving its bound.

\paragraph{Seeding.}
At the beginning of a phase-field solve the latent variable
must be initialized
consistently with a given phase field $\varphi^{\star}$, which by
\eqref{eq:latent} means $\xi=R'(\varphi^{\star})$. This cannot be used directly, since a node at its bound maps to an infinite latent
value. Here, we clamp the latent variable,
\begin{equation}
  \label{eq:seed}
  \xi_{i}=\mathrm{clip}_{[-\xi_{\mathrm{s}},\,\xi_{\mathrm{s}}]}
          \bigl(R'(\varphi^{\star}_{i})\bigr),
\end{equation}
with $\xi_{\mathrm{s}}$ chosen at the edge of the transition region of
Figure~\ref{fig:latent-map}, and with $R'$ extended by its
limiting values $\pm\infty$ outside $(0,\varphi_{\max})$. The associated
perturbation of the phase field is
of size $\varphi_{\max}e^{-\xi_{\mathrm{s}}}$, which is small and is removed in the course of the proximal iteration, and a node seeded at
the edge of the band can move, whereas a saturated node cannot.

The seed is taken from the extrapolated phase field
$\tilde\varphi$ of
\eqref{eq:pf-extra}, which is smaller than $\varphi^{\,n-1}$ wherever the crack
is advancing and therefore places those nodes off their bound and inside the
transition region, on the side they are about to leave; a seed
taken from $\varphi^{\,n-1}$ would place them on their bound. In the later
fixed-stress iterations of a time step the seed is the smaller of
$\tilde\varphi$ and the phase field of the previous fixed-stress iteration.

\paragraph{Initial guess of each proximal subproblem.}
The subproblem of proximal step $k$ is solved by a Newton
iteration in the latent
variable, for which there are two natural starting points. The
first is the previous
iterate,
\begin{equation}
  \label{eq:start-prev}
  \xi^{0}_{k,i}=\xi_{k-1,i},
\end{equation}
at which the proximal term of \eqref{eq:saddle} vanishes, so that the first Newton step must rebuild the multiplier, a change of the latent variable of size
$\beta_{k}\zeta_{k-1,i}$
that grows with the proximity parameter. The second carries the multiplier
estimate \eqref{eq:zeta} of the previous step over,
\begin{equation}
  \label{eq:warm-start}
  \xi^{0}_{k,i}=\xi_{k-1,i}-\beta_{k}\,\zeta_{k-1,i},
\end{equation}
which is the initial guess of Algorithm~1 in \cite{ErnKeithKimMasriRiviere}
expressed in the latent variable; it removes that step, and the inner
iteration then converges in a number of steps that does not grow with
$\beta_{k}$ (Section~\ref{sec:res-solver}).

We choose between the two node by node. The guess
\eqref{eq:warm-start} assumes that the multiplier changes little from one proximal
step to the next. That holds at a node in a tail of the map, $|\xi_{k-1,i}|\ge
b$, and fails at
a node inside the transition region, $|\xi_{k-1,i}|<b$, whose multiplier
changes sign as the node leaves its bound. A tail node
is therefore started from \eqref{eq:warm-start} and a node in the transition
region from \eqref{eq:start-prev}. On the benchmark of
Section~\ref{sec:results} the nodes in the transition region are those at the
crack tips and in the damaged zone around the fracture (Figure~\ref{fig:node-state}).

\paragraph{Crossing under backtracking.}
The inner Newton iteration is globalized by backtracking on the residual
$\varrho$ of \eqref{eq:res-scaled}. When a node
held at a bound is released, its Newton step takes $\xi_{i}$
across the whole
transition region at once; the residual rises, and a halved
step returns the node to the tail it came from. The step control therefore
distinguishes the nodes by their position on the map: a node in a tail is
given its full step, a node entering the
transition region is placed at its edge,
a step inside the transition region is limited to its
half-width $b$, and
the halving acts on the nodes inside. A node then leaves its
tail in a single Newton step, whatever its latent value was, and this is not
undone by the backtracking.

\subsection{The proximity parameter}
\label{sec:design-beta}

By Section~\ref{sec:pg-bregman} the proximity parameter does not influence the
converged solution, and any positive sequence with $\sum_{k}\beta_{k}=\infty$
suffices.
It does influence the cost. A large $\beta_{k}$
makes the proximal iteration converge in few
steps, but the increment applied to the latent variable is
$\beta_{k}\zeta_{k}$, and
with a driving force that grows by orders of magnitude this increment does too,
while the transition region of Figure~\ref{fig:latent-map} remains of width of
order ten. A proximal step with a large parameter therefore
moves nodes across the whole transition region at once, and its Newton
iteration needs more steps (Section~\ref{sec:res-solver}).

We therefore adapt the parameter to the convergence of the inner Newton iteration. It is grown geometrically whenever the inner Newton
iteration
converges and shrunk when it does not,
\begin{equation}
  \label{eq:beta}
  \hat\beta_{k+1}=
  \begin{cases}
    r\,\hat\beta_{k}, & \text{the inner Newton iteration converged},\\[2pt]
    \hat\beta_{k}/r,  & \text{otherwise},
  \end{cases}
  \qquad r>1,
\end{equation}
and confined to $[\hat\beta_{0},\hat\beta_{\max}]$. The lower limit is what
guarantees the divergent sum required in Section~\ref{sec:pg-bregman}, which is
therefore satisfied by any admissible sequence; the growth affects the number of proximal steps and not the limit. The
upper limit bounds the increment $\beta_{k}\zeta_{k}$ of the
latent variable at the nodes against the bounds.

A step whose inner Newton iteration does not converge is not
accepted: $(\varphi,\xi)$ is restored to its value at the start of the step
before the parameter is reduced and the step retried.

Finally, the parameter is carried from one phase-field solve
to
the next within a time step. The first solve of a step begins
at
$\hat\beta_{0}$ and increases the parameter by
\eqref{eq:beta}. Every later solve,
one per further fixed-stress iteration, begins at the
parameter its predecessor reached. These solves have the same
subproblem with
the pressure and the displacement of the new iteration, and at
the parameter
already reached they converge in a few proximal steps, so that the increase from $\hat\beta_{0}$ is not repeated in every
fixed-stress iteration
(Section~\ref{sec:res-solver}). A new time step, and a step repeated on a
refined mesh (Section~\ref{sec:disc-adapt}), begin again at $\hat\beta_{0}$,
since the bound field and the operator have changed.

\subsection{The reduced system and the adaptive mesh}
\label{sec:design-mesh}

The remaining provisions concern the matrix that the inner Newton iteration
solves and the mesh on which it is assembled.

\paragraph{The coercivity guard.}
The back-substitution \eqref{eq:backsub} divides by $C^{d}_{i}$, which must
therefore be bounded away from zero even where $\Pi'$ underflows. A fixed floor
$C^{d}_{i}=\Pi'_{i}+\omega$ is unsatisfactory, because at the nodes that pass
between a tail and the transition region $\Pi'_{i}$ is itself comparable to
any floor small enough to be harmless elsewhere, and the floor then damps the
Newton step at those nodes. Here, we make the safeguard relative,
\begin{equation}
  \label{eq:Cd}
  C^{d}_{i}=\Pi'_{i}(\xi_{i})\,(1+\omega_{\mathrm{rel}})+\omega_{\mathrm{abs}},
\end{equation}
so that the perturbation is proportional to $\Pi'$ wherever $\Pi'$ is not
negligible, and the absolute term acts only where it is. At rows whose latent
variable has saturated to the point that $\Pi'$
falls below $\omega_{\mathrm{sat}}$, the residual $R^{\xi}_{i}$ is set to
zero rather than evaluated, since $\varphi_{i}-\Pi_{i}(\xi_{i})$ is then a
difference of quantities that agree to within that tolerance:
the diagonal $m_{i}/C^{d}_{i}$ of \eqref{eq:schur} confines $\delta\varphi_{i}$
to the same size at such a row.

\paragraph{The indefinite reduced system.}
Where the pressure terms make $c<0$, the reduced matrix of \eqref{eq:schur}
may no longer be positive definite: the diagonal contribution
$\beta_{k}m_{i}c_{i}$ is
negative at those nodes and, for $\beta_{k}$ large, is not compensated by the
term $m_{i}/C^{d}_{i}$ coming from the latent block. The matrix remains
symmetric, so the reduction of Section~\ref{sec:pg-disc} is unaffected and only
the linear solver has to change: we use the conjugate gradient method when
$c\ge0$ at all nodes and GMRES otherwise. The preconditioner
remains algebraic multigrid.

\paragraph{Constrained degrees of freedom.}
The predictor--corrector adaptivity of Section~\ref{sec:disc-adapt} produces
meshes with hanging nodes, whose values are determined by interpolation from
the adjacent coarse element. Such a degree of freedom is not an unknown of the
problem and carries no bound of its own, so the latent variable is not defined
at it: the relation $\varphi=\Pi(\xi)$ is imposed at the independent nodes, and
the value at a constrained node follows from the interpolation, which preserves
feasibility as noted in Section~\ref{sec:pg-disc}. The latent variable is
therefore a
vector on the independent nodes rather than a function in
$\mathbb{Z}(\mathcal{T})$. The pairings of \eqref{eq:saddle} that involve it
are the lumped pairings over the independent nodes, and the constrained nodes
enter \eqref{eq:saddle} only through the form $a(\varphi;q)$, in which the
interpolation is part of the trial and test functions as in any conforming
discretization with hanging nodes. A constrained row accordingly carries none
of the latent terms of \eqref{eq:residuals} and is excluded from
\eqref{eq:kkt-stop}.

Neither of the two alternatives is correct. A latent variable cannot be
assigned to the constrained nodes by interpolation, as $\varphi$ is, because
the constraint is linear and the map $\Pi$ is not. And if the constrained rows
keep their latent terms, these terms either remain as a residual that no
proximal step reduces, since no step acts on those rows, or, on condensation,
are added to the rows of the master nodes, where they make the multiplier
estimate \eqref{eq:zeta} wrong at the refinement interfaces. This treatment is
therefore needed in any implementation of the method on a mesh with hanging
nodes.

\subsection{The overall algorithm}
\label{sec:design-algorithm}

Each fixed-stress iteration solves three subproblems in sequence:
the flow step for $P$, the displacement subproblem for $\bU$, and the
constrained phase-field subproblem for $\Phi$, in which the latent variable
$\xi$ is an additional unknown. The linear systems are those of the pressure,
of the Newton steps for the displacement, and the scalar system
\eqref{eq:schur} for the phase-field increment; the latent increment follows
node by node from \eqref{eq:backsub} and does not enter a linear system.

The proximal loop is terminated by the test \eqref{eq:kkt-stop}. The test is
applied from the second proximal step on, because at the first step the
multiplier estimate \eqref{eq:zeta} is measured from the seed.
Its tolerance is tied to the fixed-stress iteration: in fixed-stress iteration
$j$ the phase-field solve is stopped once the residual of \eqref{eq:kkt-stop}
is below
\begin{equation}
  \label{eq:tol-pg}
  \mathrm{tol}_{\mathrm{PG}}^{\,j}
  =\min\bigl\{\max\{r^{\,j-1},\,\mathrm{tol}_{\min}\},\,\mathrm{tol}_{\max}\bigr\},
  \qquad
  r^{\,j-1}=\|\Phi^{\,n,j-1}-\Phi^{\,n,j-2}\|_{L^{2}(\Omega)},
\end{equation}
where $r^{\,j-1}$ is the phase-field residual of the fixed-stress
test \eqref{eq:fs-stop} at the previous iteration. For $j=1$ we
use the most recent residual of that test, and at the first time step
$\mathrm{tol}_{\min}$. The phase field of an early fixed-stress iteration is
replaced in the next iteration, so it does not need to be more accurate than
the current fixed-stress residual. While the pressure is far from converged,
the proximal loop therefore stops early. As the fixed-stress iteration
converges, the tolerance decreases with its residual and is of the order of
$\mathrm{TOL}_{\mathrm{FS}}$ in the last iterations of a time step. Since the
proximity parameter is carried from one phase-field solve to the next, the
following solves continue to increase it from the value at which an earlier
solve stopped.

Algorithm~\ref{alg:pg} summarizes the scheme. It is the mechanics step of
Algorithm~\ref{alg:fixedstress}: one fixed-stress iteration calls it
once, with the pressure of that iteration as data, and it
returns the displacement and the phase field to which the fixed-stress test
\eqref{eq:fs-stop} is then applied.
The tolerances and the parameters of \eqref{eq:seed}, \eqref{eq:beta},
\eqref{eq:Cd}, and \eqref{eq:tol-pg} are given with the
numerical results in Section~\ref{sec:results}.

\begin{algorithm}[H]
\SetKwInOut{Input}{Input}\SetKwInOut{Output}{Output}
\DontPrintSemicolon
\Input{$\varphi^{\,n-1}$, $\tilde\varphi$, $\Phi^{\,n,j-1}$, the pressure $P^{\,n,j}$, the tolerance $\mathrm{tol}_{\mathrm{PG}}^{\,j}$ of \eqref{eq:tol-pg}, and
       the proximity parameter $\hat\beta$ carried over from the previous
       fixed-stress iteration (Section~\ref{sec:design-beta}).}
\Output{$\bU^{\,n,j}$ and $\Phi^{\,n,j}$ with
        $0\le\Phi^{\,n,j}\le\Phi^{\,n-1}$.}
\BlankLine
solve the displacement subproblem \eqref{eq:stagger-u} for $\bU^{\,n,j}$\;
seed the latent variable $\xi$ by \eqref{eq:seed}
  from $\varphi^{\star}=\min(\tilde\varphi,\Phi^{\,n,j-1})$\;
\For(\tcp*[f]{proximal loop}){$k=1,2,\dots,k_{\max}$}{
  set $\beta_{k}\leftarrow\hat\beta/G_c$ and the initial guess by
    \eqref{eq:start-prev} and \eqref{eq:warm-start}\;
  solve \eqref{eq:saddle} by Newton's method, each step by \eqref{eq:schur}
    and \eqref{eq:backsub}, until $\varrho<\mathrm{tol}_{N}$ in
    \eqref{eq:res-scaled}\;
  set $\varphi_{i}\leftarrow\Pi_{i}(\xi_{i})$ and update $\hat\beta$ by
    \eqref{eq:beta}\;
  \lIf{$k\ge2$ \KwSty{and} \eqref{eq:kkt-stop} holds with
    $\mathrm{tol}_{\mathrm{PG}}^{\,j}$}{\textbf{break}}
}
set $\Phi^{\,n,j}\leftarrow\varphi$\;
\caption{The mechanics step within one fixed-stress iteration
  of Algorithm~\ref{alg:fixedstress}: the displacement solve, followed by the
  proximal Galerkin phase-field solve. A proximal step whose Newton iteration
  does not converge is rejected (Section~\ref{sec:design-beta}). The
  individual steps are described in
  Sections~\ref{sec:design-residual}--\ref{sec:design-mesh}.}
\label{alg:pg}
\end{algorithm}

\section{Numerical results}
\label{sec:results}

We assess the scheme on fluid-driven fracture propagation in two dimensions,
with the primal--dual active-set strategy
of~\cite{HeisterWheelerWick2015} as reference.
This reference solver was verified against analytical solutions
and published results in~\cite{WheWiLee20,lee2016pressure}, and the configurations of
Examples~1 and~2 follow the fluid-driven fracture examples studied there.
Both solvers are implemented in
IPACS~\cite{WheWiLee20}. They differ only in the
treatment of the constrained phase-field update: the flow step, the
displacement equation and its linear solver, the mesh
adaptivity and every tolerance
of the outer loops are the same, and the phase-field
subproblem differs only by the nodal quadrature of
Section~\ref{sec:pg-disc}, which the reference does not use, so that any
difference between the two is attributable to the constraint solver alone.

\subsection{Example 1. Propagation of a single fracture}
\label{sec:example1}

The computational domain is the square $\Om=(0,4)^{2}$ with an initial vertical fracture
of length $0.4$ along $x=2$, occupying $y\in[1.8,2.2]$ and prescribed through
the initial phase field $\varphi_{0}$. Fluid is injected at its center by a
point source $q$, which is increased over the first two time
steps and then held constant. The boundary conditions are homogeneous
Dirichlet for the displacement on $\partial\Om$ and homogeneous Neumann for the
pressure and the phase field.
The initial pressure is zero.
Table~\ref{tab:params-physical}
lists the material and fluid parameters.

The mesh is obtained from five global and four local pre-refinements around the
initial fracture and is then refined by the predictor--corrector strategy of
Section~\ref{sec:disc-adapt}, with elements flagged where $\varphi<C_{A}$.
The regularization length is tied to the finest cell,
$\eps=2h_{\min}$, where $h_{\min}=0.01105$ is the diameter of
the finest cells, squares of side $4/2^{9}$, so that $\eps=0.0221$.
The time step is $\Delta t=0.01$, and $61$ time steps are
computed, by which time the fracture tips are close to the
boundary of the domain. In the figures the time steps are numbered
$n=0,\dots,60$. The fixed-stress iteration is terminated at
$\mathrm{TOL}_{\mathrm{FS}}=10^{-4}$.
The pressure system is solved by a sparse direct solver, each
Newton step of the displacement by GMRES with a block-diagonal algebraic
multigrid preconditioner, and the reduced system \eqref{eq:schur} by the
conjugate gradient method or by GMRES, both with algebraic multigrid, as
described in Section~\ref{sec:design-mesh}. The reference uses the same
pressure solver and solves its coupled displacement--phase-field Newton steps
with the same GMRES solver.
Table~\ref{tab:params-solver} lists the parameters of the proximal Galerkin
solver introduced in Sections~\ref{sec:pg} and~\ref{sec:design}.

\begin{table}[!ht]
\centering
\small
\begin{minipage}[t]{0.47\textwidth}
  \centering
  \begin{tabular}[t]{llr}
    \toprule
    symbol & quantity & value\\
    \midrule
    $E$       & Young modulus            & $1\times10^{8}$\\
    $\nu$      & Poisson ratio            & $0.2$\\
    $G_c$      & energy release rate      & $1$\\
    $\kappa$   & bulk regularization      & $10^{-10}h_{\min}$\\
    $\alpha$   & Biot coefficient         & $1$\\
    $M$        & Biot modulus             & $1\times10^{8}$\\
    $K_{R}$    & reservoir permeability   & $1\times10^{-12}$\\
    $K_{F}$    & fracture permeability    & $K_{R}+w^{2}/12$\\
    $\eta_{R},\eta_{F}$ & fluid viscosities & $1\times10^{-3}$\\
    $c_{F}$    & fluid compressibility    & $1\times10^{-8}$\\
    $q$        & injection rate           & $2.5$\\
    $x_{1},x_{2}$ & indicator thresholds  & $0.2,\ 0.8$\\
    $C_{A}$    & refinement threshold     & $0.8$\\
    \bottomrule
  \end{tabular}
\captionof{table}{Material, fluid and model parameters.}
\label{tab:params-physical}
\end{minipage}
\hfill
\begin{minipage}[t]{0.51\textwidth}
  \centering
  \begin{tabular}[t]{llr}
    \toprule
    symbol & quantity & value\\
    \midrule
    $\hat\beta_{0}$            & initial proximity parameter   & $10^{-2}$\\
    $r$                        & growth factor            & $2$\\
    $\hat\beta_{\max}$         & largest proximity parameter       & $10^{6}$\\
    $\xi_{\mathrm{s}}$         & latent seed clamp        & $8$\\
    $b$       & transition band half-width & $8$\\
    $\omega_{\mathrm{rel}}$    & relative guard           & $10^{-3}$\\
    $\omega_{\mathrm{abs}}$    & absolute guard           & $10^{-12}$\\
    $\omega_{\mathrm{sat}}$    & saturation threshold for $R^{\xi}$ & $10^{-10}$\\
    $\varphi_{\mathrm{floor}}$ & floor of the interval    & $10^{-9}$\\
    $\mathrm{tol}_{N}$         & inner Newton tolerance   & $10^{-8}$\\
    $\delta$                   & diagonal floor           & $10^{-8}$\\
    $N_{\max}$                 & largest number of Newton steps      & $25$\\
    $\mathrm{tol}_{\min}$ & proximal tolerance, lower limit & $10^{-7}$\\
    $\mathrm{tol}_{\max}$ & proximal tolerance, upper limit & $10^{-3}$\\
    $k_{\max}$                 & largest number of proximal steps   & $80$\\
    \bottomrule
  \end{tabular}
  \captionof{table}{Parameters of the proximal Galerkin solver.}
  \label{tab:params-solver}
\end{minipage}
\end{table}

\begin{figure}[!ht]
    \centering

    \begin{subfigure}[b]{0.25\textwidth}
        \centering
        \includegraphics[width=\textwidth]{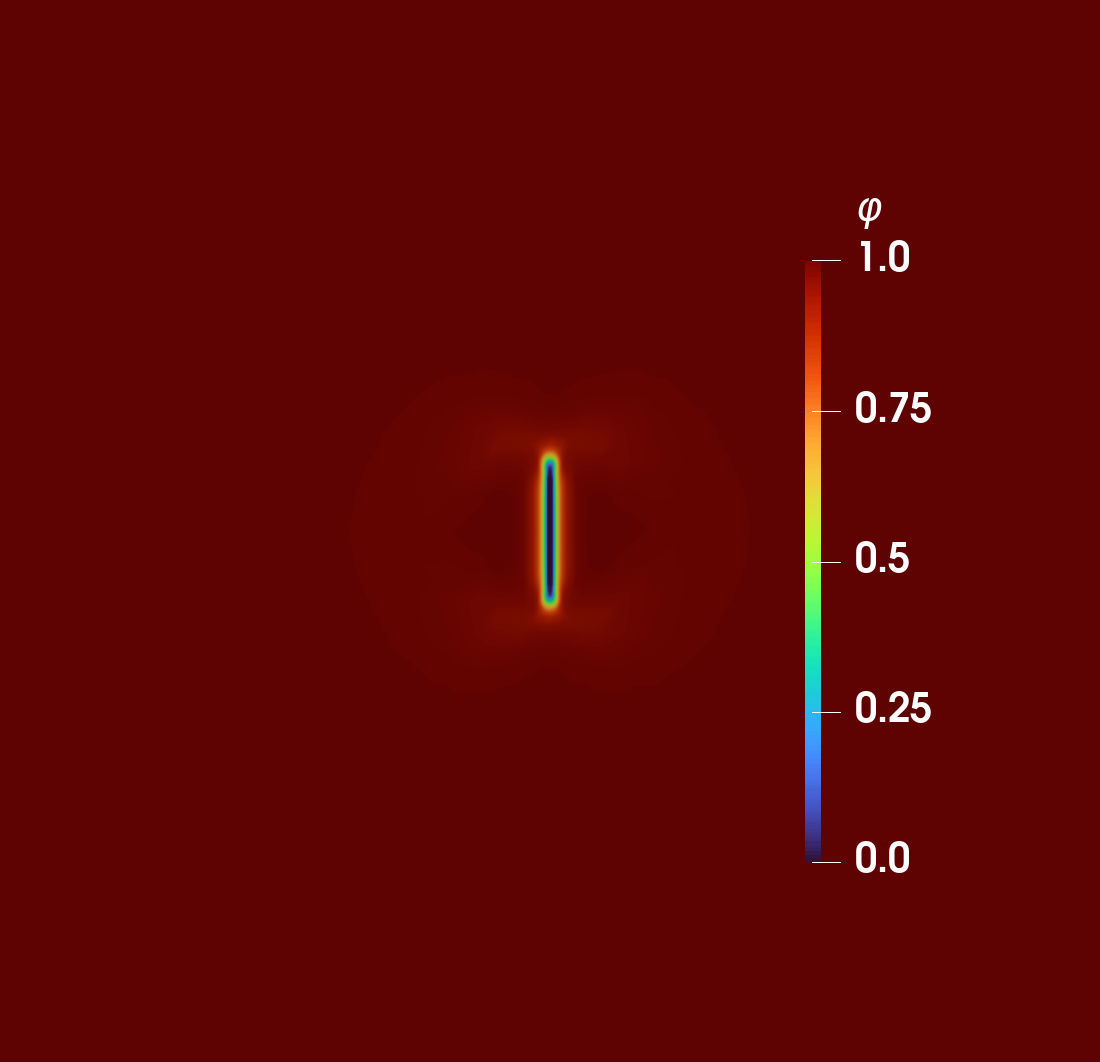}
        \caption{$\varphi$ at $n=10$}
        \label{fig:sub1}
    \end{subfigure}
    \hfill
    \begin{subfigure}[b]{0.25\textwidth}
        \centering
        \includegraphics[width=\textwidth]{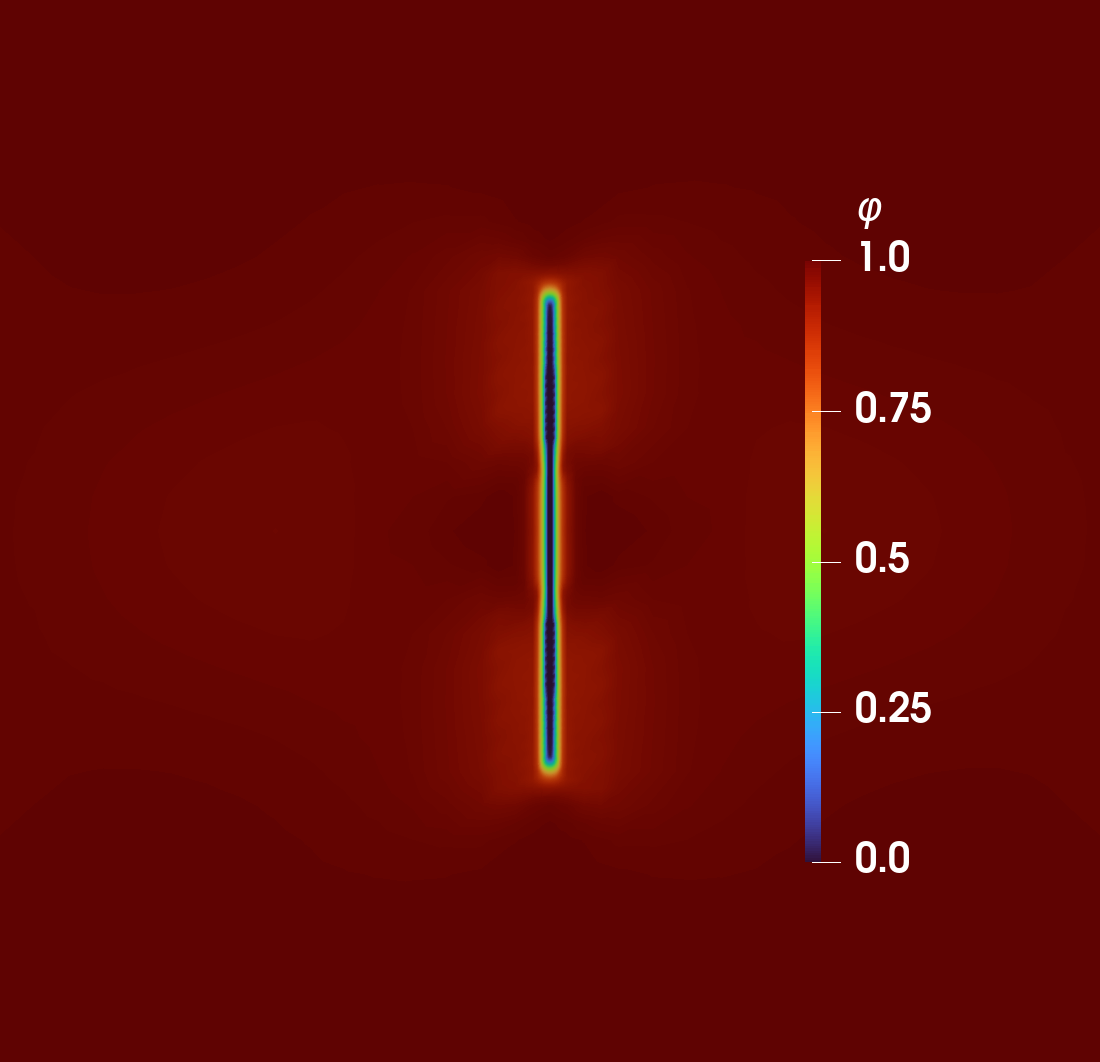}
        \caption{$\varphi$ at $n=30$}
        \label{fig:sub2}
    \end{subfigure}
    \hfill
    \begin{subfigure}[b]{0.25\textwidth}
        \centering
        \includegraphics[width=\textwidth]{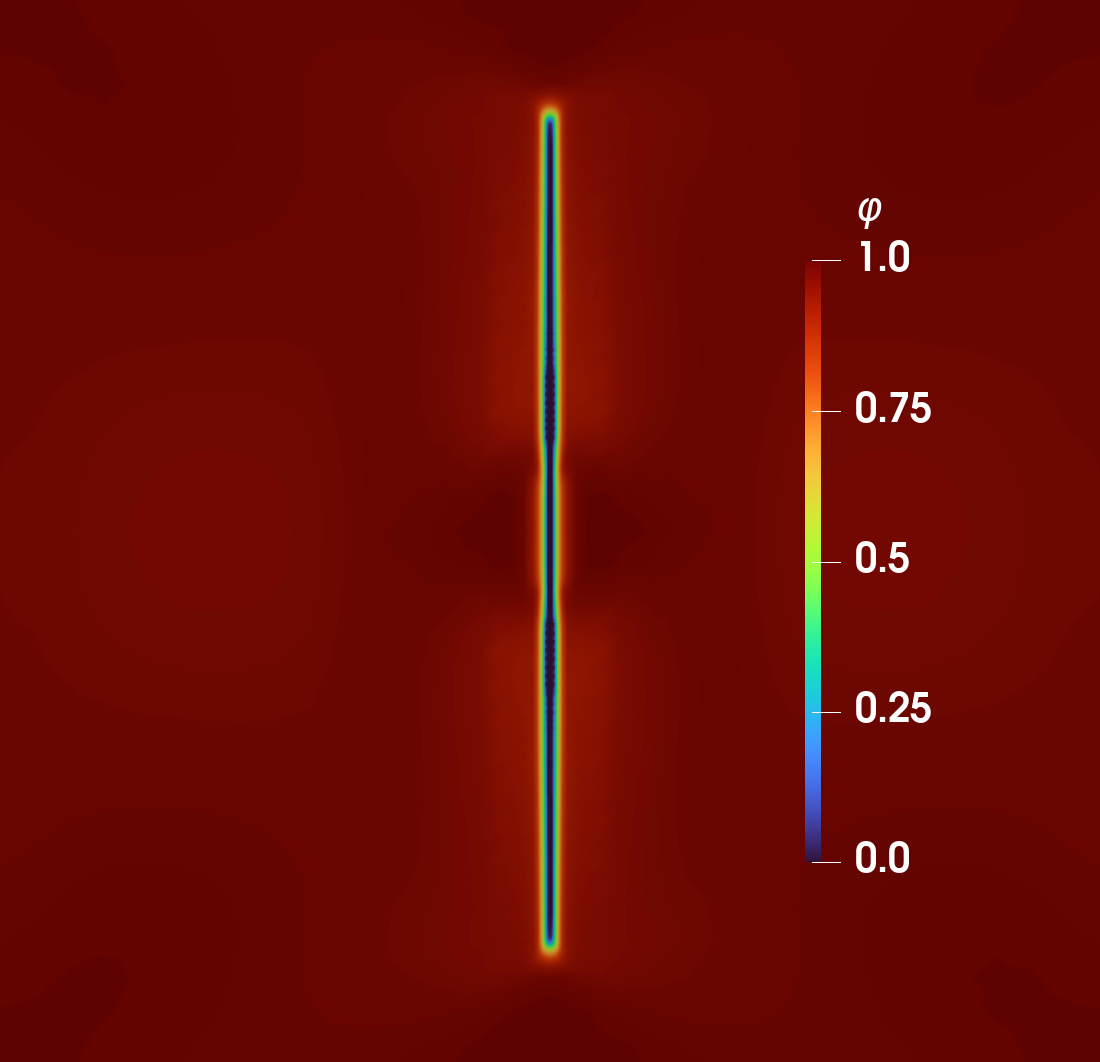}
        \caption{$\varphi$ at $n=60$}
        \label{fig:sub3}
    \end{subfigure}

    \vspace{1em}

    \begin{subfigure}[b]{0.25\textwidth}
        \centering
        \includegraphics[width=\textwidth]{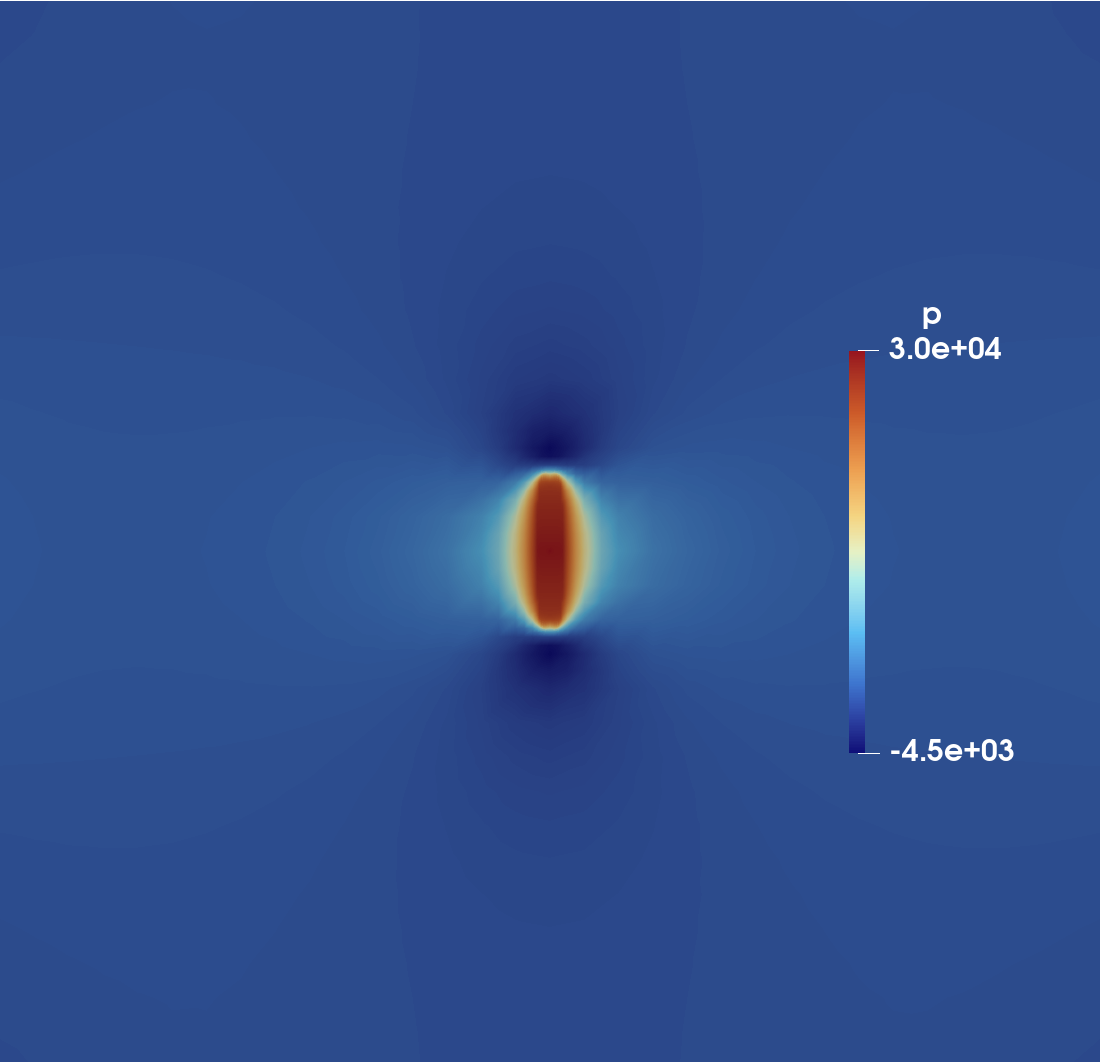}
        \caption{$p$ at $n=10$}
        \label{fig:sub4}
    \end{subfigure}
    \hfill
    \begin{subfigure}[b]{0.25\textwidth}
        \centering
        \includegraphics[width=\textwidth]{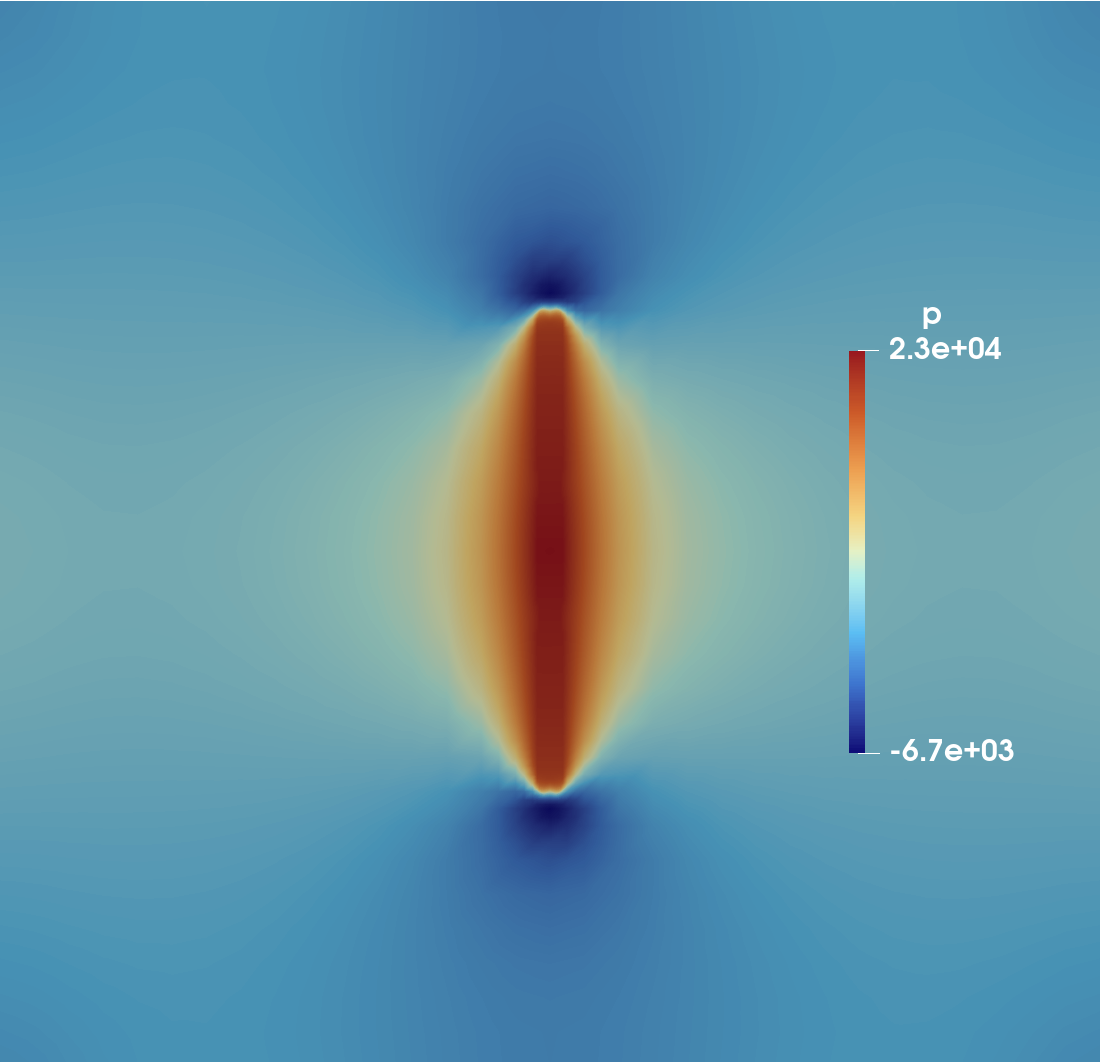}
        \caption{$p$ at $n=30$}
        \label{fig:sub5}
    \end{subfigure}
    \hfill
    \begin{subfigure}[b]{0.25\textwidth}
        \centering
        \includegraphics[width=\textwidth]{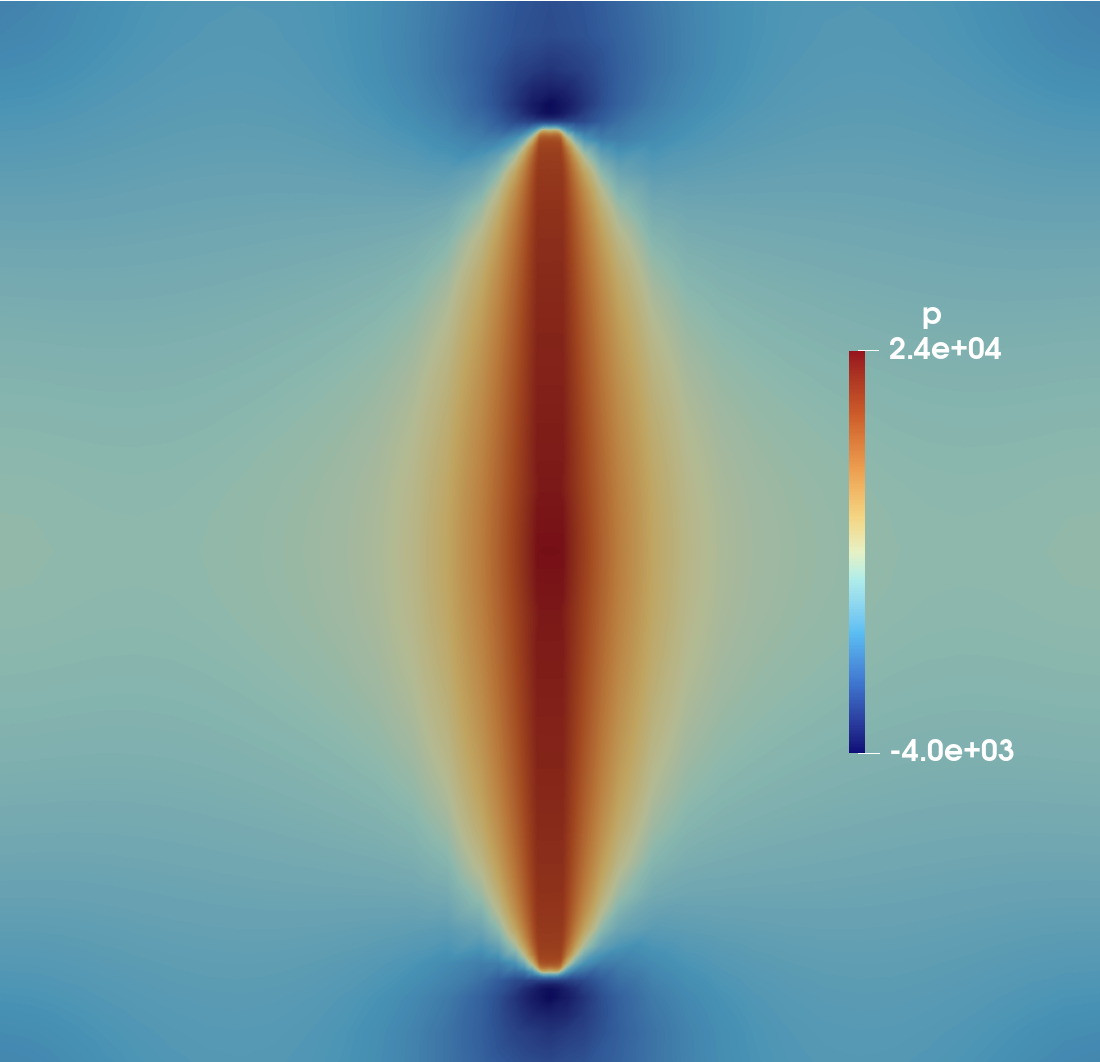}
        \caption{$p$ at $n=60$}
        \label{fig:sub6}
    \end{subfigure}

    \vspace{1em}

    \begin{subfigure}[b]{0.25\textwidth}
        \centering
        \includegraphics[width=\textwidth]{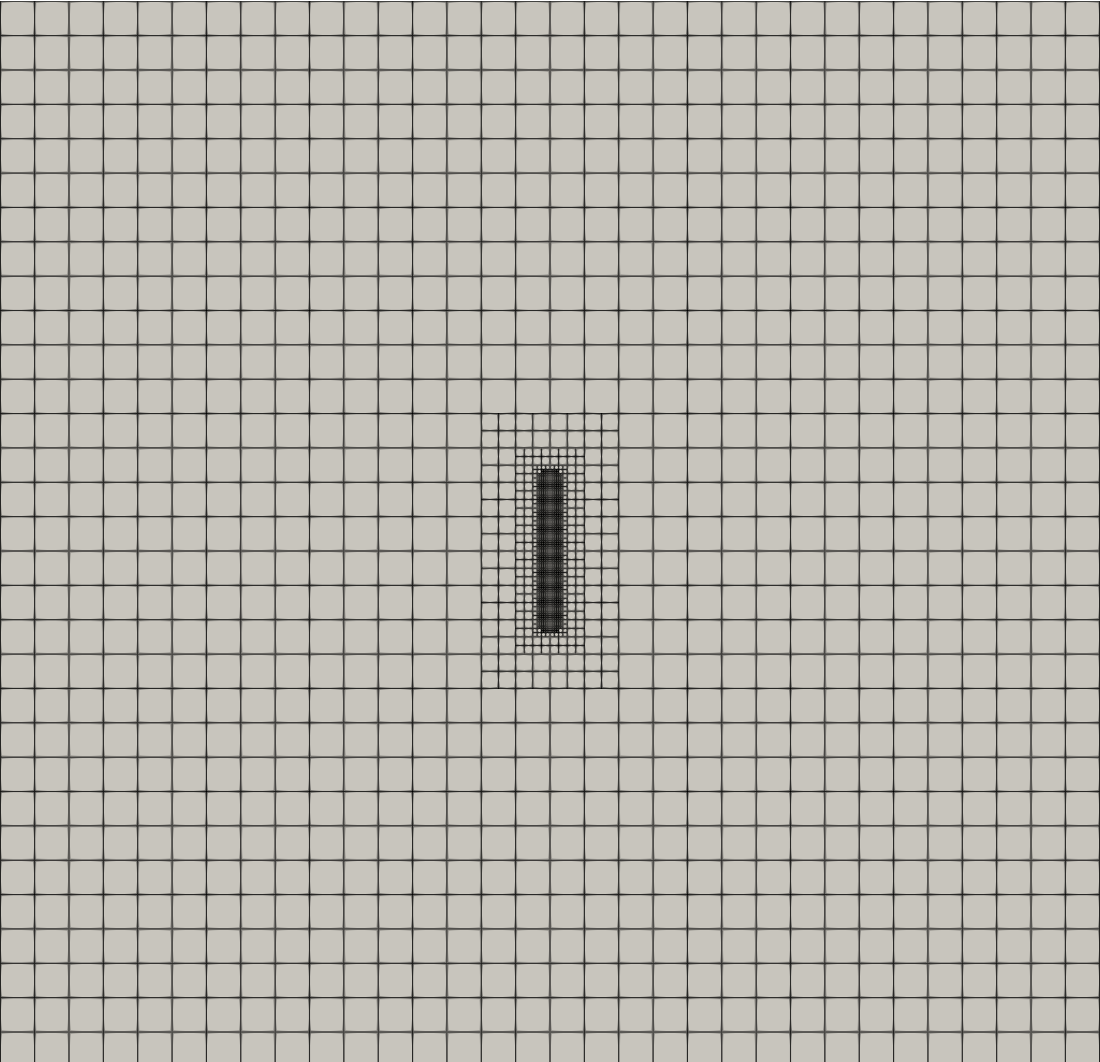}
        \caption{mesh at $n=10$}
    \end{subfigure}
    \hfill
    \begin{subfigure}[b]{0.25\textwidth}
        \centering
        \includegraphics[width=\textwidth]{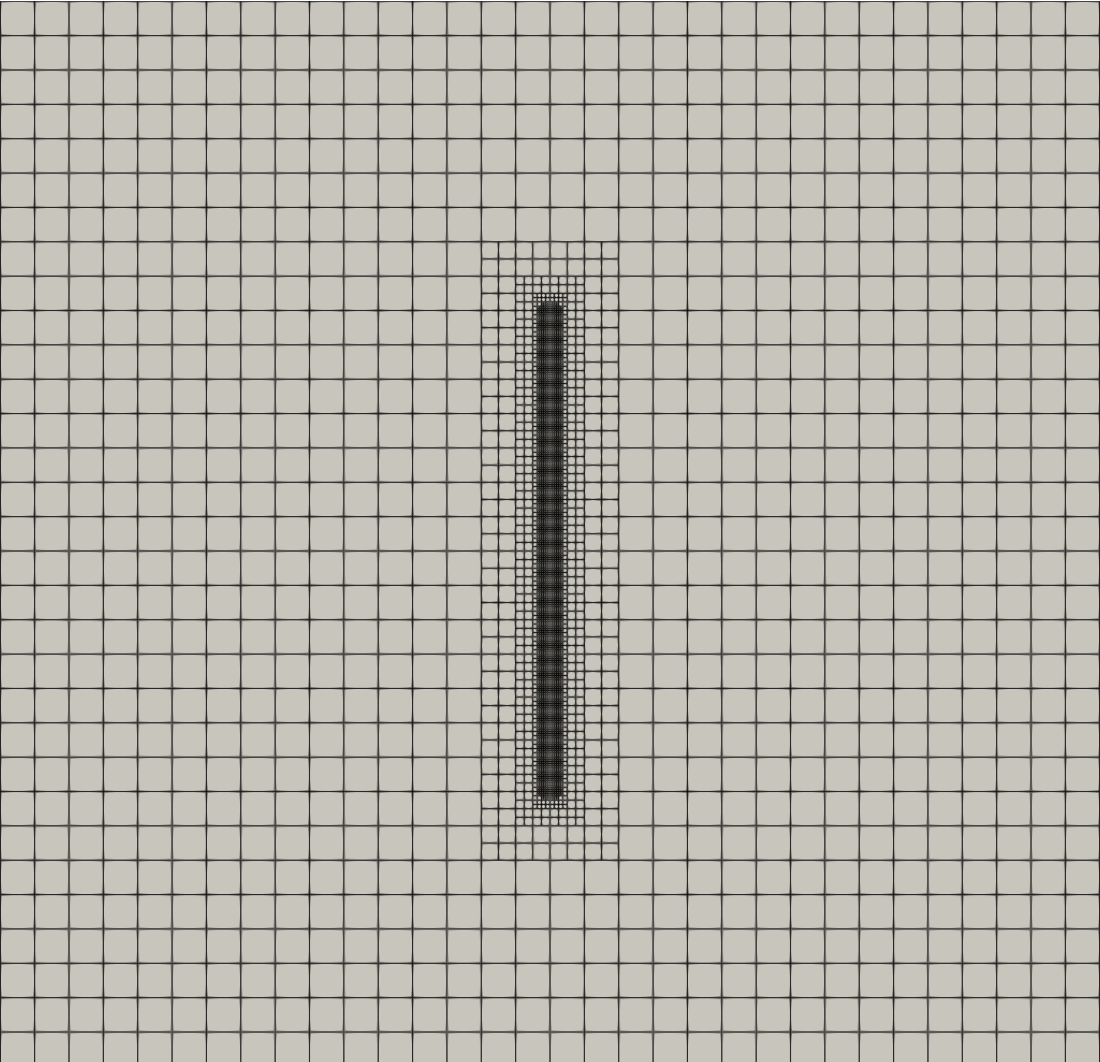}
        \caption{mesh at  $n=30$}
    \end{subfigure}
    \hfill
    \begin{subfigure}[b]{0.25\textwidth}
        \centering
        \includegraphics[width=\textwidth]{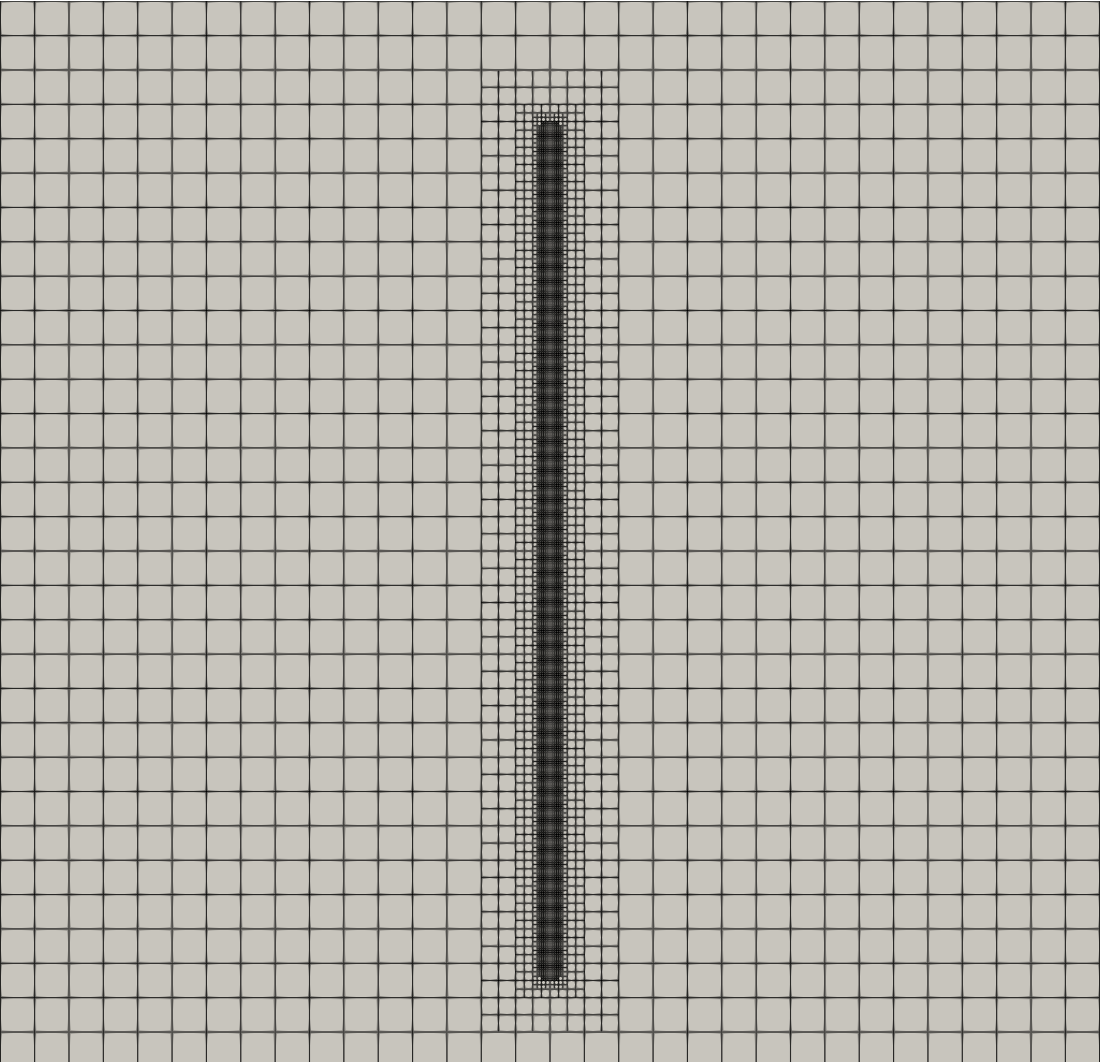}
        \caption{mesh at  $n=60$}
    \end{subfigure}

\caption{Phase field (top), pressure (middle) and the adaptively refined mesh
    (bottom) at time steps $n=10$, $30$ and $60$. The fracture extends from
    the tips of the initial fracture, and the refinement follows it.}
  \label{fig:snapshots}
\end{figure}

\begin{figure}[!ht]
  \centering
  \begin{subfigure}[b]{0.32\textwidth}
    \centering
    \includegraphics[width=\textwidth]{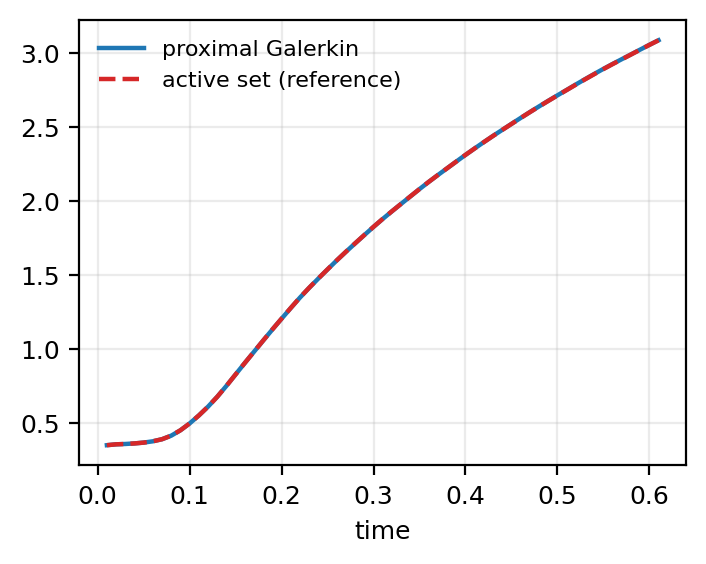}
    \caption{Crack surface energy}
  \end{subfigure}
  \hfill
  \begin{subfigure}[b]{0.32\textwidth}
    \centering
    \includegraphics[width=\textwidth]{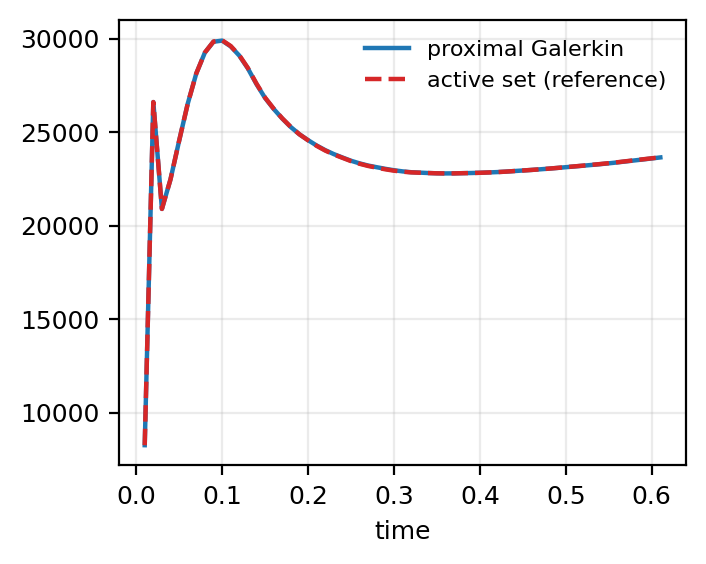}
    \caption{Peak pressure}
  \end{subfigure}
  \hfill
  \begin{subfigure}[b]{0.32\textwidth}
    \centering
    \includegraphics[width=\textwidth]{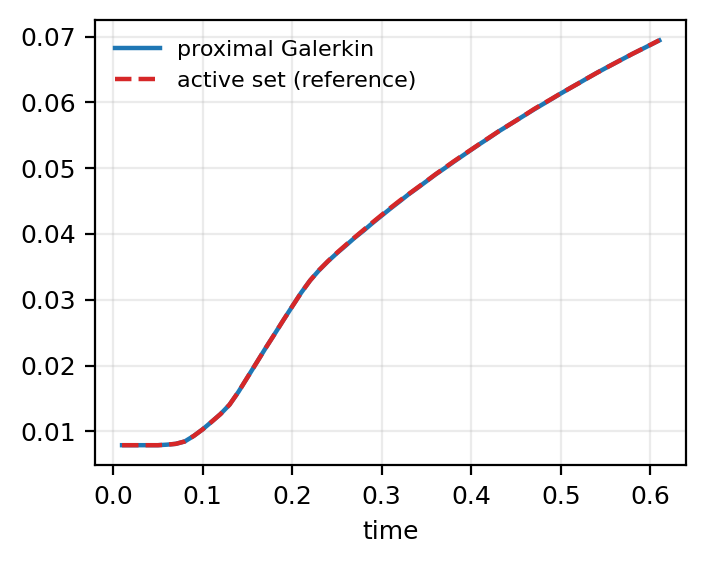}
    \caption{Fracture area}
  \end{subfigure}
  \caption{(a) Crack surface energy, (b) peak pressure, and (c) fracture area
    ($\varphi<0.1$) against time for the proximal Galerkin solver and the
    active-set reference.}
  \label{fig:energy-time}
\end{figure}

\subsubsection{Fracture propagation and comparison with the active-set reference}
\label{sec:res-response}

Figure~\ref{fig:snapshots} shows the phase field, the pressure and the adaptive
mesh at three time steps. The fracture grows
straight from the two tips of the initial fracture. The fracture, that is, the region where $\varphi<0.1$,
stays a few cells wide, the transition zone around it has a width
comparable to $\eps$, and the refined mesh follows the tips. The peak pressure
reaches its maximum when propagation begins, then falls as the fracture opens,
and stays near that level for the rest of the computation.

Figure~\ref{fig:energy-time} compares the two solvers. The crack surface
energy, the peak pressure and the fracture area, measured as the area of the
region where $\varphi<0.1$, agree
to within the line width over the whole computation. The two solvers compute
the same fracture. They differ in the iterates by
which they reach it, which are compared in
Section~\ref{sec:res-constraint-path}.

\subsubsection{Feasibility of the intermediate iterates}
\label{sec:res-constraint-path}

The two computations agree on the converged fields. Their intermediate iterates differ: those of the active-set solver can violate the
constraint, and those of the proximal Galerkin solver cannot.

\begin{figure}[!ht]
\centering
\includegraphics[width=0.8\textwidth]{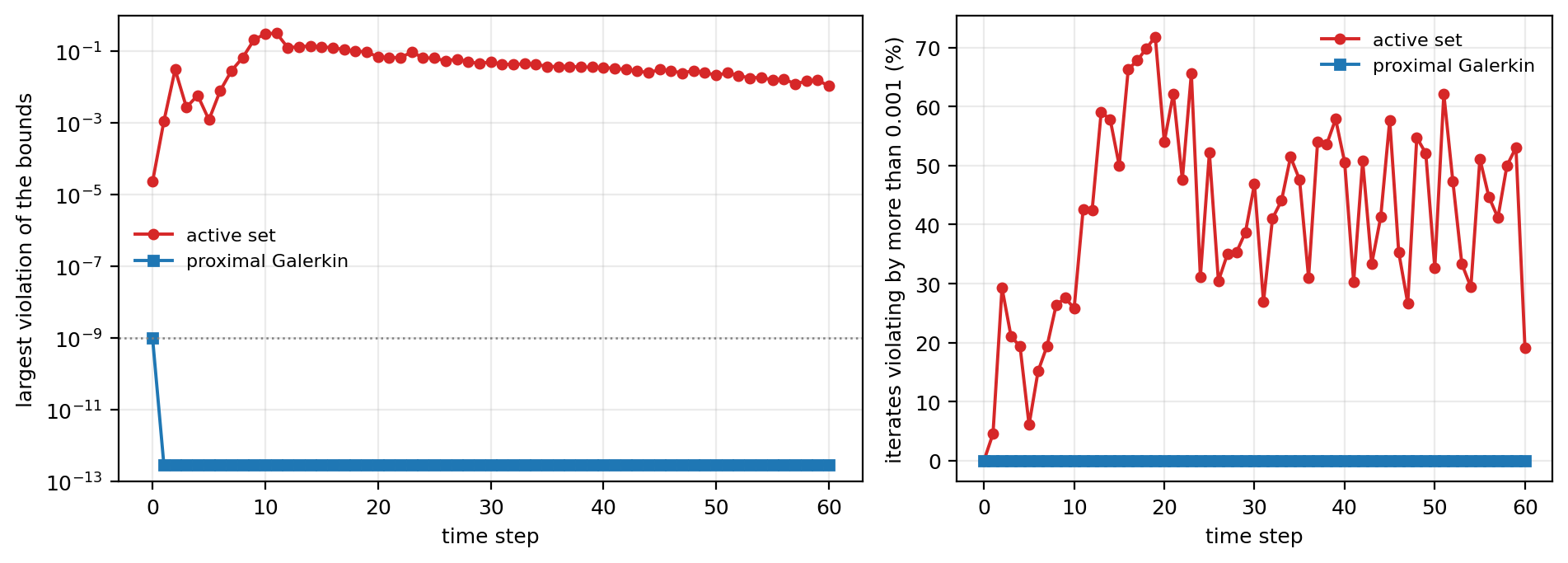}
\caption{Violation of the admissible interval $[0,\varphi^{\,n-1}]$ by the
  intermediate iterates of the two solvers. Left: the largest violation over
  all independent nodes at any inner iteration of the step, on a logarithmic
  scale; exact zeros are drawn at the bottom of the axis.
  Right: the percentage of the iterates of a step whose
  violation exceeds $10^{-3}$. The only nonzero proximal
  Galerkin entry, at the first step, equals the floor
  $\varphi_{\mathrm{floor}}$ of \eqref{eq:entropy}.}
\label{fig:box-violation}
\end{figure}

Figure~\ref{fig:box-violation} shows how far the iterates of
each solver lie outside the admissible interval
$[0,\varphi^{\,n-1}]$. At every inner iteration of a time step, including the
trial steps of the line search, we record the largest amount, over all
independent nodes of the mesh, by which the phase field exceeds its upper
bound $\varphi^{\,n-1}$ or falls below zero.

For the active-set solver the violation is largest at the onset
of propagation, where it reaches $0.32$, a third of the interval $[0,1]$. It
does not disappear afterwards: it remains of the order of $10^{-2}$ until the
end of the computation. Over the
whole computation, $10\%$ of the active-set iterates violate a bound by more
than $10^{-3}$. This follows from how the method works. In each iteration the
active-set solver estimates which nodes are on their bound, and solves a
problem in which the bound is imposed at those nodes and ignored at the
others. While the estimate is wrong, the phase field at the other nodes is not
constrained and can leave the interval. The phase field is admissible only
once the estimate is correct, that is, at convergence.

The proximal Galerkin iterates stay in the interval at every
node and every iteration. The only nonzero entry in the figure is at the first
time step. There the nodes of the initial fracture have $\varphi^{\,n-1}=0$,
and the nodal map uses the interval $[0,\varphi_{\mathrm{floor}}]$ of
\eqref{eq:entropy}, so that the phase field can exceed its bound by at most
$\varphi_{\mathrm{floor}}$. From the second time step on the violation is
exactly zero. This does not depend on any tolerance: the nodal update
\eqref{eq:projection} places every nodal value inside the interval, and the
hanging-node interpolation keeps it there.

On this benchmark the violations do not affect the computed
fields, because the flow step uses only the phase field of a converged solve.
They can matter in other settings. The degradation function \eqref{eq:degr}
depends on $\varphi$ only through $\varphi^{2}$, so a node with $\varphi=-a$
has the same stiffness as a node with $\varphi=a$, although the first lies
beyond the fully broken state. A node with $\varphi>\varphi^{\,n-1}$
represents a crack that has partly healed. A scheme that evaluates the flow
problem, the fracture indicator or a history variable at an intermediate
iterate would use such values. With the proximal Galerkin solver they do not
occur.

\subsubsection{Behavior of the proximal Galerkin solver}
\label{sec:res-solver}

This subsection examines the proximal Galerkin solver on the benchmark.
Each fixed-stress iteration contains one phase-field solve,
which we refer to as a call of the phase-field solver.
We first check the growth and the sign of the crack-driving coefficient, then
give the iteration counts and the cost, and finally test the influence of the
growth factor $r$.

\paragraph{The crack-driving coefficient.}
The crack-driving coefficient $c$ of \eqref{eq:coef} grows by more than three
orders of magnitude between the first time step and the propagating fracture.
It is negative at some nodes in about one tenth of the
calls of the phase-field solver, all of them in the first half of the
computation, while the fracture opens and begins to propagate. Both
properties described in Section~\ref{sec:design}
therefore occur in this benchmark. In the calls with a negative coefficient
the reduced system is solved by GMRES, as described in
Section~\ref{sec:design-mesh}, and in all other calls by the conjugate
gradient method.

\paragraph{Iteration counts.}
Every call of the phase-field solver converges: no call reaches the cap
$k_{\max}$.
A time step may be computed
more than once, because the predictor--corrector loop of
Section~\ref{sec:disc-adapt} repeats it when the mesh is refined; we call each
such computation a pass. Since the proximity parameter is carried across the
calls of a pass, the calls are of two kinds (Table~\ref{tab:iterations}). The
first call of a pass starts from $\hat\beta_{0}$ and takes about nineteen
proximal iterations before the tolerance \eqref{eq:tol-pg} stops it. Each later
call, one per further fixed-stress iteration, starts at the parameter that its
predecessor reached and stops after two proximal iterations, the smallest
number the loop allows (Section~\ref{sec:design-algorithm}). A proximal
iteration of a first call needs three to
four linear solves, and this number does not increase as the proximity
parameter grows during the call (Sections~\ref{sec:design-residual}
and~\ref{sec:design-tails}). A proximal iteration of a later call needs
about ten, because it starts from the seed \eqref{eq:seed} at a proximity
parameter that is already large. As a result, the first calls and the later
calls each account for about half of the linear solves.

\begin{figure}[!ht]
  \centering
  \includegraphics[width=\textwidth]{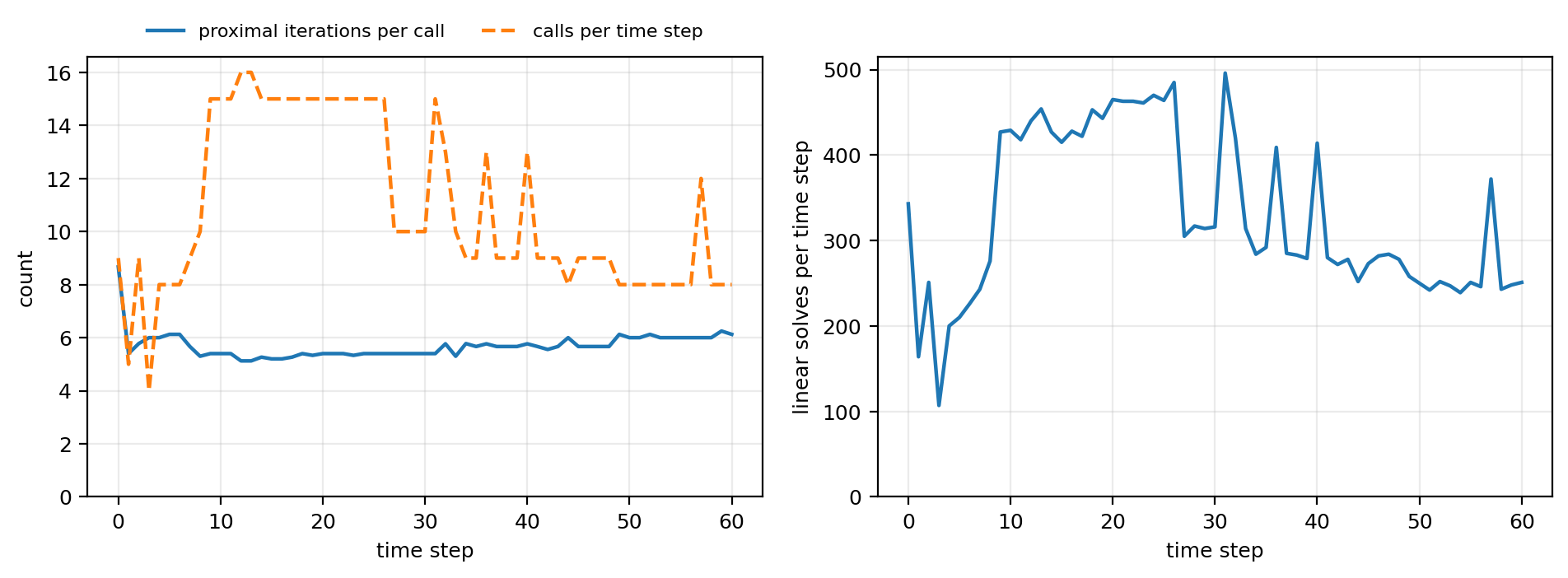}
  \caption{Effort of the proximal Galerkin solver per time step. Left: proximal
    iterations per call, averaged over the calls of the step, and calls per
    time step, one per fixed-stress iteration. Right: linear solves of the
    scalar system \eqref{eq:schur} per time step, summed over all passes and
    all fixed-stress iterations of the step (Table~\ref{tab:iterations}).}
  \label{fig:pg-iterations}
\end{figure}

Figure~\ref{fig:pg-iterations} shows the counts over the computation. The
number of calls per time step equals the number of fixed-stress iterations,
which is largest during the first part of the propagation. The number of
proximal iterations per call, averaged over the calls of a step, stays nearly
constant.

\begin{table}[!ht]
  \centering
  \begin{tabular}{lc}
    \toprule
    passes of the predictor--corrector loop per time step   & $2.4$\\
    fixed-stress iterations per time step                   & $10.9$\\
    proximal iterations per call: first call / later call & $18.6$ / $2.0$\\
    linear solves per proximal iteration: first call / later call & $3.5$ / $10.3$\\
    linear solves per call: first call / later call & $65$ / $21$\\
    linear solves per fixed-stress iteration                & $30$\\
    linear solves per time step                             & $329$\\
    \bottomrule
  \end{tabular}
  \caption{Effort of the proximal Galerkin solver per time step,
    averaged over the $61$ time steps. A call is one phase-field solve; each
    fixed-stress iteration contains one call. The first call of a pass, in its
    first fixed-stress iteration, starts from $\hat\beta_{0}$, and every later
    call starts at the proximity parameter that its predecessor reached. The
    counts include every pass of the predictor--corrector loop of
    Section~\ref{sec:disc-adapt} and every fixed-stress iteration of a pass;
    the $61$ steps took $144$ passes and $662$ fixed-stress iterations. No call
    reached the cap $k_{\max}$.}
  \label{tab:iterations}
\end{table}

\begin{figure}[!ht]
  \centering
  \includegraphics[width=0.85\textwidth]{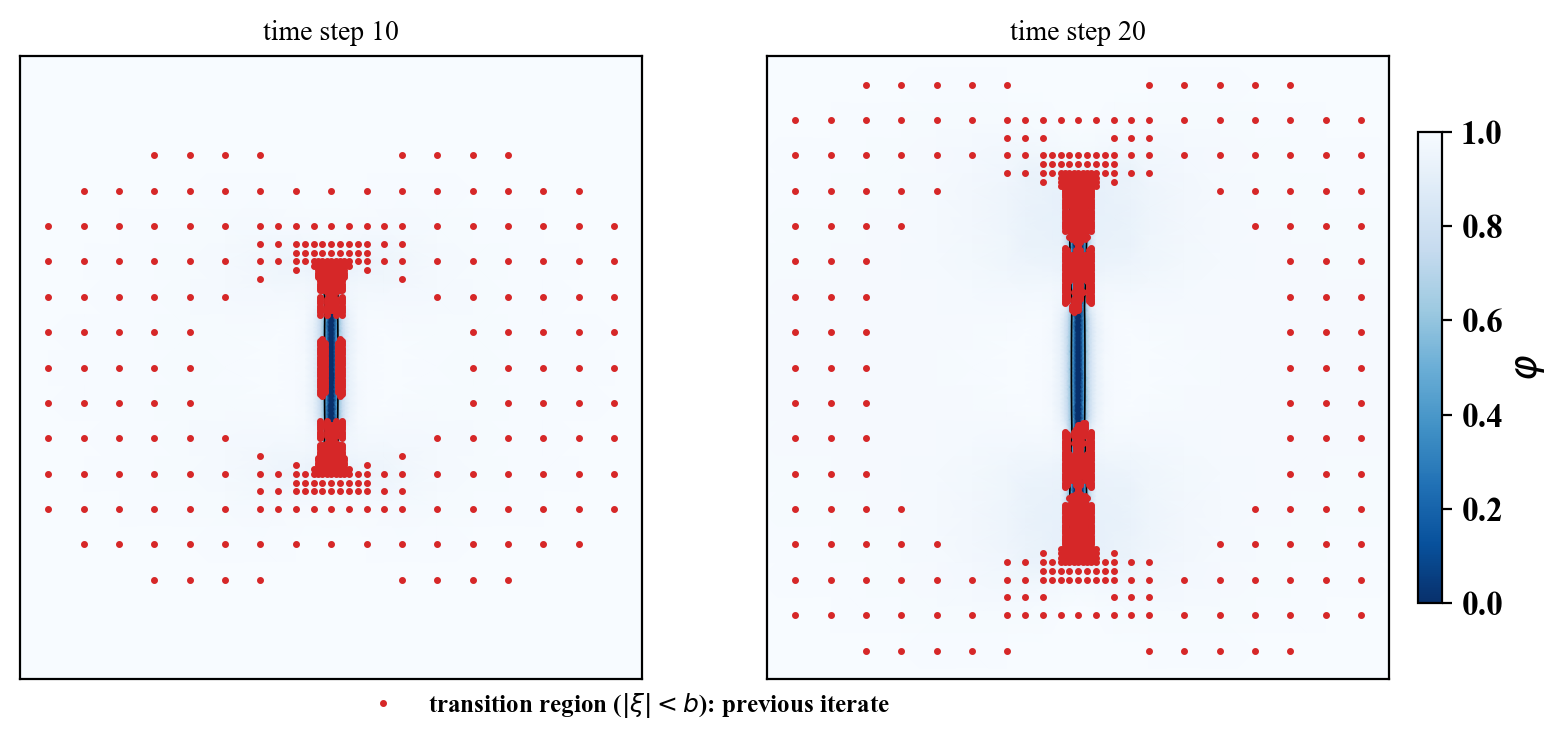}
  \caption{Node state during propagation, at time steps $10$ and $20$, in a
    window around the fracture. Red: the independent nodes in the transition
    region of the map, $|\xi_{i}|<b$, whose subproblems start from the previous
    iterate \eqref{eq:start-prev}. All other independent nodes sit on a bound
    and, from the second proximal step on, start from \eqref{eq:warm-start};
    the dark band is the fully broken fracture. The red nodes
    are concentrated at the crack tips and around the fracture, where the
    phase field is still changing. They are between a third and two fifths of
    all nodes at these steps, because the mesh is refined there.}
  \label{fig:node-state}
\end{figure}

Figure~\ref{fig:node-state} shows where each of the two initial
guesses of Section~\ref{sec:design-tails} is used. The nodes in
the transition region, which start from the previous iterate
\eqref{eq:start-prev}, lie at the crack tips and in the zone
around the fracture where the phase field is still changing. All other nodes
sit on a bound and start from \eqref{eq:warm-start}. The classification depends
only on the latent value of a node, so it moves with the fracture.

\begin{figure}[!ht]
  \centering
  \includegraphics[width=0.45\textwidth]{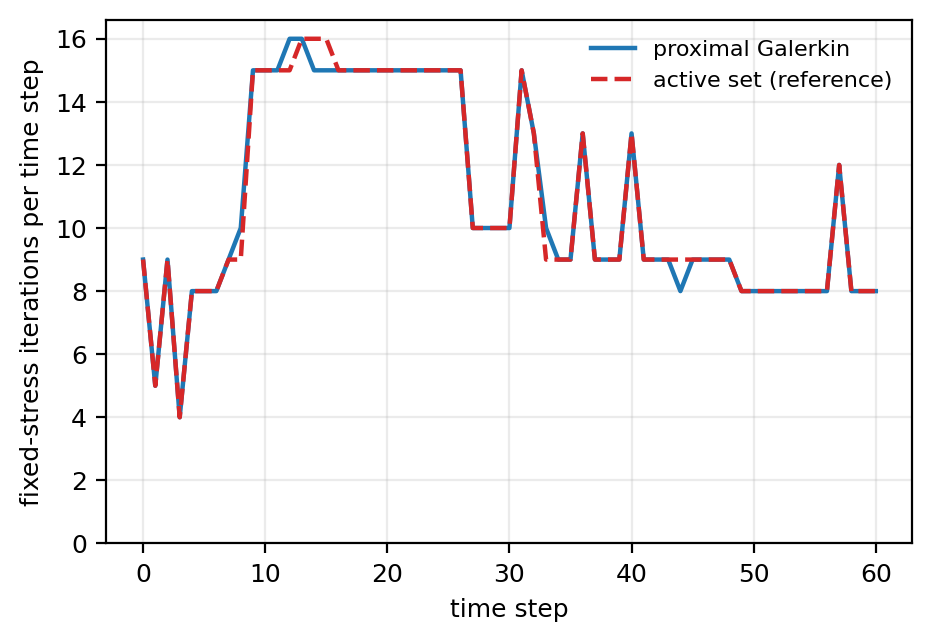}
  \caption{Fixed-stress iterations per time step for the proximal Galerkin
    solver and the active-set reference. The counts differ at
    six time steps, by one iteration.}
  \label{fig:fs-iterations}
\end{figure}

Figure~\ref{fig:fs-iterations} compares the number of fixed-stress
iterations per time step in the two computations. The numbers agree at all but
six of the $61$ time steps, where they differ by one iteration, and the totals
are equal. This is expected: with the extrapolated $\tilde\Phi$ the coupled
displacement--phase-field system is block triangular
(Section~\ref{sec:disc-stagger}), so both solvers compute the same displacement
and phase field in each fixed-stress iteration, up to their tolerances
and the quadrature of the phase-field subproblem.

\paragraph{Cost.}
On this benchmark the proximal Galerkin solver needs more linear solves than
the active-set solver. Over the $61$ time steps it performs about six solves of
the scalar system \eqref{eq:schur} for each Newton step of the reference, and
it solves the displacement separately, with the same GMRES solver that the
reference uses. The two counts do not measure the same operation: a Newton step
of the reference is a GMRES solve of the coupled displacement--phase-field
system with a block AMG preconditioner, whereas a proximal Galerkin solve is a
conjugate gradient or GMRES solve with AMG of a scalar system of the size of
the phase field.
A solve of the scalar system costs much less than a Newton step
of the reference: the system has one unknown per node instead of three, and
the matrix $A$ in \eqref{eq:schur} depends only on the displacement and the
pressure, which are fixed during a call of the phase-field solver, so that it
is assembled once per call, whereas the active-set reference assembles the coupled
matrix in every Newton step. On average a
solve of the scalar system takes about $8$ milliseconds, and a Newton step of
the active-set reference, which includes the displacement, about $130$. We therefore also compare the total computing times of the two computations
over the $61$ time steps (Table~\ref{tab:time}); they are comparable.

The advantage of the proximal Galerkin solver is the one shown
in Section~\ref{sec:res-constraint-path}: every iterate lies in the admissible
set, without a projection and without a parameter that affects the solution.

\begin{table}[!ht]
  \centering
  \begin{tabular}{lcc}
    \toprule
    & proximal Galerkin & active-set reference\\
    \midrule
    Example 1 & $13.8$ & $15.8$\\
    \bottomrule
  \end{tabular}
  \caption{Computing time in minutes, on one core of an Apple M2 Max
    processor. The displacement systems of the proximal Galerkin solver are
    solved by GMRES to a residual of $10^{-9}$.}
  \label{tab:time}
\end{table}

\paragraph{The growth factor.}
The factor $r$ in \eqref{eq:beta} sets how fast the proximity
parameter grows. To test its influence we repeated the benchmark with $r=4$.
The crack surface energy, the peak pressure and the fracture area
differ from those at $r=2$ by less than $0.03\%$.
The computed fracture
therefore does not depend on $r$. This is the property stated in
Section~\ref{sec:pg-bregman}: the proximity parameter determines the sequence
of proximal steps, not the solution to which they converge.

\begin{figure}[!ht]
  \centering
  \includegraphics[width=0.8\textwidth]{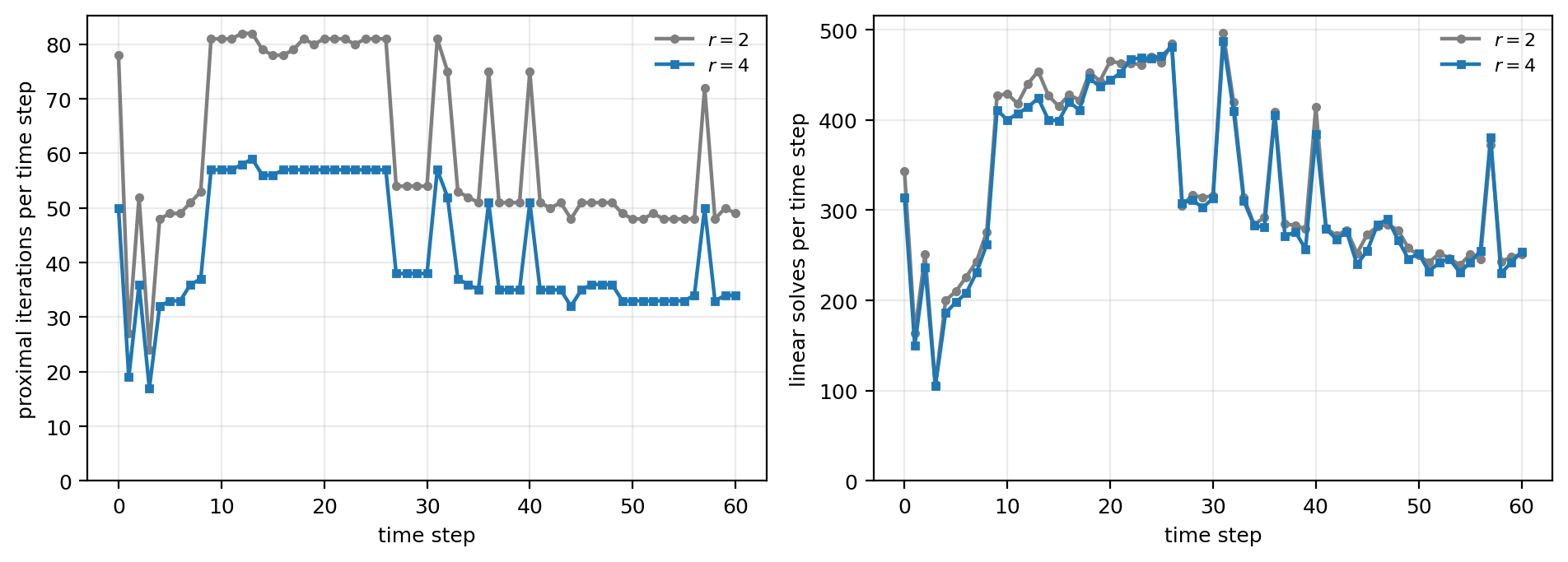}
    \caption{Effect of the growth factor $r$. Left: proximal iterations per time
    step. Right: linear solves per time step.}
  \label{fig:growth-factor}
\end{figure}

The cost changes little (Figure~\ref{fig:growth-factor}). At $r=4$ a first call
needs fewer proximal iterations, about eleven instead of nineteen, but each of
them needs more Newton steps, and the later calls are unchanged. The total
number of linear solves decreases by about $3\%$. We use $r=2$ throughout.

\subsection{Example 2. Joining and branching of fractures}
\label{sec:example2}

The second example adds two fractures to the configuration of Example 1. The
vertical fracture of Section~\ref{sec:example1} is kept, and two horizontal
fractures of length $0.75$ are placed above and below it, centered on $x=2$ at
$y=2.625$ and $y=1.25$. Fluid is injected at the center of the vertical
fracture only, so that this fracture has to reach the horizontal ones before
they are pressurized. The upper fracture is closer to the tip than the lower
one, which fixes the order of the two connections.

The parameters are those of Tables~\ref{tab:params-physical}
and~\ref{tab:params-solver}, with the following differences that allow a comparison of
meshes. The regularization length is fixed at $\eps=0.0442$, twice the value of
Example 1, and the bulk regularization at $\kappa=2.2\times10^{-12}$; neither is tied to the mesh size. The initial fractures have the
half-width $\eps/2$ on every mesh. The source is scaled with the cell size, so
that the injected volume per unit time is the same on every mesh and equal to
that of Example 1. We use three meshes with $\eps/h_{\min}=2$, $4$ and $8$,
obtained from five global and three, four and five local refinements. On each
mesh $151$ time steps are computed, numbered $n=0,\dots,150$.

\begin{figure}[!ht]
  \centering
  \includegraphics[width=\textwidth]{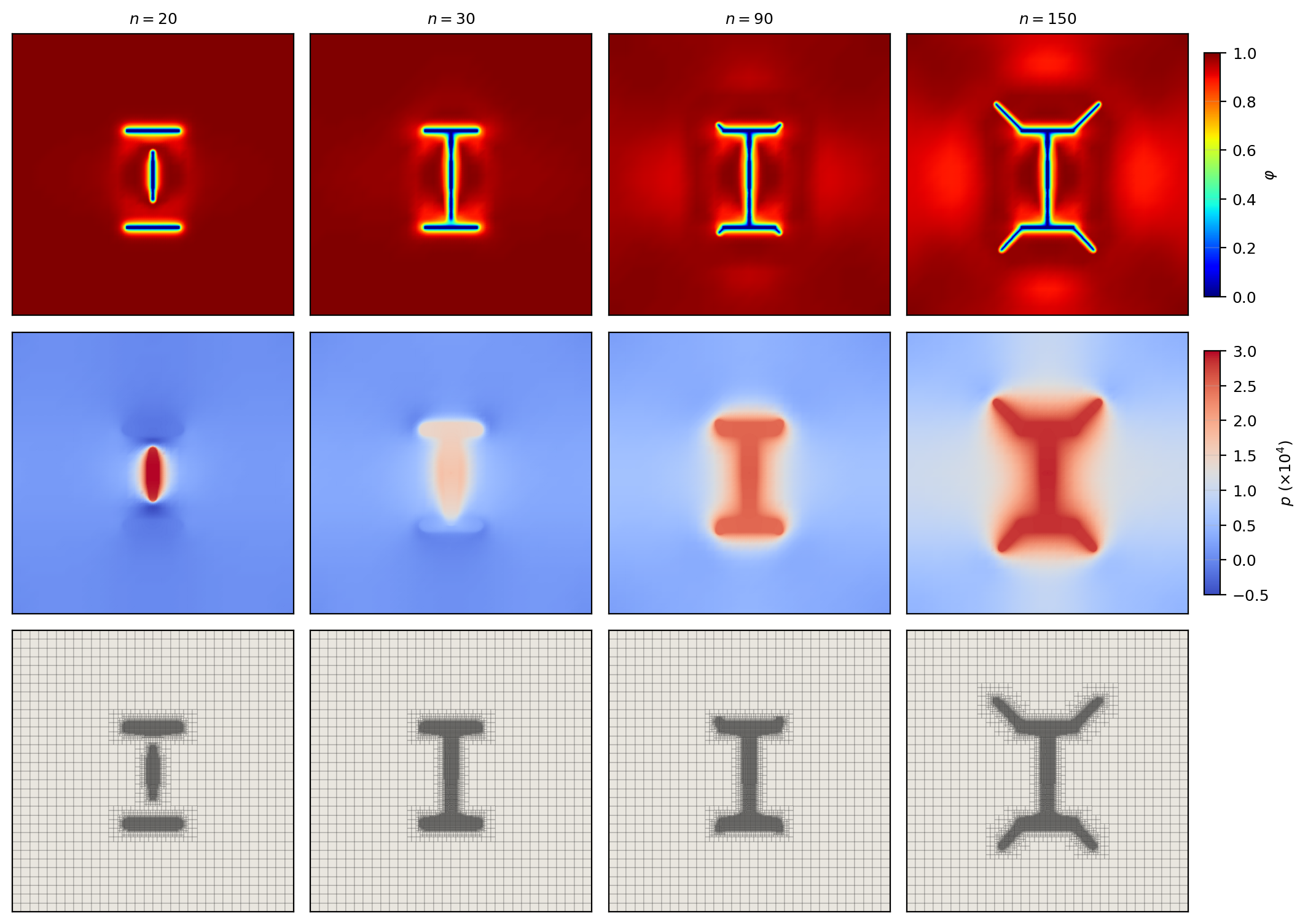}
  \caption{Example 2 on the mesh with $\eps/h_{\min}=4$, computed with the
    proximal Galerkin solver: phase field (top), pressure (middle) and mesh
    (bottom) at time steps $n=20$, $30$, $90$ and $150$. The vertical fracture
    connects to the upper fracture and then to the lower one; later the four
    ends of the horizontal fractures grow outward.}
  \label{fig:ex2-snapshots}
\end{figure}

Figure~\ref{fig:ex2-snapshots} shows the computation on the mesh with
$\eps/h_{\min}=4$. The vertical fracture grows and connects first to the upper
and then to the lower fracture. The fluid then fills the horizontal fractures
and the pressure drops.
It then rises again, and from about $n=80$ the four ends of the horizontal fractures grow; each of them turns outward. The refinement
follows the fractures through both connections and along the four branches.

\begin{figure}[!ht]
  \centering
  \begin{subfigure}[b]{0.32\textwidth}
    \centering
    \includegraphics[width=\textwidth]{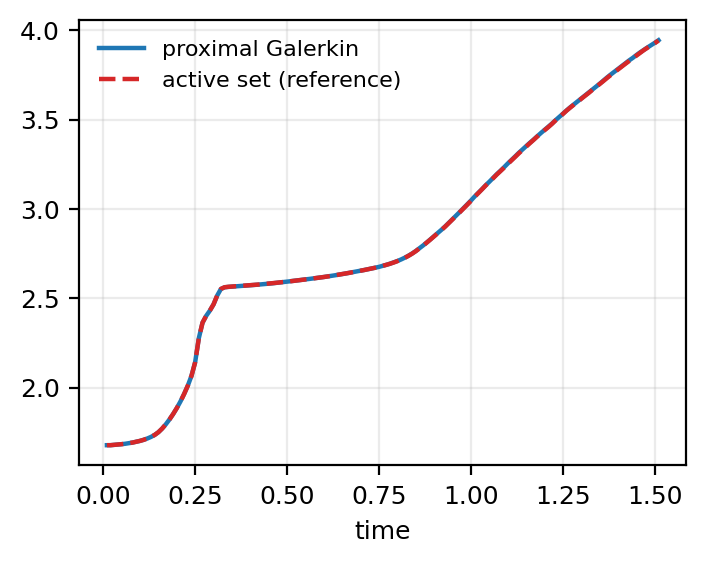}
    \caption{Crack surface energy}
  \end{subfigure}
  \hfill
  \begin{subfigure}[b]{0.32\textwidth}
    \centering
    \includegraphics[width=\textwidth]{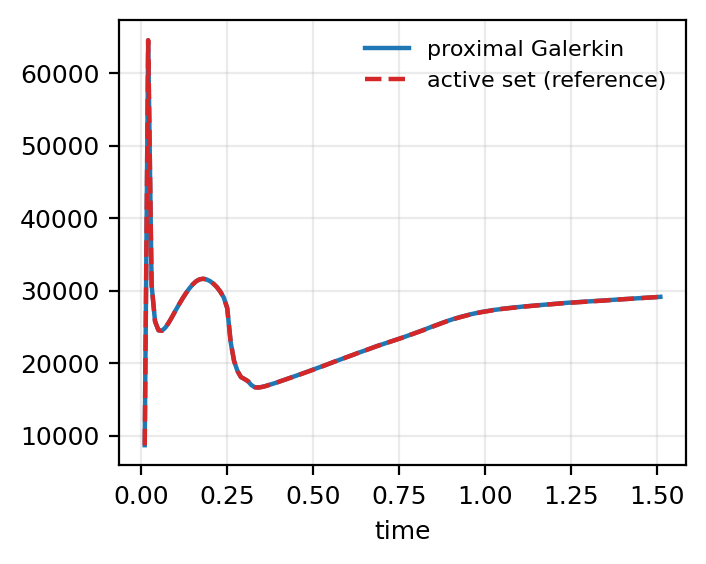}
    \caption{Peak pressure}
  \end{subfigure}
  \hfill
  \begin{subfigure}[b]{0.32\textwidth}
    \centering
    \includegraphics[width=\textwidth]{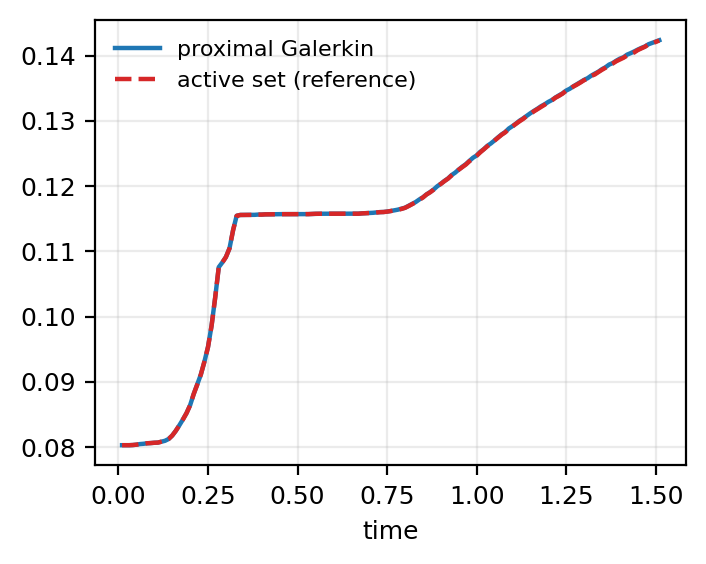}
    \caption{Fracture area}
  \end{subfigure}
  \caption{(a) Crack surface energy, (b) peak pressure, and (c) fracture area
    ($\varphi<0.1$) against time in Example 2, for the proximal Galerkin solver
    and the active-set reference on the mesh with $\eps/h_{\min}=4$.}
  \label{fig:ex2-quantities}
\end{figure}

Figure~\ref{fig:ex2-quantities} compares the two solvers. As in Example 1, the
crack surface energy, the peak pressure and the fracture area of the two
computations lie on top of each other. The differences are largest on the
coarsest mesh, in the time steps that follow the connections, and they are
smaller on the two finer meshes (Table~\ref{tab:ex2-results}).

\begin{table}[!ht]
  \centering
  \begin{tabular}{lccc}
    \toprule
    $\eps/h_{\min}$ & $2$ & $4$ & $8$\\
    \midrule
    cells at the last time step                              & $5\,392$ & $16\,450$ & $56\,854$\\
    largest difference between the two solvers               & & & \\
    \quad crack surface energy                               & $0.33\%$ & $0.09\%$ & $0.03\%$\\
    \quad peak pressure                                      & $0.62\%$ & $0.12\%$ & $0.21\%$\\
    \quad fracture area                                      & $0.69\%$ & $0.11\%$ & $0.07\%$\\
    largest violation of the bounds, active set              & $0.27$ & $28.8$ & $0.33$\\
    active-set iterates violating by more than $10^{-3}$     & $5\%$ & $19\%$ & $3\%$\\
    largest violation of the bounds, proximal Galerkin       & $10^{-9}$ & $10^{-9}$ & $10^{-9}$\\
    calls of the phase-field solver                          & $1\,573$ & $1\,999$ & $2\,210$\\
    linear solves of \eqref{eq:schur} per Newton step of the reference & $6.4$ & $6.0$ & $6.3$\\
    \bottomrule
  \end{tabular}
  \caption{Example 2 on three meshes, $151$ time steps. The computations took
    about $240$, $280$ and $330$ passes. No call of the phase-field solver
    reached the cap $k_{\max}$. Violations of the bounds are taken over the independent nodes.}
  \label{tab:ex2-results}
\end{table}

\subsubsection{Feasibility of the intermediate iterates}
\label{sec:ex2-constraint}

\begin{figure}[!ht]
  \centering
  \includegraphics[width=0.8\textwidth]{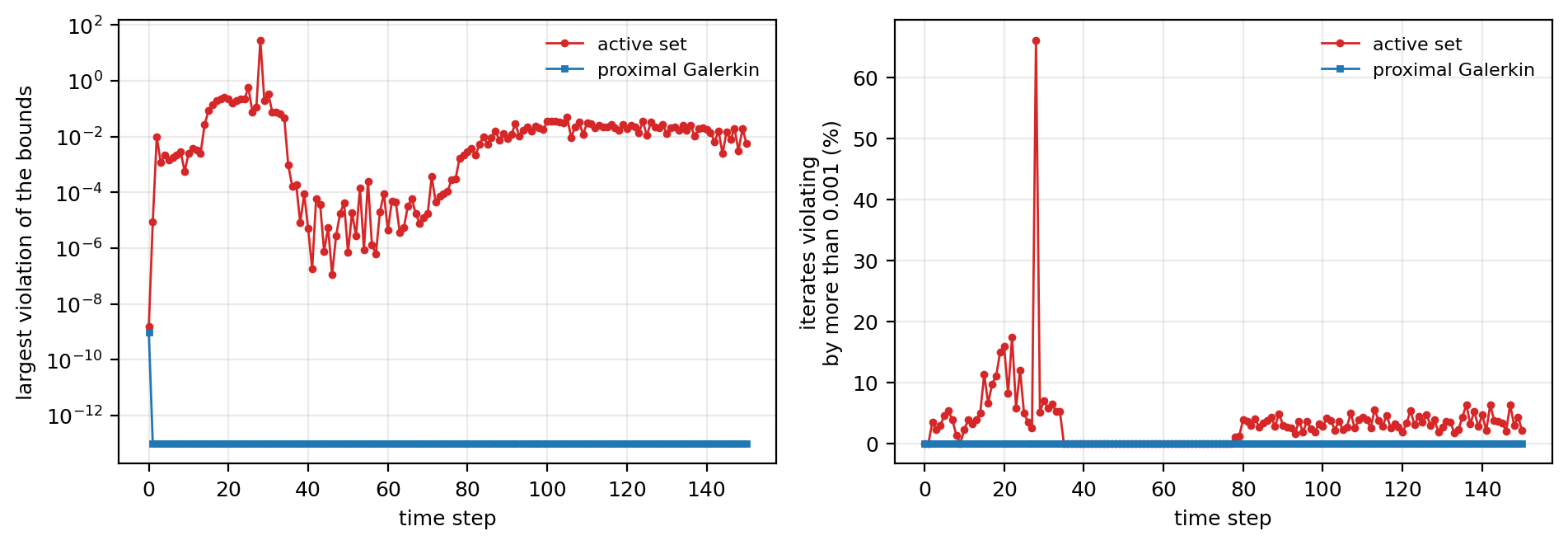}
  \caption{Violation of the admissible interval $[0,\varphi^{\,n-1}]$ by the
    intermediate iterates of the two solvers in Example 2, on the mesh with
    $\eps/h_{\min}=4$.
    Left: the largest violation over all independent nodes at any inner iteration of the step;
    Right: the percentage of
    the iterates of a step whose violation exceeds $10^{-3}$. }
  \label{fig:ex2-violation}
\end{figure}

Figure~\ref{fig:ex2-violation} shows the violation of the bounds by the
iterates of the two solvers. The active-set iterates leave the admissible
interval in every time step. The violation is largest while the vertical fracture
grows and connects to the horizontal ones,
small while the pressure rebuilds, and larger again during the branching. At
a connection on the mesh with $\eps/h_{\min}=4$, full Newton steps of the
active-set solver leave the interval by many times its width before the line
search reduces them. The proximal Galerkin iterates stay inside the interval at every
iteration, as in Example 1.

\subsubsection{Behavior of the solver and dependence on the mesh size}
\label{sec:ex2-solver}

The crack-driving coefficient is negative in more than nine of ten calls of
the phase-field solver, against one in ten in Example 1, so that the indefinite
case of Section~\ref{sec:design-mesh} is the usual one here. Every call
converges, and no call reaches the cap $k_{\max}$. The parameters of
Table~\ref{tab:params-solver} were not changed for this example.

\begin{figure}[!ht]
  \centering
  \begin{subfigure}[b]{0.32\textwidth}
    \centering
    \includegraphics[width=\textwidth]{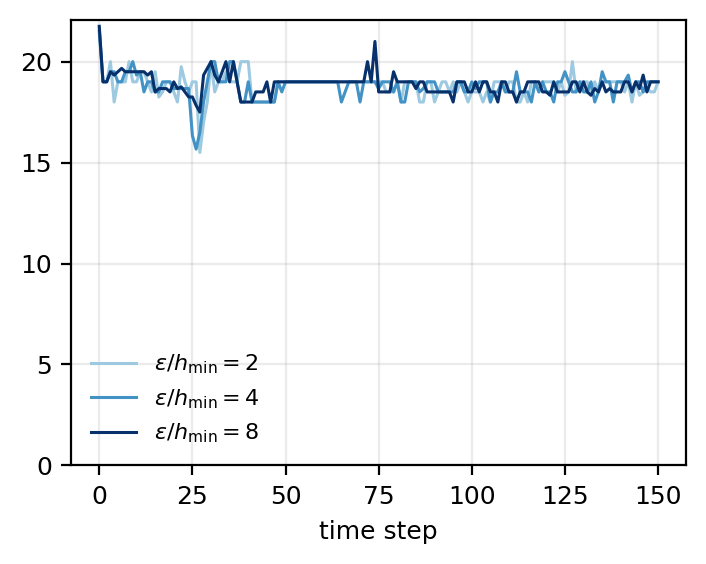}
    \caption{Proximal iterations, first call}
  \end{subfigure}
  \hfill
  \begin{subfigure}[b]{0.32\textwidth}
    \centering
    \includegraphics[width=\textwidth]{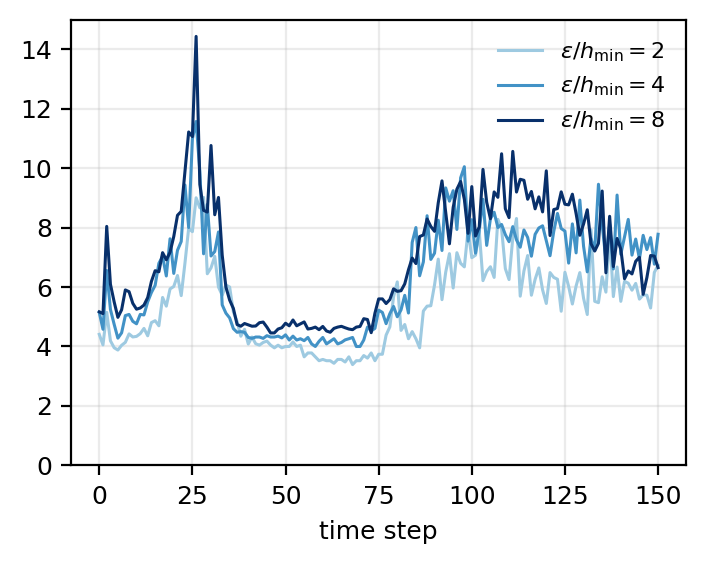}
    \caption{Linear solves per proximal iteration}
  \end{subfigure}
  \hfill
  \begin{subfigure}[b]{0.32\textwidth}
    \centering
    \includegraphics[width=\textwidth]{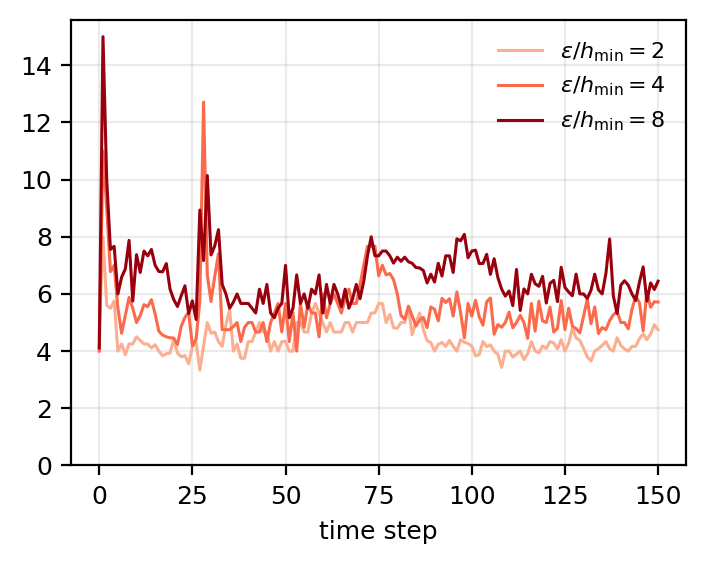}
    \caption{Newton steps, reference}
  \end{subfigure}
  \caption{Iteration counts per time step on the three meshes of Example 2.
    (a) Proximal iterations of the first call of a pass, averaged over the
    passes of the time step.
    (b) Linear solves of
    \eqref{eq:schur} per proximal iteration, over all calls of the time step.
    (c) Newton steps of the
    active-set reference per fixed-stress iteration.}
  \label{fig:ex2-mesh}
\end{figure}

Table~\ref{tab:ex2-mesh} and Figure~\ref{fig:ex2-mesh} compare the three
meshes over the whole computation. The number of proximal iterations is the
same on the three meshes: about $19$ in the first call of a pass and two in a
later call. The number of linear solves per proximal iteration increases
with refinement, partly because the backtracking of the inner Newton iteration
halves the step more often on a finer mesh. The number of Newton steps of the
active-set solver per fixed-stress iteration increases by about one quarter
with each refinement. The ratio of the two efforts, about six linear solves
per Newton step of the reference as in Example 1, is the same on the three meshes
(Table~\ref{tab:ex2-results}).
On the mesh with $\eps/h_{\min}=2$ the total computing times of
the two computations are again comparable (Table~\ref{tab:ex2-time}).

\begin{table}[!ht]
  \centering
  \begin{tabular}{lccc}
    \toprule
    $\eps/h_{\min}$ & $2$ & $4$ & $8$\\
    \midrule
    proximal iterations, first call (mean)                           & $18.8$ & $18.8$ & $18.9$\\
    proximal iterations, later call (median)                         & $2$ & $2$ & $2$\\
    linear solves per proximal iteration, first call {(mean)}          & $3.3$ & $3.8$ & $4.3$\\
    linear solves per proximal iteration, later call (median)        & $10.5$ & $12.5$ & $15.0$\\
    Newton steps of the reference per fixed-stress iteration         & $4.2$ & $5.4$ & $6.5$\\
    \bottomrule
  \end{tabular}
    \caption{Iteration counts on the three meshes of Example 2, over all
    time steps. }
  \label{tab:ex2-mesh}
\end{table}

\begin{table}[!ht]
  \centering
  \begin{tabular}{lcc}
    \toprule
    & proximal Galerkin & active-set reference\\
    \midrule
    Example 2, $\eps/h_{\min}=2$ & $35.3$ & $36.0$\\
    \bottomrule
  \end{tabular}
  \caption{Total computing time in minutes for Example 2 on the mesh with
    $\eps/h_{\min}=2$, over the $151$ time steps, measured as in
    Table~\ref{tab:time}.}
  \label{tab:ex2-time}
\end{table}

\subsubsection{Quadratic elements for the phase field function and the latent variable}
\label{sec:ex2-degree}

In this computation the phase field function and the latent variable are chosen as
$\mathbb{Q}^{2}$, i.e., one order higher than in the previous
examples, where they are from the finite element space $\mathbb{Q}^{1}$.
The
displacement and the pressure are discretized as before. The nodal quadrature
of Section~\ref{sec:pg-disc} is used with the nodes of the quadratic space, so
that the reduced system \eqref{eq:schur} and the nodal update
\eqref{eq:projection} keep their form. We repeated the computation on the mesh
with $\eps/h_{\min}=2$, with both solvers and with the parameters of
Table~\ref{tab:params-solver}. This is a test of the solver: no higher order
of accuracy is expected, because the displacement and the pressure are
unchanged.

\begin{figure}[!ht]
  \centering
  \begin{subfigure}[b]{0.37\textwidth}
    \centering
    \includegraphics[width=\textwidth]{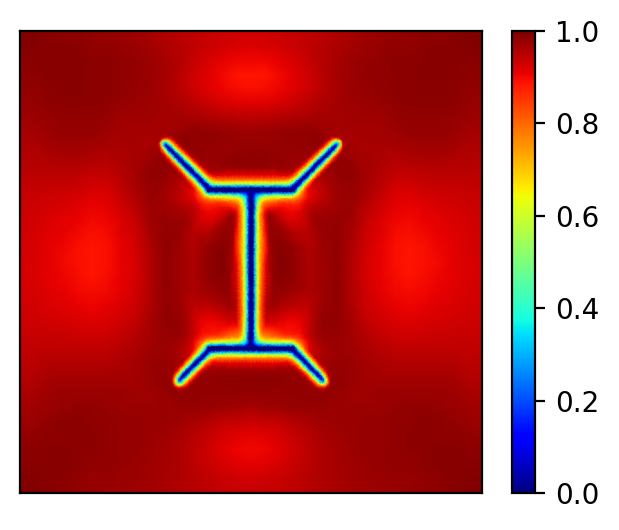}
    \caption{Phase field at $n=150$, $p=2$}
  \end{subfigure}
  \begin{subfigure}[b]{0.4\textwidth}
    \centering
    \includegraphics[width=\textwidth]{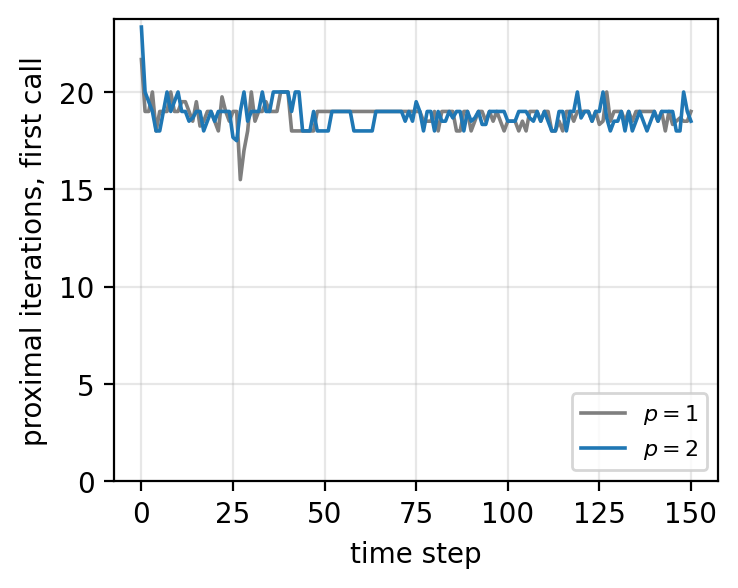}
    \caption{Proximal iterations, first call}
  \end{subfigure}
  \caption{Example 2 with quadratic elements for the phase field and the
    latent variable, on the mesh with $\eps/h_{\min}=2$. (a) Phase field at the
    last time step. (b) Proximal iterations of the first call of a pass
    for $p=1$ ($\mathbb{Q}^{1}$) and $p=2$ ($\mathbb{Q}^{2}$).}
  \label{fig:ex2-degree}
\end{figure}

The fracture pattern is that of Figure~\ref{fig:ex2-snapshots}, with both
connections and the four branches (Figure~\ref{fig:ex2-degree}). The number of
proximal iterations per call is the same for the two degrees over the whole
computation, and no call reaches the cap $k_{\max}$
(Table~\ref{tab:ex2-degree}). The number of linear solves per proximal
iteration is larger for $\mathbb{Q}^{2}$.

At every independent node, every iterate satisfies the bounds up to the floor
$\varphi_{\mathrm{floor}}$, as for $\mathbb{Q}^{1}$, while the active-set
iterates leave the interval at such nodes for both degrees. Two restrictions
come with the higher degree and do not depend on the solver. A polynomial of
degree two is not bounded by its nodal values, so that the bounds hold at the
nodes and not between them. At a hanging node the value is interpolated from
the coarser element with weights of both signs, and it can lie outside the
interval although the nodal values that determine it lie inside.

Example 2 thus shows two properties of the proximal Galerkin solver in addition
to those of Example 1: the number of proximal iterations per call does not
depend on the mesh size, and the solver applies without change, and with the
same number of proximal iterations, to quadratic elements for the phase field
and the latent variable.

\begin{table}[!ht]
  \centering
  \begin{tabular}{lcc}
    \toprule
    & $p=1$ & $p=2$\\
    \midrule
    unknowns of the phase field at the last time step        & $5\,774$ & $23\,365$\\
    calls of the phase-field solver                          & $1\,573$ & $1\,752$\\
    \quad reaching the cap $k_{\max}$                         & $0$ & $0$\\
    proximal iterations, first call (mean)                   & $18.8$ & $18.8$\\
    proximal iterations, later call (median)                 & $2$ & $2$\\
    linear solves per proximal iteration, first call         & $3.3$ & $3.9$\\
    linear solves per proximal iteration, later call (median) & $10.5$ & $14.0$\\
    passes stopped at the limit of the fixed-stress iteration & $4$ & $3$\\
    largest violation of the bounds at an {independent node} & & \\
    \quad proximal Galerkin                                  & $10^{-9}$ & $10^{-9}$\\
    \quad active set                                         & $0.27$ & $0.61$\\
    largest difference between the two solvers, crack surface energy & $0.33\%$ & $0.39\%$\\
    \bottomrule
  \end{tabular}
  \caption{Example 2 on the mesh with $\eps/h_{\min}=2$, $151$ time steps, with
    polynomial degree $p$ ($\mathbb{Q}^{p}$) for the phase field and the latent variable.}
  \label{tab:ex2-degree}
\end{table}

\section{Conclusions}
\label{sec:conclusions}

We have developed a proximal Galerkin method for fluid-driven phase-field
fracture in a poroelastic medium and placed it inside the fixed-stress
coupling of IPACS. The phase-field subproblem sees the pressure and the
displacement through one crack-driving coefficient, and the two properties
this coefficient acquires under fluid loading, its growth by orders of
magnitude and its loss of sign, are what the proximal iteration of
Section~\ref{sec:design} is built around. On adaptively refined meshes the
degrees of freedom constrained by hanging nodes have to be left out of the
latent system, a provision that any implementation on such meshes needs.

Two fluid-driven examples, a single fracture and joining and branching
fractures, were computed with the method and with a primal--dual active-set
reference. The two solvers agree on the fracture: the crack surface energy,
the peak pressure and the fracture area agree over the whole computation on
every mesh. They differ in how they reach it. The active-set iterates leave
the admissible interval in every time step and are admissible only at
convergence, whereas the proximal Galerkin iterates satisfy the bounds and the
irreversibility constraint at every inner iteration, on the adaptive meshes
and without a projection. The number of proximal iterations does not change
under mesh refinement, and the solver runs unchanged, with the same number of
proximal iterations, on quadratic elements for the phase field and the latent
variable, where the bounds hold at the independent nodes. The design of the
iteration is tied to the size and the sign of the crack-driving coefficient
rather than to the examples, and we expect it to carry over to other
couplings in which the phase field is driven by a large or indefinite
coefficient.

\section*{Acknowledgments}
The work of Lee was partially supported by the U.S. Department of Energy, Office of Science, Energy Earthshots Initiatives under Award Number DE-SC0024703 and by the U.S. National Science Foundation under Grant DMS-2208402.
Keith was supported in part by the U.S.\ Department of Energy, Office of Science Early Career Research Program under Award Number DE-SC0024335 and by the Center for Information Geometric Mechanics and Optimization (CIGMO), a PSAAP-IV Focused Investigatory Center funded by the U.S.\ Department of Energy, National Nuclear Security Administration under Award Number DE-NA0004261.
Keith was also supported in part by the Alfred P.\ Sloan Foundation via a Sloan Research Fellowship in Mathematics.
The work of Wick was partially supported by the
Deutsche Forschungsgemeinschaft
(DFG) within the IRTG Hanover-ENS Paris-Saclay `Computational Mechanics Techniques in High Dimensions'  with the project number
433082294.

\bibliographystyle{abbrvnat}
\bibliography{lit}

\end{document}